\documentclass[11pt,letterpaper]{amsart}

\usepackage{graphicx}
\usepackage{color}
\usepackage[hypertexnames=false]{hyperref}
\usepackage{amsmath, amsthm, amssymb, amsfonts}
\usepackage[mathscr]{eucal}
\usepackage[
    a4paper,
    left=2.55cm,
    right=2.55cm,
    top=3.2cm,
    bottom=3.4cm
]{geometry}
\usepackage{verbatim}
\usepackage[titletoc]{appendix}
\newtheorem{theorem}{Theorem}[section]
\newtheorem{proposition}[theorem]{Proposition}
\newtheorem{lemma}[theorem]{Lemma}
\newtheorem{coro}[theorem]{Corollary}
\newtheorem*{criticalcombinedlemma}{Proposition \ref{Soptimised}}
\newtheorem*{crossbdrecall}{Proposition \ref{crossbound}}

\theoremstyle{definition}

\numberwithin{equation}{section}

\begin{document}
\title{ A mixed moment of $GL(3), GL(2)$ and $GL(1)$ $L$-functions } 
\author{Prahlad Sharma}
\address{Indian Institute of Technology Kanpur, Kalyanpur, Kanpur--208016}
     \email{sharmaprahlad1506@gmail.com, prahladks@iitk.ac.in}

\begin{abstract}
Let $\pi$ be a Hecke--Maass cusp form for $SL(3,\mathbb Z)$
and $f$ a Hecke cusp form for $SL(2,\mathbb Z)$, either
holomorphic or Maass.
We obtain an asymptotic formula with a power-saving error term
for the degree-six mixed moment
\begin{equation}\notag
\sum_{q\in\mathcal Q}\,\,
\sideset{}{^\flat}\sum_{\chi\bmod q}
L(1/2,\pi\times\chi)
\overline{L(1/2,f\times\chi)L(1/2,\chi)},
\end{equation}
where the average is over moduli admitting a small prime factor
and even primitive characters modulo $q$. As an application, we obtain
simultaneous non-vanishing of the $GL(3)$, $GL(2)$ and $GL(1)$
central $L$-values in the above family. The main inputs are the Kuznetsov formula coupled with the spectral large sieve and the recent work of Dasgupta--Leung--Young on bilinear sums involving Kloosterman sums. Our use of the latter estimate allows us to overcome the difficulty posed by exceptional eigenvalues in earlier works on non-cuspidal variants of this problem.
\end{abstract}
\maketitle

\section{Introduction}

Moments of $L$-functions have been one of the fundamental tool for understanding the deep arithmetic properties encoded in the associated family. Some of their applications include subconvexity estimates, results on extreme values and the non-vanishing of central $L$-values. Classical examples include the fourth moment of the Riemann 
zeta function (see \cite{Zavorotnyi}, \cite{Motohashi})
and its cuspidal analogue by A. Good \cite{Good}.
Both estimates crucially rely on the spectral theory of
automorphic forms. An asymptotic formula for the sixth moment of the Riemann zeta function is not yet known.

Of particular interest from the point of view of arithmetic
applications are the non-archimedean analogues 
\begin{equation}\notag
\sideset{}{^*}\sum_{\chi\bmod q}|L(1/2,\chi)|^4,
\qquad
\sideset{}{^*}\sum_{\chi\bmod q}
L(1/2,f\times\chi)
\overline{L(1/2,g\times\chi)},
\end{equation}
where $f$ and $g$ are fixed cusp forms. For prime moduli $q$, asymptotic formulae with
power-saving error terms for the above moments were obtained
by Young \cite{Young} and
Blomer--Fouvry--Kowalski--Michel--Mili\'cevi\'c--Sawin
\cite{BFKMMS}, respectively.

Allowing an additional average over the moduli, asymptotic formulae
have also been obtained for the first moment of $GL(3)$ twists by
Luo \cite{luo} for a restricted set of moduli and, more recently,
by Blomer--Li \cite{BL}, who removed the restriction on the moduli
in Luo's work. In the degree four case, extending the work of Luo,
Radziwi{\l}{\l}--Yang \cite{RY} obtained an asymptotic formula for the first
moment of $GL(4)$ twists over factorisable moduli. More recently,
we have the mixed moment results for $GL(3)$ and $GL(1)$
$L$-functions of Li--Li--Lin \cite{LLL} and Ghosh--Mitra \cite{ghoshmitra}. We also mention our concurrent work with P. Chaubey and S. Singh \cite{CSS}, in which we consider a degree-five mixed moment of \(GL(3)\) and \(GL(2)\) \(L\)-functions.

We quickly run out of tools to obtain such asymptotic formulae for higher moments or for $L$-functions of higher degree, and very few results are known when the total degree of the $L$-functions involved exceeds four.

As an application of the large sieve, Huxley \cite{Huxley}
obtained the upper bound
\begin{equation}\notag
\sum_{q\leq Q}\,\,\sideset{}{^\flat}\sum_{\chi\bmod q}
|L(1/2,\chi)|^{2k}
\ll Q^2(\log Q)^{k^2},
\qquad k\in\{1,2,3,4\},
\end{equation}
where $\flat$ denotes restriction to even primitive characters,
while $*$ denotes restriction to primitive characters.

The upper bound for the sixth moment was turned into an
asymptotic by Conrey--Iwaniec--Soundararajan \cite{CIS} with
an additional short average in the $t$-aspect. A similar
asymptotic formula for the eighth moment was obtained by
Chandee--Li \cite{CL} conditionally on the Generalised Riemann
Hypothesis and subsequently by
Chandee--Li--Matom\"aki--Radziwi{\l}{\l} \cite{CLMR8}
unconditionally.
In the same spirit, we have the recent work of
Conrey--Kwan--Lin--Turnage-Butterbaugh \cite{CKLT}, who obtain,
under a mild hypothesis on the Hecke coefficients, the fully
cuspidal analogue of the sixth moment by considering a mixed
moment of two $GL(3)$ forms, but again with an additional
non-trivial average in the $t$-aspect.
The $t$-average gets rid of the highly unbalanced sums arising
from the approximate functional equation, the estimation of
which lies at the heart of the present paper.

Chandee--Li--Matom\"aki--Radziwi{\l}{\l} \cite{CLMR} were
recently able to remove the additional $t$-average in the sixth moment work
of \cite{CIS} by dealing with
the resulting unbalanced sums using the spectral theory of $GL(2)$.
We also mention the recent preprint of Chen--Lin \cite{ChenLin},
who, conditionally on Selberg's eigenvalue conjecture and with an additional factorisation condition on the moduli, obtain an asymptotic formula for an analogue of the sixth moment in
which the fourth power of the absolute value of the Dirichlet
$L$-function is replaced by the square of the absolute value
of the twisted $L$-function of a fixed holomorphic Hecke cusp
form for $SL(2,\mathbb Z)$. We became aware of their preprint while
preparing the present manuscript.

In this paper, we consider a new family in the degree six case,
involving a mixed moment of $GL(3)$, $GL(2)$ and $GL(1)$
$L$-functions.


We consider a family of moduli admitting a small prime factor
of suitable size. More precisely, let $\delta>0$ be a small
fixed constant and put
\begin{equation}\notag
\mathcal Q_1=
\{Q^\delta<q_1\leq 2Q^\delta:q_1\text{ is prime}\},
\qquad
\mathcal Q_2=
\{q_2\in\mathbb N:Q^{1-\delta}/2\leq q_2\leq 2Q^{1-\delta}\}.
\end{equation}
We write $\mathcal Q=\mathcal Q_1\mathcal Q_2$, with the
convention that the moduli are counted with multiplicity.
Let $\Psi$ be a fixed smooth function compactly supported
in $(1,2)$.

Our main result is the following.

\begin{theorem}\label{mainthm}
Let $\pi$ be a fixed Hecke--Maass cusp form for $SL(3,\mathbb Z)$
and $f$ a fixed Hecke cusp form for $SL(2,\mathbb Z)$, either
holomorphic or Maass.
Suppose that $0<\delta<1/3056$. Then, for any $\varepsilon>0$,
we have
\begin{equation}\notag
\begin{aligned}
&\sum_{q\in\mathcal Q}\Psi(q/Q)
\sideset{}{^\flat}\sum_{\chi\bmod q}
L(1/2,\pi\times\chi)
\overline{L(1/2,f\times\chi)}
\overline{L(1/2,\chi)}
\\
&\qquad=
\mathfrak C_{\pi,f}\,
\widetilde\Psi(2)Q^2
\sum_{q_1\in\mathcal Q_1}\frac1{q_1}
+
O_{\pi,f,\Psi,\varepsilon}
\left(Q^{2-\kappa+\varepsilon}\right),
\end{aligned}
\end{equation}
where
\begin{equation}\notag
\kappa=\min\left\{
\frac{\delta}{4},
\frac{1-3056\delta}{1088}
\right\}.
\end{equation}
Here $\widetilde\Psi$ denotes the Mellin transform of $\Psi$
and $\mathfrak C_{\pi,f}$ is an explicit constant given in
\eqref{mainconstant}.
\end{theorem} In principle, our approach can be extended to cover the full dyadic range of moduli $q\sim Q$ using the spectral theory of $GL(3)$ as an additional input, as outlined in Section \ref{remove} of the proof sketch. For simplicity of exposition, we leave this extension for future work.

As an application of the arguments leading to Theorem \ref{mainthm},
we obtain a simultaneous non-vanishing result. In this direction,
simultaneous non-vanishing of the central values of $GL(2)$ and
$GL(1)$ twists was established by Liu \cite{Liu} and
Das--Khan \cite{DK}, and more recently, that of $GL(3)$ and
$GL(1)$ twists by Li--Li--Lin \cite{LLL} and
Ghosh--Mitra \cite{ghoshmitra}. We obtain simultaneous
non-vanishing of all three central $L$-values.

\begin{coro}\label{simnonvan}
Let $\pi$ be a fixed Hecke--Maass cusp form for $SL(3,\mathbb Z)$
and $f$ a fixed Hecke cusp form for $SL(2,\mathbb Z)$, either
holomorphic or Maass.
Then there exist infinitely many even primitive Dirichlet
characters $\chi$ such that
\begin{equation}\notag
L(1/2,\pi\times\chi)
L(1/2,f\times\chi)
L(1/2,\chi)\neq 0.
\end{equation}
\end{coro}

Theorem \ref{mainthm} in its present form does not directly imply
the above non-vanishing result, since the two terms in the constant
$\mathfrak C_{\pi,f}$ in \eqref{mainconstant}, which involves the root number of $\pi$ and $f$ can potentially cancel each other.
To fix this, following an idea of
Blomer--Fouvry--Kowalski--Michel--Mili\'cevi\'c--Sawin (see \cite[Lemma 7.12 and Remark 7.13]{BFKMMS}),
we start with a twisted version of the above moment to break
the symmetry between the two contributions to $\mathfrak C_{\pi,f}$. We outline the modifications needed to deduce Corollary \ref{simnonvan} in Section \ref{nonvanishing}.

\medskip
Though we have not carried out the details, by taking both $\pi$ and $f$ to be Eisenstein series and  doing a careful analysis of the residues arising from the contour shifts, our arguments should recover the sixth moment result of
Chandee--Li--Matom\"aki--Radziwi{\l}{\l} \cite{CLMR} for
\begin{equation}\notag
\sum_{q\in\mathcal Q}\Psi(q/Q)
\sideset{}{^\flat}\sum_{\chi\bmod q}
|L(1/2,\chi)|^6,
\end{equation}
albeit with an additional factorisation condition on the moduli.
Similarly, taking $\pi=g\boxplus\mathbf 1$, where $g$ is a
$GL(2)$ cusp form, the proof easily adapts to obtain an asymptotic formula
for the mixed moment
\begin{equation}\notag
\sum_{q\in\mathcal Q}\Psi(q/Q)
\sideset{}{^\flat}\sum_{\chi\bmod q}
L(1/2,g\times\chi)
\overline{L(1/2,f\times\chi)}
|L(1/2,\chi)|^2.
\end{equation}
As pointed out above, an asymptotic formula for the latter in the special case where
$f=g$ is holomorphic has recently been obtained by Chen--Lin \cite{ChenLin} conditionally on
Selberg's eigenvalue conjecture. 

The main ingredients of our proof are the Kuznetsov formula
followed by the spectral large sieve and, more importantly,
a recent estimate of Dasgupta--Leung--Young \cite{DLY}
for bilinear sums involving Kloosterman sums.

Note that the argument of Chandee--Li--Matom\"aki--Radziwi{\l}{\l}
\cite{CLMR} crucially uses the factorisation
\begin{equation}\notag
d_3(n)\approx
\sum_{\substack{n_1n_2=n\\n_2\gg n^{2/3}}}
d(n_2).
\end{equation}
Such a rearrangement  is not available to us. We instead have
\begin{equation}\notag
(1\star\lambda_f)(n)
=
\sum_{n_1n_2=n}\lambda_f(n_2),
\end{equation}
where the length of the $GL(2)$ sum can be  small.
It is precisely in this situation that we appeal to the result
of Dasgupta--Leung--Young \cite{DLY} after some initial transformation.

We would also like to stress that in both \cite{CLMR} and \cite{ChenLin}, the possible presence of exceptional eigenvalues creates a difficulty, owing to which \cite{CLMR} requires a refinement of the spectral large sieve and \cite{ChenLin} assumes Selberg's eigenvalue conjecture. We resolve this issue by crucially using the strength of Dasgupta--Leung--Young's estimate \cite{DLY} to close the gap between the ranges covered by the Kuznetsov argument and our reduction to bilinear sums of Kloosterman sums. In particular, our argument requires $\theta<1/8$, which is just within reach of the Kim--Sarnak bound $\theta=7/64$.

\subsection*{Notations}
In this paper the notation $\alpha\ll A$ will mean that for any $\epsilon>0$, there is a constant $c$ such that $|\alpha|\leq cAQ^{\epsilon}$. The dependence of the constant on $\epsilon$, when occurring, will be ignored. We will follow the usual $\epsilon$-convention : the letter $\epsilon$ denotes sufficiently small positive quantity that may change from line to line.  We will also use the phrase ``negligible error'' by which we mean an error term $O_{B}(Q^{-B})$ for an arbitrary $B>0$.

\subsection*{Acknowledgements}The author thanks the Indian Institute of Technology Kanpur for providing an excellent research environment and acknowledges financial support from ANRF through the Ramanujan Fellowship (RJF/2025/000357).

\subsection*{AI declaration} AI was used solely for English language polishing in the final draft. All other aspects of the work, including the mathematical ideas, proofs, and exposition are entirely due to the author.

\section{Proof sketch}
For notational convenience, throughout the paper we put
$\Pi=\mathbf 1\boxplus f$, so that
\begin{equation}\notag
L(s,\Pi\times\chi)
=L(s,f\times\chi)L(s,\chi).
\end{equation}

We wish to obtain an asymptotic formula for
\begin{equation}\notag
\mathcal S=
\sum_{q\in\mathcal Q}\sideset{}{^\flat}\sum_{\chi(q)}
L(1/2,\pi\times\chi)
\overline{L(1/2,\Pi\times\chi)}
\end{equation}
with a main term of size roughly $Q^2$ and an error
$O(Q^{2-\kappa})$, for some $\kappa>0$.
Applying the balanced approximate functional equation to both
the $L$-values and removing the diagonal contribution, it is
enough to obtain
\begin{equation}\notag
\sup_{M,N\leq Q^{3/2}}
\frac{|S(M,N)|+|C(M,N)|}{\sqrt{MN}}
\ll Q^{2-\kappa},
\end{equation}
for sums of the form
\begin{equation}\notag
\begin{aligned}
S(M,N)
&=
\sum_{q\in\mathcal Q}\sideset{}{^\flat}\sum_{\chi(q)}
\sum_{\substack{m\sim M,\ n\sim N\\m\neq n}}
A(m)B(n)\chi(m)\overline{\chi(n)},
\\
C(M,N)
&=
\sum_{q\in\mathcal Q}\sideset{}{^\flat}\sum_{\chi(q)}
\overline{\varepsilon(\Pi,\chi)}
\sum_{m\sim M}\sum_{n\sim N}
A(m)B(n)\chi(m)\chi(n).
\end{aligned}
\end{equation}
Here $A(m)=A_\pi(1,m)$ and $B(n)=(1\star\lambda_f)(n)$.
Let $\eta>0$ be a small auxiliary parameter, to be chosen
suitably at the end of the proof. Throughout this sketch we suppress the additional choice of sign in the congruence conditions arising from the restriction to even
characters.

\subsection{Handling $S(M,N)$ using divisor switching}

Put $Z=\max(M,N)$. Orthogonality of characters essentially
gives $m-n=qc$, where $0<|c|\ll Z/Q$.
The main observation here is that, since $Z\leq Q^{2-\eta}$,
the complementary divisor $c$ is smaller than $q$.
Thus, switching the roles of $q$ and $c$ and detecting the
resulting congruence condition once again using multiplicative
characters, we get, in the generic range $|m-n|\asymp Z$,
\begin{equation}\notag
S(M,N)\approx
\frac{Q^2}{Z}
\sum_{c\sim Z/Q}\sum_{\chi(c)}
\left(\sum_{m\sim M}A(m)\chi(m)\right)
\left(\sum_{n\sim N}B(n)\overline{\chi(n)}\right).
\end{equation}
Using Mellin inversion and a contour shift, we roughly get
\begin{equation}\notag
\sum_{m\sim M}A(m)\chi(m)
\approx M^{1/2}L(1/2,\pi\times\chi),
\end{equation}
and similarly for the $n$-sum. Thus, applying Cauchy--Schwarz
and using the second moment estimate
\begin{equation}\notag
\sum_{c\sim Z/Q}\sum_{\chi(c)}
|L(1/2,\omega\times\chi)|^2
\ll (Z/Q)^2,
\qquad \omega=\pi\text{ or }\Pi,
\end{equation}
which follows from the approximate functional equation and
the usual multiplicative large sieve, we obtain
\begin{equation}\notag
S(M,N)\ll
\sqrt{MN}\frac{Q^2}{Z}
\left(\frac ZQ\right)^2
=Z\sqrt{MN},
\end{equation}
which gives the desired power saving.
\subsection{The cross terms $C(M,N)$}

\subsubsection{\textbf{Dualising and returning to $S(M,N)$.}}
Suppose that one of $M$ or $N$, say $M$, exceeds
$Q^{1+\eta}$. In this case, we dualise the $m$-sum using
the $GL(3)$ functional equation, essentially reducing us to
\begin{equation}\notag
\frac{C(M,N)}{\sqrt{MN}}
\rightsquigarrow
\frac{S(Q^3/M,N)}{\sqrt{(Q^3/M)N}}.
\end{equation}
Since $Q^3/M\leq Q^{2-\eta}$, we may once again appeal to
the estimate obtained using divisor switching.

\subsubsection{\textbf {Combining the two variables and lowering
the conductor.}}
Now suppose that one of $M$ or $N$ is $\ll Q^{1-2\eta}$.
In view of the previous case, we may assume that
$MN\ll Q^{2-\eta}$. Using the evaluation
$\varepsilon(\Pi,\chi)\sim\tau(\chi)^3/q^{3/2}$ of the
root number and executing the character sum, we roughly get
\begin{equation}\notag
C(M,N)\approx
Q^{1/2}
\sum_{q\in\mathcal Q}
\sum_{m\sim M}\sum_{n\sim N}
A(m)B(n)\operatorname{Kl}_3(mn,1,q),
\end{equation}
where $\operatorname{Kl}_3$ denotes the normalised
hyper-Kloosterman sum. Observe that the argument of the
hyper-Kloosterman sum depends on the product $mn$.
The natural next step is to combine these two variables
into a single variable $\ell=mn$ of length $MN$ and apply
Cauchy--Schwarz to remove the coefficients, followed by
Poisson summation in $\ell$. However, doing so directly
leaves us at the boundary of the required saving in the
off-diagonal contribution.

It is here that we exploit the factorisation
$\mathcal Q=\mathcal Q_1\mathcal Q_2$ and lower the
conductor of the off-diagonal sum. For each fixed $q_1\in\mathcal Q_1$, with
$q_1\asymp Q^\delta$, we apply Cauchy--Schwarz,
keeping the $q_1$ and $\ell$ variables outside. This gives
\begin{equation}\label{factorcs}
C(M,N)
\ll Q^{1/2}(MN)^{1/2}
\sum_{q_1\in\mathcal Q_1}
\left(
\sum_{\ell\sim MN}
\left|
\sum_{q_2\in\mathcal Q_2}
\operatorname{Kl}_3(\ell,1,q_1q_2)
\right|^2
\right)^{1/2}.
\end{equation}
Opening the absolute value square, the diagonal $q_2=q_2'$
gives the contribution
\begin{equation}\label{sketchdia}
\ll Q^{1/2}(MN)^{1/2}Q^\delta
(MNQ^{1-\delta})^{1/2}
\ll (MN)^{1/2}Q^{2-(\eta-\delta)/2}.
\end{equation}
This yields the desired saving provided $\eta>\delta$.

For the off-diagonal, Poisson summation in $\ell$ modulo
$q_1q_2q_2'\asymp Q^{2-\delta}$, assuming square-root
cancellation in the resulting character sums,
gives the contribution
\begin{equation}\notag
\ll Q^{1/2}(MN)^{1/2}Q^\delta
\left(
Q^{2(1-\delta)}Q^{(2-\delta)/2}
\right)^{1/2}
\ll (MN)^{1/2}Q^{2-\delta/4},
\end{equation}
which gives the desired power saving for any fixed $\delta>0$.

\subsection{The critical case $M,N\sim Q$}

We are thus left with the case
$Q^{1-2\eta}\ll M,N\ll Q^{1+\eta}$.
For simplicity, let us assume that $M,N\sim Q$ which captures the main ideas of our argument. While the
previous cases can be handled using ideas from earlier works,
the treatment of this critical case constitutes the main
novelty of the paper.

We once again apply the $GL(3)$ functional equation,
this time in the $n$-sum, to get
\begin{equation}\notag
\frac{C(M,N)}{\sqrt{MN}}
\rightsquigarrow
\frac{S(M,Q^3/N)}{\sqrt{M(Q^3/N)}}.
\end{equation}
Notice that the dual length $Q^3/N$ is now of size $Q^2$,
precisely where the divisor switching argument ceases to
give a saving. We thus need a power saving over the bound
$S(Q,Q^2)\ll Q^{7/2}$.

Detecting the congruence condition arising from the
orthogonality of multiplicative characters using additive
characters and opening up the convolution
$B=1\star\lambda_f$, we obtain
\begin{equation}\label{sketchcritical}
S(Q,Q^2)\approx
\sum_{q\sim Q}\,\,\sideset{}{^*}\sum_{a\bmod q}
\sum_{\substack{m\sim Q\\n_1n_2\sim Q^2}}
A(m)\lambda_f(n_2)
e\left(\frac{a(m-n_1n_2)}{q}\right).
\end{equation}
Dividing into dyadic blocks $n_1\sim N_1$ and
$n_2\sim N_2$, with $N_1N_2\asymp Q^2$, the remaining
analysis depends on the relative sizes of $N_1$ and $N_2$.

\subsubsection{\textbf{The case when $N_1$ is small : Kuznetsov with level and the spectral large seive.}}
Since the $GL(2)$ length is bigger, it is natural to first
apply $GL(2)$ Voronoi in the $n_2$-sum. The dual length
is now $Q^2/N_2\asymp N_1$. Executing the $a$-sum,
we arrive at
\begin{equation}\notag
\begin{aligned}
S(Q,Q^2)
\rightsquigarrow{}&
\frac{Q}{N_1}
\sum_{q\sim Q}\sum_{m\sim Q}
\sum_{n_1\sim N_1}\sum_{n_2\sim N_1}
A(m)\lambda_f(n_2)
S(\overline{n_1}n_2,m;q).
\end{aligned}
\end{equation}

We next execute the sum of Kloosterman sums using the
Kuznetsov formula of level $n_1$. The usual square-root
saving from the Kuznetsov formula is partly lost here
due to the presence of the level of size $N_1$.
However, we do gain from the remaining $m$- and $n_2$-sums
and the average over the level $n_1$ via the spectral
large sieve. Indeed, one roughly gets
\begin{equation}\notag
\sum_{q\sim Q}S(\overline{n_1}n_2,m;q)
\rightsquigarrow
\frac{Q}{\sqrt{N_1}}
\sum_{\substack{\phi_j\text{ of level }n_1\\|\nu_j|\ll1}}
Q^{i\nu_j}\lambda_j(n_2)\lambda_j(m),
\end{equation}
where $1/4+\nu_j^2$ is the eigenvalue of $\phi_j$.
Since the argument of the Bessel function is of size
$\sqrt{QN_1}/(Q\sqrt{N_1})=1/\sqrt Q$, the spectral
parameter is essentially bounded. However, in the presence
of exceptional eigenvalues, the factor $Q^{i\nu_j}$ may
contribute as much as $Q^\theta$, where $\theta=7/64$
by Kim--Sarnak \cite{kimdar}.

Thus, applying Cauchy--Schwarz followed by the spectral
large sieve, we obtain
\begin{equation}\notag
\begin{aligned}
S(Q,Q^2)
&\ll
\frac{Q^{2+\theta}}{N_1^{3/2}}
\sum_{n_1\sim N_1}
\sum_{\substack{\phi_j\text{ of level }n_1\\|\nu_j|\ll1}}
\Bigg|\sum_{n_2\sim N_1}
\lambda_f(n_2)\lambda_j(n_2)\Bigg|
\Bigg|\sum_{m\sim Q}A(m)\lambda_j(m)\Bigg|
\\
&\ll
\frac{Q^{2+\theta}}{N_1^{3/2}}
(N_1^2\cdot N_1+N_1\cdot N_1^2)^{1/2}
(N_1^2\cdot Q+N_1\cdot Q^2)^{1/2}
\\
&\ll Q^{3+\theta}N_1^{1/2},
\end{aligned}
\end{equation}
where in the last step we used $N_1\ll Q$.
Recalling that we need to beat $Q^{7/2}$, the above
argument is satisfactory whenever
\begin{equation}\label{sketchkuz}
Q^{3+\theta}N_1^{1/2}<Q^{7/2}
\quad\Longleftrightarrow\quad
N_1<Q^{1-2\theta}.
\end{equation}

\subsubsection{\textbf{The case $N_1>Q^{1-2\theta}$ : Reciprocity
and a bilinear sum involving Kloosterman sums.}}
This time, we apply Poisson summation in the $n_1$-sum
in \eqref{sketchcritical}, getting
\begin{equation}\notag
S(Q,Q^2)
\rightsquigarrow
N_1\sum_{q\sim Q}
\sum_{\substack{m\sim Q\\
n_2\sim Q^2/N_1\\
n_1\sim Q/N_1}}
A(m)\lambda_f(n_2)
e\left(\frac{\overline{n_2}n_1m}{q}\right).
\end{equation}
We next apply reciprocity to write
\begin{equation}\notag
e\left(\frac{\overline{n_2}n_1m}{q}\right)
=
e\left(-\frac{\overline q\,n_1m}{n_2}\right)
e\left(\frac{n_1m}{qn_2}\right).
\end{equation}
Since $n_1m/(qn_2)\ll1/Q$, we absorb the second factor
into the smooth weight function and apply Poisson summation
in $q$ modulo $n_2$. The generic non-zero frequencies give
\begin{equation}\notag
\begin{aligned}
S(Q,Q^2)
\rightsquigarrow
\frac{N_1^2}{Q}
\sum_{\widetilde q\sim Q/N_1}
\sum_{n_1\sim Q/N_1}
\sum_{m\sim Q}
\sum_{n_2\sim Q^2/N_1}
A(m)\lambda_f(n_2)S(mn_1,\widetilde q;n_2).
\end{aligned}
\end{equation}
Once again, using the Selberg identity, we may essentially
combine the three variables $m,n_1,\widetilde q$ into a
single variable $\ell=mn_1\widetilde q$, getting a bilinear
sum of the form
\begin{equation}\label{sketchbilinear}
\frac{N_1^2}{Q}
\sum_{n_2\sim Q^2/N_1}
\sum_{\ell\sim Q(Q/N_1)^2}
\alpha(\ell)\beta(n_2)S(\ell,1;n_2).
\end{equation}
A trivial estimation at this stage using the Weil bound gives
\begin{equation}\notag
S(Q,Q^2)
\ll
\frac{N_1^2}{Q}
Q\left(\frac{Q}{N_1}\right)^2
\left(\frac{Q^2}{N_1}\right)^{3/2}
=\frac{Q^5}{N_1^{3/2}},
\end{equation}
which is satisfactory whenever $$N_1>Q.$$
Thus, comparing with \eqref{sketchkuz}, even assuming
Selberg's eigenvalue conjecture ($\theta=0$), we still
need some additional saving in \eqref{sketchbilinear}
to cover the boundary case $N_1\sim Q$.

\subsubsection{\textbf{The bilinear sum estimate of
Dasgupta--Leung--Young.}}
It is here that we appeal to a recent estimate of \cite{DLY}. In fact, in view of the possible presence of exceptional eigenvalues in the preceding argument, the strength of their estimate is crucial for us. In our setting, \cite[Theorem 4.10]{DLY} essentially gives
\begin{equation}\notag
\begin{aligned}
\sum_{c\sim C}\sum_{\ell\sim L}
\alpha(\ell)\beta(c)S(\ell,1;c)\ll
LC^{3/2}
\left(
C^{-1/2}+\frac{C^{1/2}}{L^{3/4}}+L^{-1/4}
\right).
\end{aligned}
\end{equation}
In our case, $C\asymp Q^2/N_1$ and
$L\asymp Q(Q/N_1)^2$. Since we may now assume
$N_1\leq Q$, we have $C\ll L\ll C^2$, so that the
third term dominates. Consequently, we obtain an additional
saving of $L^{1/4}\asymp Q^{3/4}/N_1^{1/2}$ over the
Weil bound, giving
\begin{equation}\notag
S(Q,Q^2)
\ll
\frac{Q^5}{N_1^{3/2}}
\frac{N_1^{1/2}}{Q^{3/4}}
=
\frac{Q^{17/4}}{N_1}.
\end{equation}
This suffices whenever
\begin{equation}\label{sketchdly}
\frac{Q^{17/4}}{N_1}<Q^{7/2}
\quad\Longleftrightarrow\quad
N_1>Q^{3/4}.
\end{equation}

Finally, comparing \eqref{sketchkuz} and \eqref{sketchdly},
we see that the two ranges overlap provided
\begin{equation}\notag
Q^{3/4}<Q^{1-2\theta}
\quad\Longleftrightarrow\quad
\theta<\frac18.
\end{equation}
Fortunately, the Kim--Sarnak bound gives
$\theta=7/64<1/8$, and we are done.

\subsection{Removing the factorisation of the moduli using $GL(3)$ spectral theory.}\label{remove} Continuing the discussion from \eqref{factorcs}, without the factorisation,
we would keep the entire $q$-sum inside the absolute value square
and obtain
\begin{equation}\notag
C(M,N)
\ll Q^{1/2}(MN)^{1/2}
\left(
\sum_{\ell\sim MN}
\Bigg|
\sum_{q\sim Q}
\operatorname{Kl}_3(\ell,1,q)
\Bigg|^2
\right)^{1/2}.
\end{equation}
By positivity, we may extend the $\ell$-sum to the length
length $X=Q^{2-\eta}$. Opening the absolute value square, the
diagonal contribution is same as \eqref{sketchdia}. For the off-diagonal, Poisson
summation in $\ell$ modulo $qq'$ gives the contribution
\begin{equation}\label{sketchoffdia}
\ll Q^{1/2}(MN)^{1/2}
\left(
\frac{X}{Q^2}
\sum_{0<|h|\ll Q^2/X}
\sum_{q,q'\sim Q}
\mathfrak C(h;q,q')
\right)^{1/2},
\end{equation}
where
\begin{equation}\notag
\mathfrak C(h;q,q')
=
\sideset{}{^*}\sum_{a\bmod qq'}
\operatorname{Kl}_3(a,1,q)
\overline{\operatorname{Kl}_3(a,1,q')}
e\left(\frac{ah}{qq'}\right).
\end{equation}
Note that the character sum vanishes unless $(q,q')\mid h$.
Assuming square-root cancellation in the character sum as before,
we get
\begin{equation}\notag
\ll Q^{1/2}(MN)^{1/2}
\left(
\frac{X}{Q^2}\frac{Q^2}{X}Q^2Q
\right)^{1/2}
=(MN)^{1/2}Q^2,
\end{equation}
which hits the boundary, and any further power saving in the
$q$- or $q'$-sum in \eqref{sketchoffdia} would suffice.
Now observe that in the generic case $(q,q')=(qq',h)=1$,
executing the $a$-sum, we essentially get
\begin{equation}\notag
\mathfrak C(h;q,q')
\rightsquigarrow
S(1,-\overline hq';q)
S(1,\overline hq;q')
=S(-\overline h,\overline h,1,1;q,q'),
\end{equation}
where the last expression is precisely the long Weyl element
$GL(3)$ Kloosterman sum.

This brings us to the setting of the arithmetic Kuznetsov formula
of Buttcane. Indeed, when $h=1$, \cite[Theorem 4]{Buttcane}
essentially gives the estimate
\begin{equation}\notag
\sum_{q,q'\sim Q}
S(-1,1,1,1;q,q')
\ll Q^{2+2\theta_3+\varepsilon},
\end{equation}
where the moduli sums are smooth and $\theta_3<1/2$ is an
admissible exponent towards the Ramanujan conjecture
for $GL(3)$. This saves $Q^{1-2\theta_3}$ over the trivial bound
$Q^3$.

In our case, we have an additional inverse factor in the
arguments of the Kloosterman sum and some additional congruence
conditions on the moduli arising from separating the common
prime factors of $q,q'$. Note, however, that $(q,q')\mid h$
and $|h|\ll Q^\eta$. Furthermore, the contribution from large
prime-power parts of the moduli supported on the primes dividing
$h$ can be estimated trivially. Thus, all the additional parameters
can be taken to be arbitrarily small powers of $Q$.

Consequently, an extension of Buttcane's estimate of the form
\begin{equation}\notag
\mathop{\sum\sum}_{\substack{c_1,c_2\sim Q\\
c_1\equiv b_1\bmod L\\
c_2\equiv b_2\bmod L\\
(c_1c_2,h)=1}}
S\left(m_1\overline h,m_2\overline h,1,1;c_1,c_2\right)
\ll
(|h|L|m_1m_2|)^A Q^{3-\kappa+\varepsilon},
\end{equation}
for some absolute constants $A,\kappa>0$, uniformly in $b_1,b_2$,
allowing an arbitrary polynomial loss in the additional parameters
$h,L,m_1,m_2$, would suffice to give the desired power saving
upon choosing $\eta$ sufficiently small, and thereby remove the
factorisation condition on the moduli. We do not pursue this here.

\section{Approximate functional equation and the initial reduction}

We are interested in obtaining an asymptotic formula for the sum
\begin{equation}\label{origsum}
\mathcal S=
\sum_{q\in\mathcal Q}\Psi(q/Q)
\sideset{}{^\flat}\sum_{\chi\bmod q}
L(1/2,\pi\times\chi)
\overline{L(1/2,\Pi\times\chi)},
\end{equation}
where $\mathcal Q=\mathcal Q_1\mathcal Q_2$, $\pi$ is a Hecke--Maass
cusp form for $SL(3,\mathbb Z)$ and $\Pi=\mathbf1\boxplus f$. We write
\begin{equation}\notag
A(m)=A_{\pi}(1,m),
\qquad
B(n)=A_{\Pi}(1,n)=(1\star\lambda_f)(n)
\end{equation}
for the corresponding coefficients.

Throughout the proof, we work with $f$ a Maass cusp form. The same argument goes through
for a holomorphic Hecke cusp form of fixed weight with the usual
modifications to the Bessel kernel in the $GL(2)$ Voronoi formula.

Applying the approximate functional equation
(see \cite[Theorem 8.3.3]{Gol06}), we obtain, for $\varpi\in\{\pi,\Pi\}$,
\begin{equation}\label{approxfe}
\begin{aligned}
L(1/2,\varpi\times\chi)
=
\sum_{n\geq1}
\frac{A_{\varpi}(1,n)\chi(n)}{\sqrt n}
V_{\varpi}\left(\frac{n}{q^{3/2}}\right)+
\varepsilon(\varpi,\chi)
\sum_{n\geq1}
\frac{A_{\varpi}(n,1)\overline{\chi(n)}}{\sqrt n}
V_{\varpi}^*\left(\frac{n}{q^{3/2}}\right),
\end{aligned}
\end{equation}
where $V_{\varpi},V_{\varpi}^*$ are smooth functions satisfying
\begin{equation}\label{afeweight}
V_{\varpi}(x)=
\begin{cases}
1+O_A(x^A),&0<x\leq1,\\
O_A(x^{-A}),&x\geq1,
\end{cases}
\qquad
x^jV_{\varpi}^{(j)}(x)\ll_{j,A}(1+x)^{-A},
\end{equation}
and similarly for $V_{\varpi}^*(x)$. 

Since we are restricting ourselves to even primitive characters,
the weight functions $V_\varpi$ and $V_\varpi^*$ are
independent of $\chi$.

Writing $\widetilde\tau_q(\chi)=q^{-1/2}\tau_q(\chi)$ for the
normalised Gauss sum, we use the root number evaluations
\begin{equation}\label{rootnumber}
\varepsilon(\pi,\chi)
=
\varepsilon(\pi)\widetilde\tau_q(\chi)^3,
\qquad
\varepsilon(\Pi,\chi)
=
\varepsilon(f)\widetilde\tau_q(\chi)^3.
\end{equation}
In particular, since $\chi$ is primitive, we have
\begin{equation}\notag
\varepsilon(\pi,\chi)
\overline{\varepsilon(\Pi,\chi)}
=
\varepsilon(\pi)\overline{\varepsilon(f)}.
\end{equation}

Substituting the approximate functional equations in \eqref{origsum}, expanding the product and separating the diagonal terms $m=n$ from the two sums involving
$\chi(m)\overline{\chi(n)}$ and $\overline{\chi(m)}\chi(n)$,
we obtain
\begin{equation}\label{momentdecomp}
\mathcal S=
\mathcal D+\mathcal O_1+\mathcal O_2
+\mathcal C_1+\mathcal C_2,
\end{equation}
where $\mathcal D$ denotes the diagonal contribution,
$\mathcal O_1,\mathcal O_2$ denote the corresponding off-diagonal
contributions, and $\mathcal C_1,\mathcal C_2$ denote the contributions
from the two cross terms.

Dividing in dyadic blocks $m\sim M$ and $n\sim N$, the sums $\mathcal O_i,\mathcal C_i\ (i=1,2)$ takes form
\begin{equation}\label{momentdyadic}
\begin{aligned}
\mathcal O_1,\mathcal O_2
\ll
Q^\varepsilon
\sup_{M,N\ll Q^{3/2+\varepsilon}}
\frac{|S(M,N)|}{\sqrt{MN}},\qquad
\mathcal C_1,\mathcal C_2
&\ll
Q^\varepsilon
\sup_{M,N\ll Q^{3/2+\varepsilon}}
\frac{|C(M,N)|}{\sqrt{MN}},
\end{aligned}
\end{equation}
where,
\begin{equation}\label{offdiagS}
\begin{aligned}
S(M,N)
=
\sum_{q\in\mathcal Q}\Psi(q/Q)
\sideset{}{^\flat}\sum_{\chi\bmod q}
\sum_{\substack{m,n\geq1\\m\neq n}}
A(m)\overline{B(n)}
\chi(m)\overline{\chi(n)}
V_0(m/M)W(n/N)
\end{aligned}
\end{equation}
and
\begin{equation}\label{crossC}
\begin{aligned}
C(M,N)
=
\sum_{q\in\mathcal Q}\Psi(q/Q)
\sideset{}{^\flat}\sum_{\chi\bmod q}
\widetilde{\tau}_q(\overline\chi)^3
\sum_{m,n\geq1}
A(m)B(n)\chi(mn)
V_0(m/M)W(n/N).
\end{aligned}
\end{equation}We write $S^{\mathrm{full}}(M,N)$ for the sum in \eqref{offdiagS}
with the diagonal $m=n$ included. We use the same notation for the
corresponding sums with the coefficients and characters conjugated.

We make the following observation which will be used throughout.
Using
\begin{equation}\notag
\mathbf1_{\chi(-1)=1}=\frac{1+\chi(-1)}2,
\end{equation}
we can express the sums over even primitive characters in
\eqref{offdiagS} and \eqref{crossC} as a linear combination
of two sums over all primitive characters. The additional
factor $\chi(-1)$ simply replaces $m-n$ by $m+n$ in the
resulting congruence conditions and Ramanujan sums, and $mn$
by $-mn$ in the resulting hyper-Kloosterman sums.

Since our arguments extend uniformly to either choice of
sign, in the proofs of the three propositions below we shall
work with sums over all primitive characters and consider
only one of the two signs for simplicity.

\subsection{Statement of the main estimates} We first state the key estimates established in this paper for the sums \eqref{offdiagS} and \eqref{crossC}, which together cover all the ranges required to obtain the asymptotic formula. We prove them in
Sections~\ref{sec:switch}, \ref{sec:cross} and
\ref{sec:critical}--\ref{combine}, respectively.

\begin{proposition}[Divisor switching]\label{divswitchfb}
Suppose that $\max\{M,N\}\leq Q^2$.
For the off-diagonal sum in \eqref{offdiagS}, we have
\begin{equation}\label{divswitchrecall}
\frac{|S(M,N)|}{Q^2\sqrt{MN}}
\ll
Q^\varepsilon
\left(
Q^\delta\frac{\max\{M,N\}}{Q^2}
\right)^{1/6}.
\end{equation}
\end{proposition}

\begin{proposition}[The cross terms]\label{crossbound}
For the sum in \eqref{crossC}, we have
\begin{equation}\label{crossrecall}
\frac{|C(M,N)|}{Q^2\sqrt{MN}}
\ll
Q^\varepsilon
\left(
Q^{\delta/2}\frac{\sqrt{MN}}{Q}
+Q^{-\delta/4}
\right).
\end{equation}
\end{proposition}

\begin{proposition}[The critical range]\label{Soptimised}
Suppose that $1\leq M\leq N$. Then
\begin{equation}\notag
\begin{aligned}
\frac{|S^{\mathrm{full}}(M,N)|}{Q^2\sqrt{MN}}
\ll{}&
Q^{3\delta/34+\varepsilon}
\max\left\{1,\frac{N}{Q^2}\right\}^{1/2}
\\
&\times
\Bigg(
\left(1+\frac{M}{\sqrt N}\right)
\left(1+\frac NM\right)^{7/32}
\left(
M^{-1/4}+(M/Q^2)^{1/4}
\right)
\Bigg)^{1/34}.
\end{aligned}
\end{equation}
\end{proposition}

For $\mathcal C_1$ and $\mathcal C_2$, suppose that one of $M$ or $N$, say $M$, is slightly larger than $Q$. Then an application of the $GL(3)$ functional equation in the $m$-sum essentially reduces the estimation of $C(M,N)$ to that of $S(Q^3/M,N)$. Since the dual length $Q^3/M$ is now slightly smaller than $Q^2$, we may once again invoke the bound in \eqref{divswitchrecall}. Furthermore, when $MN$ is slightly smaller than $Q^2$, the bound in \eqref{crossrecall} suffices. This leaves us with the critical range in which both $M$ and $N$ are close to $Q$. In this range, we apply the $GL(3)$ functional equation in the $n$-sum, reducing the problem to the estimation of $S(M,Q^3/N)$, where the dual length $Q^3/N$ is now close to $Q^2$. It is precisely in this range that we appeal to Proposition \ref{Soptimised}.

We relate the sums $C(M,N)$ and $S(M,N)$ as follows.
\begin{lemma}\label{crossreduction}
Suppose that $M,N\ll Q^{3/2+\varepsilon}$. We have
\begin{equation}\notag
\begin{aligned}
\frac{|C(M,N)|}{\sqrt{MN}}
&\ll
Q^\varepsilon
\sup_{A\ll Q^{3+\varepsilon}/M}
\frac{|S(A,N)|}{\sqrt{AN}}
+Q^{2-3/64+\varepsilon},
\\
\frac{|C(M,N)|}{\sqrt{MN}}
&\ll
Q^\varepsilon
\sup_{B\ll Q^{3+\varepsilon}/N}
\frac{|S(M,B)|}{\sqrt{MB}}
+Q^{2-3/64+\varepsilon}.
\end{aligned}
\end{equation}
\end{lemma}

\begin{proof}
We first establish the bound involving $S(A,N)$. Putting $V(x)=x^{1/2}V_0(x)$,
applying Mellin inversion and then using the functional equation
of $L(s,\pi\times\chi)$, we obtain
\begin{equation}\label{gl3multfe}
\begin{aligned}
\frac{1}{\sqrt M}
\sum_{m\geq1}
A(m)\chi(m)V_0(m/M)=
\varepsilon(\pi,\chi)
\sum_{a\geq1}
\frac{\overline{A(a)}\overline{\chi(a)}}{\sqrt a}
\mathcal V\left(\frac{aM}{q^3}\right),
\end{aligned}
\end{equation}
where
\begin{equation}\notag
\mathcal V(x)
=
\frac{1}{2\pi i}
\int_{(1)}
\widetilde V(-s)
\frac{
L_\infty(1/2+s,\widetilde\pi\times\overline\chi)
}{
L_\infty(1/2-s,\pi\times\chi)
}
(\pi^3x)^{-s}\,ds,
\end{equation}
and
\begin{equation}\notag
L_\infty(s,\pi\times\chi)
=
\prod_{i=1}^3
\Gamma\left(\frac{s-\mu_i}{2}\right),
\end{equation}
with $\mu_i$ denoting the Langlands parameters of $\pi$.
The corresponding gamma factors for $\widetilde\pi$ are obtained
by replacing $\mu_i$ by $-\mu_i$.

Since $|\Re(\mu_i)|\leq5/14$, we may shift the contour to
$\Re(s)=-1/32$ or arbitrarily far to the right without encountering
any poles of the gamma factors. Using Stirling's formula together with the rapid
decay of $\widetilde V(s)$, we get
\begin{equation}\label{dualweightbd}
x^j\mathcal V^{(j)}(x)
\ll_{j,C}
x^{1/32}(1+x)^{-C}
\end{equation}
for any $j\geq0$ and $C>0$.

Substituting \eqref{gl3multfe} into $C(M,N)$ in
\eqref{crossC} and noting that, by \eqref{rootnumber},
\begin{equation}\notag
\widetilde{\tau}_q(\overline\chi)^3
\varepsilon(\pi,\chi)
=
\varepsilon(\pi),
\end{equation}
we obtain
\begin{equation}\notag
\begin{aligned}
\frac{|C(M,N)|}{\sqrt{MN}}
\ll{}&
\Bigg|
\sum_{q\in\mathcal Q}\Psi(q/Q)
\sideset{}{^\flat}\sum_{\chi\bmod q}
\sum_{a,n\geq1}
\frac{\overline{A(a)}B(n)}{\sqrt{an}}
\overline{\chi(a)}\chi(n)
\mathcal V\left(\frac{aM}{q^3}\right)
W_0(n/N)
\Bigg|,
\end{aligned}
\end{equation}
where $W_0(x)=x^{1/2}W(x)$.

Dividing the $a$-sum into dyadic blocks $a\sim A\ll Q^3/M$  we see that the contribution from $a\neq n$ is
\begin{equation}\label{offdiacont}
\ll
Q^\varepsilon
\sup_{A\ll Q^{3+\varepsilon}/M}
\frac{|S(A,N)|}{\sqrt{AN}}.
\end{equation}

It remains to estimate the contribution from $a=n$ which is 
\begin{equation}\label{diagocont}
\ll Q\sum_{q\in\mathcal{Q}}\Bigg|\sum_{\substack{n\geq1\\(n,q)=1}}
\frac{\overline{A(n)}B(n)}{n}
\mathcal V\left(\frac{nM}{q^3}\right)
W_0(n/N)\Bigg|
\end{equation}Consider the series
\begin{equation}\notag
D_q(s)
=
\sum_{\substack{n\geq1\\(n,q)=1}}
\frac{\overline{A(n)}B(n)}{n^s}
\end{equation} Since $B(p)=1+\lambda_f(p)$, comparing the coefficients of
$p^{-s}$ in the respective Euler factors gives
\begin{equation}\label{diagonalseries}
\begin{aligned}
D_q(s)=
L(s,\widetilde\pi)
L(s,\widetilde\pi\times f)H_q(s),
\end{aligned}
\end{equation}
where, writing $\sigma=\Re(s)$,
\begin{equation}\notag
\begin{aligned}
H_q(s)
=
\prod_{p\mid q}
L_p(s,\widetilde\pi)^{-1}
L_p(s,\widetilde\pi\times f)^{-1}
\prod_{p\nmid q}
\left(1+
O\left(p^{-2(\sigma-\theta_\pi-\theta_f)}\right)
\right).
\end{aligned}
\end{equation}
Since $\theta_\pi+\theta_f<1/2-1/32$, the second product converges
absolutely for $\sigma\geq1-1/32$, while the first is
$\ll Q^\varepsilon$ by the divisor bound.

Thus, applying Mellin inversion and shifting the contour to
$\Re(s)=-1/32$, we deduce  that
\begin{equation}\notag
\begin{aligned}
\sum_{\substack{n\geq1\\(n,q)=1}}
\frac{\overline{A(n)}B(n)}{n}
\mathcal V\left(\frac{nM}{q^3}\right)
W_0(n/N)\ll
Q^\varepsilon
\left(\frac{MN}{Q^3}\right)^{1/32}
N^{-1/32}
\ll Q^{-3/64+\varepsilon},
\end{aligned}
\end{equation}
where in the last inequality we used $M\ll Q^{3/2+\varepsilon}$.
Substituting in \eqref{diagocont} and then combining with \eqref{offdiacont} proves the first part of the Lemma. The second part follows similarly by interchanging the roles of $M$ and $N$.
\end{proof}

\subsection{Proof of Theorem \ref{mainthm}}
Since $M,N\ll Q^{3/2+\varepsilon}$ in \eqref{momentdyadic},
Proposition~\ref{divswitchfb} immediately gives
\begin{equation}\label{offdiagonalbound}
\mathcal O_1,\mathcal O_2
\ll
Q^{2-(1/2-\delta)/6+\varepsilon}.
\end{equation}

Fix an auxiliary parameter $\delta_1>\delta$, to be chosen later.
We divide the estimation of $C(M,N)$ into the following three cases.

\medskip
\noindent
\textbf{Case I. $\max\{M,N\}\geq Q^{1+\delta_1}$.}

Suppose first that $M\geq Q^{1+\delta_1}$. Applying
Lemma \ref{crossreduction} and then using \eqref{divswitchrecall},
we obtain
\begin{equation}\notag
\begin{aligned}
\frac{|C(M,N)|}{Q^2\sqrt{MN}}
&\ll
Q^\varepsilon
\sup_{A\ll Q^{2-\delta_1+\varepsilon}}
\frac{|S(A,N)|}{Q^2\sqrt{AN}}
+Q^{-3/64+\varepsilon}
\\
&\ll
Q^\varepsilon
\left(
Q^{-(\delta_1-\delta)/6}
+Q^{-3/64}
\right).
\end{aligned}
\end{equation}
The case $N\geq Q^{1+\delta_1}$ follows similarly.

\medskip
\noindent
\textbf{Case II. $\max\{M,N\}\leq Q^{1+\delta_1}$ and
$\min\{M,N\}\leq Q^{1-2\delta_1}$.}

Since $MN\leq Q^{2-\delta_1}$, the estimate \eqref{crossrecall}
directly gives
\begin{equation}\notag
\frac{|C(M,N)|}{Q^2\sqrt{MN}}
\ll
Q^\varepsilon
\left(
Q^{-(\delta_1-\delta)/2}
+Q^{-\delta/4}
\right).
\end{equation}

\medskip
\noindent
\textbf{Case III. $Q^{1-2\delta_1}\leq M,N\leq Q^{1+\delta_1}$.}

This is the genuine new case that requires the full machinery used in this paper, culminating in Proposition \ref{Soptimised}. Applying the functional equation in the $n$-sum
using Lemma \ref{crossreduction} to obtain
\begin{equation}\notag
\begin{aligned}
\frac{|C(M,N)|}{Q^2\sqrt{MN}}
\ll{}&
Q^\varepsilon
\sup_{B\ll Q^{2+2\delta_1+\varepsilon}}
\frac{|S(M,B)|}{Q^2\sqrt{MB}}
+Q^{-3/64+\varepsilon}.
\end{aligned}
\end{equation}
The contribution from $B\leq Q^{2-\delta_1}$ is bounded as in
Case I. Thus, it suffices to consider the ranges
\begin{equation}\label{criticalranges}
Q^{1-2\delta_1}\leq M\leq Q^{1+\delta_1},
\qquad
Q^{2-\delta_1}\leq B\ll Q^{2+2\delta_1+\varepsilon}.
\end{equation}
In particular, $M\leq B$. We may therefore apply Proposition \ref{Soptimised}, which gives
\begin{equation}\notag
\frac{|S(M,B)|}{Q^2\sqrt{MB}}
\ll
Q^\varepsilon
F\left(
\left(Q^{3\delta}X^2Y\right)^{1/34}
+Q^{-15/448}
\right),
\end{equation}
where
\begin{equation}\notag
\begin{aligned}
F&=\max\{1,B/Q^2\}^{1/2},
\\
X&=\left(1+\frac{M^{1/2}}{B^{1/4}}\right)
\left(1+\frac BM\right)^{7/64},
\\
Y&=M^{-1/4}+(M/Q^2)^{1/4}.
\end{aligned}
\end{equation}

Using the ranges in \eqref{criticalranges}, we have
\begin{equation}\notag
\begin{aligned}
F\ll Q^{\delta_1+\varepsilon},\,\,
X\ll Q^{3\delta_1/4+(1+4\delta_1)7/64+\varepsilon},\,\,
Y\ll Q^{-1/4+\delta_1/2}.
\end{aligned}
\end{equation}
Consequently,
\begin{equation}\notag
X^2Y\ll Q^{-1/32+3\delta_1+\varepsilon},
\end{equation}
giving
\begin{equation}\notag
\frac{|S(M,B)|}{Q^2\sqrt{MB}}
\ll
Q^\varepsilon
\left(
Q^{-(1/32-3\delta-37\delta_1)/34}
+Q^{-15/448+\delta_1}
\right).
\end{equation}

Combining the above three cases, we arrive at
\begin{equation}\label{crossfinalbd}
\begin{aligned}
\mathcal C_1,\mathcal C_2
\ll Q^{2+\varepsilon}
\left(
Q^{-(\delta_1-\delta)/6}
+Q^{-\delta/4}
+Q^{-(1/32-3\delta-37\delta_1)/34}
\right).
\end{aligned}
\end{equation}

Using \eqref{momentdyadic}, \eqref{offdiagonalbound}, \eqref{crossfinalbd} and
choosing $\delta_1=5\delta/2$, we obtain
\begin{equation}\notag
\mathcal O_i,\mathcal C_i
\ll Q^{2+\varepsilon}
\left(
Q^{-\delta/4}
+Q^{-(1/32-191\delta/2)/34}
\right),
\qquad i=1,2.
\end{equation}
Thus, substituting the above bounds into \eqref{momentdecomp},
we arrive at
\begin{equation}\label{momentasymptotic}
\mathcal S
=
\mathcal D+
O\left(
Q^{2+\varepsilon}
\left(
Q^{-\delta/4}
+Q^{-(1/32-191\delta/2)/34}
\right)
\right).
\end{equation} 

\subsection{Evaluation of the diagonal contribution}
It remains to evaluate the diagonal contribution $\mathcal D$
in \eqref{momentdecomp}. Recall that for $q>2$, the number
of even primitive characters modulo $q$ is given by
\begin{equation}\notag
\varphi_+^*(q)
=
\frac12\left(\varphi^*(q)+\mu(q)\right),
\end{equation}
where $\varphi^*(q)=(\mu\star\varphi)(q)$ is the number of
primitive Dirichlet characters modulo $q$.

Using the Ramanujan bounds on average, the contribution
from the term involving $\mu(q)$ is
$\ll Q^{1+\varepsilon}$. Thus, leaving aside the factor
$\varepsilon(\pi)\overline{\varepsilon(f)}$, the contribution
involving $\overline{\chi(m)}\chi(n)$ is
$\mathcal D_0/2+O(Q^{1+\varepsilon})$, where
\begin{equation}\label{D_0}
\mathcal D_0=
\sum_{q\in\mathcal Q}\varphi^*(q)\Psi(q/Q)
\sum_{\substack{n\geq1\\(n,q)=1}}
\frac{\overline{A(n)}B(n)}{n}
V^*\left(\frac{n}{q^{3/2}}\right),
\end{equation}
with $V^*(x)=V_{\pi}^*(x)\overline{V_{\Pi}^*(x)}$.
We first evaluate the $q$-sum.
Note that 
\begin{equation}\notag
\sum_{\substack{q\geq1\\(q,n)=1}}
\frac{\varphi^*(q)}{q^s}
=
\frac{\zeta(s-1)}{\zeta(s)^2}
\prod_{p\mid n}
\frac{1-p^{1-s}}{(1-p^{-s})^2}.
\end{equation}
Thus, applying Mellin inversion and shifting the contour to
$\Re(s)=1+\varepsilon$, picking up the residue at $s=2$, we obtain
\begin{equation}\label{qsumdiagonal}
\begin{aligned}
\sum_{\substack{q\geq1\\(q,n)=1}}
\varphi^*(q)\Psi(q/Q)
V^*\left(\frac{n}{q^{3/2}}\right)
=
\frac{Q^2}{\zeta(2)^2}\omega(n)
\mathcal W\left(\frac{n}{Q^{3/2}}\right)
+O(Q^{1+\varepsilon}n^\varepsilon),
\end{aligned}
\end{equation}
where
\begin{equation}\notag
\omega(n)=\prod_{p\mid n}
\frac{1-p^{-1}}{(1-p^{-2})^2},
\qquad
\mathcal W(x)=
\int_0^\infty y\Psi(y)V^*(x/y^{3/2})\,dy.
\end{equation}

However, the $q$-sum in \eqref{D_0} carries the additional restriction $q_1\mid q$ for some $q_1\in\mathcal Q_1$. Thus, fixing $q_1\in\mathcal Q_1$ with $(q_1,n)=1$, we impose this restriction by subtracting from \eqref{qsumdiagonal} the corresponding asymptotic with $(q,n)=1$ replaced by $(q,nq_1)=1$. The resulting difference of the main terms replaces $\omega(n)$ by
\[
\omega(n)-\omega(nq_1)
=\omega(n)(1-\omega(q_1))
=\omega(n)\left(\frac1{q_1}+O(q_1^{-2})\right).
\]
Substituting the resulting asymptotic into \eqref{D_0}, interchanging the order of summation and using the Ramanujan bounds on average, we obtain
\begin{equation}\label{diagonalq1}
\begin{aligned}
\mathcal D_0
=
\frac{Q^2}{\zeta(2)^2}
\sum_{q_1\in\mathcal Q_1}\frac1{q_1}
\sum_{\substack{n\geq1\\(n,q_1)=1}}
\frac{\overline{A(n)}B(n)\omega(n)}{n}
\mathcal W\left(\frac{n}{Q^{3/2}}\right)
+O(Q^{2-\delta+\varepsilon}).
\end{aligned}
\end{equation}

It remains to evaluate the $n$-sum. Since
$\omega(p^j)=\omega(p)=1+O(p^{-1})$ for every $j\geq1$,
comparing the Euler factors as in \eqref{diagonalseries},
we obtain
\begin{equation}\label{Domega}
\begin{aligned}
D_\omega(s)
=
\sum_{n\geq1}
\frac{\overline{A(n)}B(n)\omega(n)}{n^s}
=
L(s,\widetilde\pi)
L(s,\widetilde\pi\times f)H_\omega(s),
\end{aligned}
\end{equation}
where
\begin{equation}\notag
H_\omega(s)
=
\prod_p
\frac{
1+\omega(p)\displaystyle\sum_{j\geq1}
\overline{A(p^j)}B(p^j)p^{-js}
}{
L_p(s,\widetilde\pi)L_p(s,\widetilde\pi\times f)
}.
\end{equation}
As earlier, the above Euler product converges absolutely for
$\Re(s)\geq1-1/32$.

Furthermore, from \eqref{afeweight} we have
\begin{equation}\notag
\mathcal W(x)=\widetilde\Psi(2)+O_A(x^A)
\end{equation}
as $x\to0$. Thus, proceeding as in the proof of
Lemma \ref{crossreduction}, we apply Mellin inversion and shift
the contour to $\Re(s)=-1/32$, this time picking up the residue
at $s=0$, to obtain
\begin{equation}\notag
\begin{aligned}
\sum_{\substack{n\geq1\\(n,q_1)=1}}
\frac{\overline{A(n)}B(n)\omega(n)}{n}
\mathcal W\left(\frac{n}{Q^{3/2}}\right)=
\widetilde\Psi(2)D_\omega(1)
+O\left(q_1^{-1/2}+Q^{-3/64+\varepsilon}\right),
\end{aligned}
\end{equation}
where we used that the Euler factor of $D_\omega(1)$ at $q_1$ is $1+O(q_1^{-1+\theta_\pi+\theta_f})
=1+O(q_1^{-1/2})$.

Consequently, since $q_1\asymp Q^\delta$, substituting the above
estimate into \eqref{diagonalq1}, we obtain
\begin{equation}\notag
\mathcal D_0=
\frac{\widetilde\Psi(2)}{\zeta(2)^2}
D_\omega(1)Q^2
\sum_{q_1\in\mathcal Q_1}\frac1{q_1}
+O(Q^{2-\delta/2+\varepsilon}).
\end{equation}

Evaluating the other diagonal term similarly and using
\eqref{rootnumber}, we finally arrive at
\begin{equation}\label{diagonalfinal}
\mathcal D=
\mathfrak C_{\pi,f}\,
\widetilde\Psi(2)Q^2
\sum_{q_1\in\mathcal Q_1}\frac1{q_1}
+O(Q^{2-\delta/2+\varepsilon}),
\end{equation}
where
\begin{equation}\label{mainconstant}
\mathfrak C_{\pi,f}
=
\frac{
\overline{D_\omega(1)}
+\varepsilon(\pi)\overline{\varepsilon(f)}D_\omega(1)
}{2\zeta(2)^2}.
\end{equation}The proof of Theorem \ref{mainthm} is now complete after substitute the above evaluation of the diagonal into \eqref{momentasymptotic}. We proceed for proving the three key estimates above.

\section{Preliminaries}

\subsection{Character sums and Ramanujan sums}

\begin{lemma}\label{primcharorth}
For positive integers $m,n,q$, we have
\begin{equation}
\sideset{}{^*}\sum_{\chi\bmod q}
\chi(m)\overline{\chi(n)}
=
\mathbf{1}_{(mn,q)=1}
\sum_{\substack{\lambda r=q\\(\lambda,r)=1}}
\sum_{b\mid r}
\frac{\mu(\lambda b)}{\lambda b}\,
c_r(m-n).
\end{equation}
\end{lemma}

\begin{proof}
Primitive character orthogonality gives
\[
\sideset{}{^*}\sum_{\chi\bmod q}
\chi(m)\overline{\chi(n)}
=
\mathbf{1}_{(mn,q)=1}
\sum_{d\mid q}
\mu(q/d)\varphi(d)\,
\mathbf{1}_{d\mid m-n}.
\]
Using the identity
\[
\mathbf{1}_{d\mid h}
=\frac{1}{d}\sum_{r\mid d}c_r(h),
\]
we find that the coefficient of $c_r(m-n)$, for $r\mid q$, is
\[
\sum_{\substack{d\mid q\\r\mid d}}
\mu(q/d)\frac{\varphi(d)}{d}.
\]
Writing $q=\lambda r$, evaluation at prime powers yields
\[
\sum_{\substack{d\mid q\\r\mid d}}
\mu(q/d)\frac{\varphi(d)}{d}
=
\begin{cases}
\displaystyle
\frac{\mu(\lambda)}{\lambda}\frac{\varphi(r)}{r},
& (\lambda,r)=1,\\[6pt]
0,
& (\lambda,r)>1.
\end{cases}
\]
Finally, we use
\[
\frac{\varphi(r)}{r}
=\sum_{b\mid r}\frac{\mu(b)}{b}
\]
and note that $(\lambda,b)=1$ whenever $b\mid r$ and
$(\lambda,r)=1$. Hence
$\mu(\lambda)\mu(b)=\mu(\lambda b)$, proving the lemma.
\end{proof}

\begin{lemma}\label{primdiv}
Let $\chi$ be a Dirichlet character modulo $r$, induced by a primitive
character $\chi^*$ of conductor $c$. For an integer $t$, put
\begin{equation}\notag
g=(t,r),\qquad R=r/g.
\end{equation}
Then
\begin{equation}\notag
\sum_{a\bmod r}\chi(a)e(at/r)
=
\begin{cases}
\displaystyle
\frac{\varphi(r)}{\varphi(R)}
\mu(R/c)\chi^*(R/c)\tau(\chi^*)\overline{\chi^*}(t/g),
& c\mid R,\\[4pt]
0,& c\nmid R,
\end{cases}
\end{equation}
where
\begin{equation}\notag
\tau(\chi^*)=\sum_{a\bmod c}\chi^*(a)e(a/c).
\end{equation}
\end{lemma}

\begin{proof}
Write
\begin{equation}\notag
G_\chi(t;r)=\sum_{a\bmod r}\chi(a)e(at/r).
\end{equation}
Suppose first that $c\nmid R$. There exists a unit $h\bmod r$ such that
\begin{equation}\notag
h\equiv1\pmod R,\qquad \chi(h)\neq1.
\end{equation}
Indeed, otherwise $\chi$ would be trivial on the kernel of the
surjective reduction map
\begin{equation}\notag
(\mathbb Z/r\mathbb Z)^\times
\longrightarrow
(\mathbb Z/R\mathbb Z)^\times,
\end{equation}
and would therefore be induced by a character modulo $R$,
contradicting $c\nmid R$.

Since $r\mid(h-1)t$, the change of variables $a\mapsto ha$ gives
\begin{equation}\notag
G_\chi(t;r)
=
\sum_{a\bmod r}\chi(ha)e(hat/r)
=
\chi(h)G_\chi(t;r).
\end{equation}
Thus $G_\chi(t;r)=0$.

Now suppose that $c\mid R$, and let $\chi_R$ be the character modulo
$R$ induced by $\chi^*$. Writing $a=Ra_1+a_2, 1\leq a_1\leq g, 1\leq a_2\leq R$, we obtain
\begin{equation}\notag
G_\chi(t;r)
=
\bigl(\varphi(r)/\varphi(R)\bigr)
\sum_{a_2\bmod R}\chi_R(a_2)e\bigl(a_2(t/g)/R\bigr).
\end{equation}
Since $(t/g,R)=1$, changing variables in the latter sum yields
\begin{equation}\notag
G_\chi(t;r)
=
\bigl(\varphi(r)/\varphi(R)\bigr)
\overline{\chi^*}(t/g)\tau(\chi_R).
\end{equation}
The standard induced Gauss-sum identity
\begin{equation}\notag
\tau(\chi_R)
=
\mu(R/c)\chi^*(R/c)\tau(\chi^*)
\end{equation}
now proves the lemma.
\end{proof}

\begin{lemma}\label{ramadecom}
Let $d,r\geq1$ and $m,n\in\mathbb Z$. Then
\begin{equation}\notag
c_{dr}(m-dn)
=
\sum_{\substack{k\mid(d,m)\\(d/k,r)=1}}
k\mu(d/k)\,
c_r\bigl(m/k-(d/k)n\bigr).
\end{equation}
\end{lemma}

\begin{proof}
For $(x,r)=1$, M\"obius inversion gives
\begin{equation}\notag
\mathbf 1_{(x,dr)=1}
=
\mathbf 1_{(x,r)=1}\sum_{\substack{j\mid d\\j\mid x\\(j,r)=1}}\mu(j).
\end{equation}
Opening the Ramanujan sum and then writing $x=jy$, we therefore obtain
\begin{equation}\notag
\begin{aligned}
c_{dr}(m-dn)
&=
\sum_{\substack{j\mid d\\(j,r)=1}}\mu(j)
\sum_{\substack{x\bmod dr\\(x,r)=1\\j\mid x}}
e\left(\frac{(m-dn)x}{dr}\right)
\\
&=
\sum_{\substack{j\mid d\\(j,r)=1}}\mu(j)
\sum_{\substack{y\bmod dr/j\\(y,r)=1}}
e\left(\frac{(m-dn)y}{dr/j}\right).
\end{aligned}
\end{equation}
Put $k=d/j$ and write $y=z+rt$, with $z\bmod r$ and $t\bmod k$.
Since $k\mid d$, the sum over $t$ is
\begin{equation}\notag
\sum_{t\bmod k}
e\left(\frac{(m-dn)t}{k}\right)
=
k\,\mathbf 1_{k\mid m}.
\end{equation}
When $k\mid m$, the remaining sum is
\begin{equation}\notag
\sum_{\substack{z\bmod r\\(z,r)=1}}
e\left(\frac{(m/k-(d/k)n)z}{r}\right)
=
c_r\bigl(m/k-(d/k)n\bigr).
\end{equation}
Substituting this evaluation and replacing $j$ by $d/k$ proves the lemma.
\end{proof}

\subsection{The multiplicative large sieve}

\begin{lemma}\label{mullargeseive}
Let $\pi$ and $f$ be as above. Suppose that $1\leq C\leq Q$, and $0\leq\theta<1$. Then for
$|t_i|\ll Q^{\varepsilon}$, $i=1,2,3$, we have
\begin{equation}\notag
\begin{aligned}
\sum_{c\leq C}c^{-1-\theta}
\sideset{}{^*}\sum_{\chi\bmod c}
|L(1/2+it_1,\pi\times\overline{\chi})|
|L(1/2+it_2,f\times\chi)|
|L(1/2+it_3,\chi)|\ll
C^{1-\theta}Q^\varepsilon.
\end{aligned}
\end{equation}
\end{lemma}

\begin{proof}
We start by dividing the $c$-sum into dyadic ranges $c\sim D\ll C$. By Cauchy--Schwarz, the contribution from a dyadic range is at most
\begin{equation}\label{cdyadic}
D^{-1-\theta}\mathcal A(D)^{1/2}\mathcal B(D)^{1/2},
\end{equation}
where
\begin{equation}\notag
\mathcal A(D)=
\sum_{c\sim D}
\,\,\sideset{}{^*}\sum_{\chi\bmod c}
|L(1/2+it_1,\pi\times\overline{\chi})|^2
\end{equation}
and
\begin{equation}\notag
\mathcal B(D)=
\sum_{c\sim D}
\,\,\sideset{}{^*}\sum_{\chi\bmod c}
|L(1/2+it_2,f\times\chi)L(1/2+it_3,\chi)|^2.
\end{equation}
We show that both quantities are $\ll D^2Q^\varepsilon$.

The approximate functional equation for the $GL(3)$ twist allows us to express $L(1/2+it_1,\pi\times\overline{\chi})$  as a sum  of two sums of the form (upto negligible error)
\begin{equation}\notag
\sum_{n\ll D^{3/2}Q^{\varepsilon}}
A(n)\overline{\chi}(n)n^{-1/2-it_1}
V_{c,t_1}(n/(D^{3/2}Q^{\varepsilon})),
\end{equation}where $V_{c,t_1}(\cdot)$ is smooth with bounded support on $\mathbb{R}_{>0}$. After separating $c$ and $n$ from the smooth weights by Mellin inversion, we apply the multiplicative large sieve in the form
\begin{equation}\notag
\sum_{c\sim D}
\,\,\sideset{}{^*}\sum_{\chi\bmod c}
\left|\sum_{n\ll X}a_n\chi(n)\right|^2
\ll
(D^2+X)\sum_{n\ll X}|a_n|^2.
\end{equation}with $a_n=A(n)n^{-1/2-it_1-s}$ and $X=D^{3/2}Q^{\varepsilon}$ (see \cite[Theorems 5.3 and 7.13]{IK04}). Here $s$ is the Mellin inversion variable satisfying $\Re(s)=\varepsilon, |\Im(s)|\ll Q^{\varepsilon}$. Using the above estimate we thus obtain
\begin{equation}\notag 
\mathcal A(D)\ll Q^{\varepsilon}D^2\sum_{n\ll D^{3/2}}|A(n)|^2/n\ll  Q^{\varepsilon}D^2,
\end{equation}using the Ramanujan bound on average 
\begin{equation}\notag
\sum_{n\leq X}|A(n)|^2
\ll X^{1+\varepsilon}.
\end{equation}

For \(\mathcal B(D)\), we proceed similarly, starting from the approximate functional equation for the product
\begin{equation}\notag
\mathscr L_\chi(s)
=
L(s+it_2,f\times\chi)L(s+it_3,\chi).
\end{equation}
This is a degree-three \(L\)-function associated with the isobaric sum \(\Pi=\mathbf1\boxplus f\), twisted by \(\chi\), with shifts \(it_2\) and \(it_3\) in the respective factors.

Combining the two estimates, \eqref{cdyadic} becomes
\begin{equation}\notag
D^{1-\theta}Q^\varepsilon.
\end{equation}The lemma follows since $D\ll C$.
\end{proof}

\section{ The divisor switching trick and the proof of proposition \ref{divswitchfb}}\label{sec:switch}

In view of the observation following \eqref{crossC}, it
suffices to consider the sum
\begin{equation}\label{Zexpress}
S(M,N)=
\sum_{q\in\mathcal Q}\,\,
\sideset{}{^*}\sum_{\chi\bmod q}\Psi\left(\frac{q}{Q}\right)
\sum_{\substack{m,n\geq1\\m\neq n}}
A(m)B(n)\chi(m)\overline{\chi(n)}
V_0\left(\frac{m}{M}\right)
W\left(\frac{n}{N}\right),
\end{equation}
where for us
\[
B(n)=(1\star\lambda_f)(n)
=\sum_{n_1n_2=n}\lambda_f(n_2),
\]
and the asterisk denotes restriction to primitive characters modulo $q$. In this section, we do not use the decomposition of $B(n)$, but instead treat it as the coefficient of a general $GL(3)$ form. The range to keep in mind here is $\max\{M,N\}<Q^{2-\varepsilon}$.

We proceed by using the orthogonality formula to express the character sum in terms of congruence conditions :
\begin{equation}\notag
\begin{aligned}
\sum_{q\in\mathcal Q}\Psi(q/Q)
\sideset{}{^*}\sum_{\chi\bmod q}
\chi(m)\overline{\chi(n)}=
\sum_{\substack{\lambda,d\geq1\\\lambda d\in\mathcal Q}}
\mu(\lambda)\varphi(d)\Psi(\lambda d/Q)
\mathbf{1}_{d\mid m-n}
\mathbf{1}_{(mn,\lambda d)=1}.
\end{aligned}
\end{equation}
Our argument requires a smooth weight in the $d$-sum. We therefore
expand $\varphi(d)=d\sum_{e\mid d}\mu(e)/e$ and write $d=ed'$,
obtaining
\begin{equation}\notag
\begin{aligned}
\sum_{q\in\mathcal Q}\Psi(q/Q)
\sideset{}{^*}\sum_{\chi\bmod q}
\chi(m)\overline{\chi(n)}=
\sum_{\lambda,e\geq1}\mu(\lambda)\mu(e)
\sum_{\substack{d'\geq1\\\lambda ed'\in\mathcal Q}}
d'\Psi(\lambda ed'/Q)
\mathbf{1}_{ed'\mid m-n}
\mathbf{1}_{(mn,\lambda ed')=1}.
\end{aligned}
\end{equation}
We next remove the coprimality condition involving $d'$ by
M\"obius inversion:
\begin{equation}\notag
\mathbf{1}_{(mn,\lambda ed')=1}
=
\mathbf{1}_{(mn,\lambda e)=1}
\Bigg(\sum_{\substack{u\mid d'\\u\mid m}}\mu(u)\Bigg)
\Bigg(\sum_{\substack{v\mid d'\\v\mid n}}\mu(v)\Bigg).
\end{equation}
Put $L=[u,v]$ and write $d'=Ld''$. Dividing $\lambda,e,u,v$
into dyadic ranges gives
\begin{equation}\label{Zdyadic}
S(M,N)=
\sum_{\substack{\Lambda,E,U,V\\\mathrm{dyadic}}}
S_{\Lambda,E,U,V}(M,N),
\end{equation}
where
\begin{equation}\label{nongendiv}
\begin{aligned}
S_{\Lambda,E,U,V}(M,N)
={}&
\sum_{\substack{\lambda\sim\Lambda\\e\sim E}}
\mu(\lambda)\mu(e)
\sum_{\substack{u\sim U\\v\sim V}}
\mu(u)\mu(v)L
\sum_{\substack{d''\geq1\\\lambda eLd''\in\mathcal Q}}
d''\Psi(\lambda eLd''/Q)
\\
&\quad\times
\sum_{\substack{m,n\geq1\\
m\neq n,\ eLd''\mid m-n\\
u\mid m,\ v\mid n\\
(mn,\lambda e)=1}}
A(m)B(n)V_0(m/M)W(n/N).
\end{aligned}
\end{equation}
Here $A$ and $B$ are the coefficients of the $GL(3)$
form $\varpi_1=\pi$ and $\varpi_2=\Pi$, respectively.

\subsection{The non-generic ranges}

In the generic range $eL\lambda\asymp1$, the idea is to replace the modulus $d''$ in $m-n=0\bmod {d''}$ by the complementary divisor $h=|m-n|/d''$. When $d''\asymp Q$, this gives $h\ll\max\{M,N\}/Q$, thereby reducing the conductor. To carry out this argument, we first dispose of the ranges in which the auxiliary factor $eL\lambda$ is large.

\begin{lemma}\label{Znongen}
Let $H=\max\{U,V\}$. Then
\begin{equation}\notag
S_{\Lambda,E,U,V}
\ll \frac{Q^{2+\varepsilon}\sqrt{MN}}{E}
\left(
\frac{1}{\Lambda H^{1-2\theta}}
+\frac{\sqrt N}{Q}
\right),
\end{equation}
where $\theta<1/2$ is an admissible exponent toward
the Ramanujan conjecture for both $\varpi_1$ and $\varpi_2$.
\end{lemma}

\begin{proof}
Put $D=eLd''$. Since $m\equiv n\pmod D$, we may write
\begin{equation}\notag
g=(m,D)=(n,D).
\end{equation}
As $u,v\mid D$, the divisibility conditions $u\mid m$
and $v\mid n$ force $L\mid g$.
For each such $g$, we have
$(m/g,D/g)=(n/g,D/g)=1$. We use the
primitive character orthogonality which gives
\begin{equation}\label{primcharortho}
\mathbf{1}_{D\mid m-n}
=
\frac{1}{\varphi(D/g)}
\sum_{c\mid D/g}\,\,
\sideset{}{^*}\sum_{\chi\bmod c}
\chi(m/g)\overline{\chi(n/g)}.
\end{equation}
Define
\begin{equation}\notag
\begin{aligned}
\mathcal M_1
=
\sum_{\substack{m\geq1\\
u\mid m,\ (m,D)=g\\
(m,\lambda e)=1}}
A(m)\chi(m/g)V_0(m/M),\qquad \mathcal M_2
=
\sum_{\substack{n\geq1\\
v\mid n,\ (n,D)=g\\
(n,\lambda e)=1}}
B(n)\overline{\chi(n/g)}W(n/N).
\end{aligned}
\end{equation}
Let $S_{\Lambda,E,U,V}^{\mathrm{full}}$ denote the sum obtained
from $S_{\Lambda,E,U,V}$ by including the diagonal $m=n$.
Substituting the character expansion and rearranging the sums,
we obtain
\begin{equation}\label{divswitchS}
\begin{aligned}
S_{\Lambda,E,U,V}^{\mathrm{full}}
={}&
\sum_{\substack{\lambda\sim\Lambda\\e\sim E}}
\mu(\lambda)\mu(e)
\sum_{\substack{u\sim U\\v\sim V}}
\mu(u)\mu(v)L\sum_{c\ll Q/(\Lambda L)}\,\,
\sideset{}{^*}\sum_{\chi\bmod c}
\\
&\quad\times
\sum_{\substack{d''\geq1\\
\lambda D\in\mathcal Q\\c\mid D}}
d''\Psi(\lambda D/Q)
\sum_{\substack{g\mid D/c\\L\mid g\\(g,\lambda e)=1}}
\frac{\mathcal M_1\mathcal M_2}{\varphi(D/g)}
\end{aligned}
\end{equation}
Here $c\ll Q/(\lambda L)$ follows from $gc\mid D$, $L\mid g$,
and $D\asymp Q/\lambda$.

We next bound the sums $\mathcal M_1,\mathcal M_2$ in terms of
the associated twisted $L$-values. Let us first consider
$\mathcal M_1$. Since $u\mid g$ and $(g,\lambda e)=1$, writing
$m=gk$, we obtain
\begin{equation}\notag
\mathcal M_1=
\sum_{\substack{k\geq1\\(k,R)=1}}
A(gk)\chi(k)V_0(gk/M),
\qquad R=(D/g)\lambda e.
\end{equation}

We now open $A(gk)$ using the Hecke relation
\begin{equation}\notag
A(gk)=
\sum_{\substack{xyz=k\\y\mid z,\ z\mid g}}
\mu(y)\mu(z)\,
A_\pi(z/y,g/z)A(x).
\end{equation}
Setting $y=b$ and $z=ab$ gives
\begin{equation}\notag
A(gk)=
\sum_{\substack{ab\mid g\\ab^2\mid k}}
\mu(a)\mu^2(ab)\,
A_\pi\bigl(a,g/(ab)\bigr)
A\bigl(k/(ab^2)\bigr).
\end{equation}
Substituting this expansion and writing $k=ab^2\ell$, we find
\begin{equation}\notag
\begin{aligned}
\mathcal M_1
={}&
\sum_{\substack{ab\mid g\\(ab,R)=1}}
\mu(a)\mu^2(ab)\,
A_\pi\bigl(a,g/(ab)\bigr)\chi(ab^2)
\sum_{\substack{\ell\geq1\\(\ell,R)=1}}
A(\ell)\chi(\ell)
V_0(gab^2\ell/M).
\end{aligned}
\end{equation}
Mellin inversion consequently yields
\begin{equation}\label{mellininv}
\mathcal M_1=
(2\pi i)^{-1}
\int_{(3/2)}
\widetilde V_0(s)(M/g)^s
E_\pi(s)L(s,\pi\times\chi)\,ds,
\end{equation}
where
\begin{equation}\label{correction}
\begin{aligned}
E_\pi(s)
=
\prod_{p\mid R}L_p(s,\pi\times\chi)^{-1}
\sum_{\substack{ab\mid g\\(ab,R)=1}}
\mu(a)\mu^2(ab)\,
A_\pi\bigl(a,g/(ab)\bigr)
\chi(ab^2)(ab^2)^{-s}.
\end{aligned}
\end{equation}
We will bound $\mathcal M_1$ in \eqref{mellininv} by shifting
the contour to $\Re(s)=1/2$. To this end, note that using the
coefficient estimate
\begin{equation}\notag
\bigl|A_\pi\bigl(a,g/(ab)\bigr)\bigr|
\ll(g/b)^{\theta_\pi+\varepsilon},
\end{equation}
where $\theta_\pi$ is an admissible exponent toward the
Ramanujan conjecture for $\pi$, together with the divisor
bound, one obtains
\begin{equation}\label{eulerfac}
|E_\pi(s)|
\ll Q^\varepsilon g^{\theta_\pi},
\qquad \Re(s)\geq1/2.
\end{equation}
Hence, shifting the contour in \eqref{mellininv} to
$\Re(s)=1/2$, taking absolute values inside the integral and
using the rapid decay of $\widetilde V_0(s)$ to truncate to
$|\Im(s)|\ll Q^\varepsilon$, we deduce from \eqref{eulerfac},
up to a negligible error, that
\begin{equation}\label{gl3twistbd}
\begin{aligned}
|\mathcal M_1|
\ll{}&
Q^\varepsilon M^{1/2}g^{\theta_\pi-1/2}
\sup_{|t|\ll Q^\varepsilon}
|L(1/2+it,\varpi_1\times\chi)|.
\end{aligned}
\end{equation}

Proceeding similarly for $\mathcal M_2$, and recalling that
\begin{equation}\notag
L(s,\varpi_2\times\overline\chi)
=
L(s,\overline\chi)L(s,f\times\overline\chi),
\end{equation}
we obtain
\begin{equation}\notag
\begin{aligned}
|\mathcal M_2|
\ll{}&
Q^\varepsilon N^{1/2}g^{\theta_f-1/2}
\sup_{|t|\ll Q^\varepsilon}
|L(1/2+it,\varpi_2\times\overline\chi)|+
Q^\varepsilon\mathbf 1_{c=1}
Ng^{\theta_f-1},
\end{aligned}
\end{equation}
where the second term comes from the simple pole of
$L(s,\overline\chi)$ at $s=1$ when $c=1$. Here we have used
the corresponding bound for the local correction factor at
$s=1$, which is $\ll Q^\varepsilon g^{\theta_f}$.

Let $S_{\Lambda,E,U,V}^{\mathrm{full},*}$ denote the
contribution from the integrals on $\Re(s)=1/2$.
Substituting the above Mellin representations into
\eqref{divswitchS}, interchanging the order of summation and
integration, and using
\begin{equation}\notag
g^{\theta_\pi-1/2}g^{\theta_f-1/2}
\leq g^{2\theta-1},
\qquad
\theta=\max\{\theta_\pi,\theta_f\},
\end{equation}
we deduce
\begin{equation}\notag
\begin{aligned}
|S_{\Lambda,E,U,V}^{\mathrm{full},*}|
\ll{}&
Q^\varepsilon\sqrt{MN}
\sup_{|t_1|,|t_2|\ll Q^\varepsilon}
\sum_{\lambda\sim\Lambda}
\sum_{\substack{u\sim U\\v\sim V}}
\sum_{c\ll Q/(\lambda L)}\,\,
\sideset{}{^*}\sum_{\chi\bmod c}
\\
&\quad\times
|L(1/2+it_1,\varpi_1\times\chi)|
|L(1/2+it_2,\varpi_2\times\overline\chi)|
\,\mathfrak W_{\lambda,u,v}(c),
\end{aligned}
\end{equation}
where
\begin{equation}\notag
\begin{aligned}
\mathfrak W_{\lambda,u,v}(c)
&=
L\sum_{e\sim E}
\sum_{\substack{d''\geq1\\
\lambda D\in\mathcal Q\\c\mid D}}
d''\Psi(\lambda D/Q)
\sum_{\substack{g\mid D/c\\L\mid g\\(g,\lambda e)=1}}
\frac{g^{2\theta-1}}{\varphi(D/g)}\ll L\sum_{e\sim E}\sum_{\substack{d''\geq1\\
\lambda eL d''\ll Q\\cL\mid D}}d''\sum_{g\mid D/c}\frac{g^{2\theta}}{D}\\
&\ll Q^\varepsilon
\sum_{\substack{D\asymp Q/\lambda\\cL\mid D}}
\Bigg(
\sum_{\substack{e\mid D/L\\e\sim E}}\frac{1}{e}
\Bigg)
\sum_{\substack{g\mid D/c\\}}g^{2\theta}\ll \frac{Q^\varepsilon}{EL}
\left(\frac{Q}{\lambda c}\right)^{1+2\theta}
\end{aligned}
\end{equation}

Substituting this estimate, we obtain
\begin{equation}\notag
\begin{aligned}
|S_{\Lambda,E,U,V}^{\mathrm{full},*}|
\ll{}&
\frac{Q^\varepsilon\sqrt{MN}}{E}
\sup_{|t_1|,|t_2|\ll Q^\varepsilon}
\sum_{\lambda\sim\Lambda}
\left(\frac{Q}{\lambda}\right)^{1+2\theta}
\sum_{\substack{u\sim U\\v\sim V}}\frac{1}{L}
\\
&\quad\times
\sum_{c\ll Q/(\lambda L)}c^{-1-2\theta}
\sideset{}{^*}\sum_{\chi\bmod c}
|L(1/2+it_1,\varpi_1\times\chi)|
|L(1/2+it_2,\varpi_2\times\overline\chi)|.
\end{aligned}
\end{equation}

As in the proof of Lemma \ref{mullargeseive}, the second-moment
estimate and Cauchy's inequality give
\begin{equation}\notag
\begin{aligned}
\sum_{c\leq C}c^{-1-2\theta}
\sideset{}{^*}\sum_{\chi\bmod c}
|L(1/2+it_1,\varpi_1\times\chi)|
|L(1/2+it_2,\varpi_2\times\overline\chi)|\ll Q^\varepsilon C^{1-2\theta}.
\end{aligned}
\end{equation}

Taking $C\asymp Q/(\lambda L)$ therefore yields
\begin{equation}\notag
\begin{aligned}
|S_{\Lambda,E,U,V}^{\mathrm{full},*}|
&\ll
\frac{Q^\varepsilon\sqrt{MN}}{E}
\sum_{\lambda\sim\Lambda}
\left(\frac{Q}{\lambda}\right)^{1+2\theta}
\sum_{\substack{u\sim U\\v\sim V}}
\frac{1}{L}
\left(\frac{Q}{\lambda L}\right)^{1-2\theta}
\\
&=
\frac{Q^{2+\varepsilon}\sqrt{MN}}{E}
\sum_{\lambda\sim\Lambda}\frac{1}{\lambda^2}
\sum_{\substack{u\sim U\\v\sim V}}
L^{-2+2\theta}
\\
&\ll
\frac{Q^{2+\varepsilon}\sqrt{MN}}{\Lambda E}
\min\left(U^{-1+2\theta},V^{-1+2\theta}\right),
\end{aligned}
\end{equation}
where the last step follows by grouping according to $[u,v]$
and using the divisor bound.

It remains to estimate the contribution from the pole at $s=1$.
Since $\theta_\pi+\theta_f<1/2$, we have
\begin{equation}\notag
\frac{g^{\theta_\pi-1/2}g^{\theta_f-1}}
{\varphi(D/g)}
\ll
Q^\varepsilon\frac{g^{\theta_\pi+\theta_f-1/2}}{D}
\ll\frac{Q^\varepsilon}{D}.
\end{equation}
Thus, recalling that $D=eLd''$, the contribution from the pole is
\begin{equation}\notag
\begin{aligned}
\ll
Q^\varepsilon M^{1/2}N
\sum_{\substack{\lambda\sim\Lambda\\e\sim E}}
\sum_{\substack{u\sim U\\v\sim V}}
L\sum_{d''\asymp Q/(\lambda eL)}
\frac{d''}{D}\ll
Q^{1+\varepsilon}M^{1/2}N
\sum_{\substack{\lambda\sim\Lambda\\e\sim E}}
\frac{1}{\lambda e^2}
\sum_{\substack{u\sim U\\v\sim V}}
\frac1{[u,v]}
\ll
\frac{Q^{1+\varepsilon}M^{1/2}N}{E}.
\end{aligned}
\end{equation}

Finally, the diagonal $m=n$ introduced in \eqref{divswitchS}
satisfies the same bound as the non-polar contribution.
Indeed, the Hecke relation, followed by Cauchy--Schwarz and the Ramanujan bounds on average for the $GL(3)$ and $GL(2)$ coefficients, gives
\begin{equation}\notag
\sum_{x\geq1}
|A(Lx)B(Lx)V_0(Lx/M)W(Lx/N)|
\ll Q^\varepsilon L^{2\theta-1}\sqrt{MN},
\end{equation}
so that its contribution is
\begin{equation}\notag
\ll
\frac{Q^{2+\varepsilon}\sqrt{MN}}{\Lambda E}
\sum_{\substack{u\sim U\\v\sim V}}L^{-2+2\theta}
\ll
\frac{Q^{2+\varepsilon}\sqrt{MN}}
{\Lambda E H^{1-2\theta}}.
\end{equation}
Combining the above estimates proves the lemma.
\end{proof}

\subsection{Switching to the complementary divisor}

We now turn to the case in which $\Lambda,E,U,V$ are small. The idea
is to switch the modulus to a (smaller) complementary divisor and then apply
the same Mellin and large-sieve arguments as above. We will establish :
\begin{lemma}\label{maxlemma}
We have
\begin{equation}\notag
\begin{aligned}
|S_{\Lambda,E,U,V}|
\ll Q^\varepsilon\sqrt{MN}
\left(
Q^\delta\Lambda E(UV)^{2\theta}
\max\{M,N\}
+\frac{Q\sqrt N}{E}
\right).
\end{aligned}
\end{equation}
\end{lemma}

\begin{proof}
Put $L=[u,v]$. We write
\begin{equation}\label{Zcase}
\begin{aligned}
S_{\Lambda,E,U,V}
=
\sum_{\substack{\lambda\sim\Lambda\\e\sim E}}
\mu(\lambda)\mu(e)
\sum_{\substack{u\sim U\\v\sim V}}
\mu(u)\mu(v)\,\mathcal M,
\end{aligned}
\end{equation}
where, with $\lambda,e,u,v$ fixed,
\begin{equation}\notag
\begin{aligned}
\mathcal M
=
L\sum_{\substack{d''\geq1\\
\lambda eLd''\in\mathcal Q}}
d''\Psi(\lambda eLd''/Q)
\sum_{\substack{m,n\geq1\\
m\neq n,\ eLd''\mid m-n\\
u\mid m,\ v\mid n\\
(mn,\lambda e)=1}}
A(m)B(n)V_0(m/M)W(n/N).
\end{aligned}
\end{equation}

We next use the decomposition
$\mathcal Q=\mathcal Q_1\mathcal Q_2$ and work with fix $q_1\in\mathcal{Q}_1$ by writing
\begin{equation}\label{q_1fix}
\mathcal M
=
\sum_{q_1\in\mathcal Q_1}\mathcal M_{q_1},
\end{equation}
where
\begin{equation}\notag
\begin{aligned}
\mathcal M_{q_1}
=
L\sum_{\substack{d''\geq1\\
\lambda eLd''\in q_1\mathcal Q_2}}
d''\Psi(\lambda eLd''/Q)
\sum_{\substack{m,n\geq1\\
m\neq n,\ eLd''\mid m-n\\
u\mid m,\ v\mid n\\
(mn,\lambda e)=1}}
A(m)B(n)V_0(m/M)W(n/N).
\end{aligned}
\end{equation}
Denote
\begin{equation}\notag
s_0=q_1/(q_1,\lambda eL),
\qquad
Z=\max(M,N).
\end{equation}
As $q_1\mid\lambda eLd''$ is equivalent to $s_0\mid d''$, we write
\begin{equation}\notag
\begin{aligned}
\mathcal M_{q_1}
=
L\sum_{\substack{d''\geq1\\s_0\mid d''}}
d''\Psi(\lambda eLd''/Q)
\sum_{\substack{m,n\geq1\\
m\neq n,\ eLd''\mid m-n\\
u\mid m,\ v\mid n\\
(mn,\lambda e)=1}}
A(m)B(n)V_0(m/M)W(n/N).
\end{aligned}
\end{equation}

We now perform the divisor switch by writing 
\begin{equation}\notag
|m-n|=eLd''h,
\qquad h\geq1.
\end{equation}
Since $s_0\mid d''$, the above is equivalent to $eLs_0h\mid m-n$ with $d''=|m-n|/(eLh)$.
$\Psi$ has bounded support so we get
\begin{equation}\notag
h\ll H_0,
\qquad
H_0=\lambda Z/Q.
\end{equation}

Denote
\begin{equation}\notag
Y=hQ/\lambda,
\qquad
F(t)=|t|\Psi(|t|).
\end{equation}
We get
\begin{equation}\notag
Ld''\Psi(\lambda eLd''/Q)
=
\frac{Q}{\lambda e}
F\left(\frac{m-n}{Y}\right).
\end{equation}
Consequently,
\begin{equation}\label{divswitch}
\begin{aligned}
\mathcal M_{q_1}
=
\frac{Q}{\lambda e}\sum_{h\ll H_0}
\sum_{\substack{m,n\geq1\\
eLs_0h\mid m-n\\
u\mid m,\ v\mid n\\
(mn,\lambda e)=1}}
A(m)B(n)V_0(m/M)W(n/N)
F\left(\frac{m-n}{Y}\right).
\end{aligned}
\end{equation}

Thus the modulus $D=eLd''$ previously in \eqref{nongendiv} is replaced by
\begin{equation}\notag
D_h=eLs_0h.
\end{equation}

We next separate the variables $m$ and $n$ from the weight function by the Mellin inversion
\begin{equation}\notag
\begin{aligned}
V_0(m/M)W(n/N)
F\left(\frac{m-n}{Y}\right)=
(2\pi i)^{-2}
\int_{(2)}\int_{(2)}
\widetilde{\mathcal W}(s_1,s_2)
(m/M)^{-s_1}(n/N)^{-s_2}\,ds_1\,ds_2,
\end{aligned}
\end{equation}where
\begin{equation}\notag
\mathcal W(x,y)
=
V_0(x)W(y)
F\left(\frac{Mx-Ny}{Y}\right),
\qquad
Y=hQ/\lambda.
\end{equation}
and $\widetilde{\mathcal W}$ denotes  its two-variable Mellin transform 
\begin{equation}\label{twovarmellin}
\widetilde{\mathcal W}(s_1,s_2)
=
\int_0^\infty\int_0^\infty
\mathcal W(x,y)
x^{s_1-1}y^{s_2-1}\,dx\,dy.
\end{equation}
For $h\sim H$, put $T=1+H_0/H$. Now changing variables $x\mapsto xy$ in \eqref{twovarmellin} and noticing that the resulting weight $F((Mx-N)y/Y)$ has derivatives of size $T$ and $1$ with respect to $x$ and $y$, respectively, integrating by parts yields that $\widetilde{\mathcal W}(s_1,s_2)$ is negligibly small unless
\begin{equation}\label{doubleres}
|t_1+t_2|\ll Q^{\varepsilon},\,\,|t_1|\ll Q^{\varepsilon} T.
\end{equation}
Furthermore, when $T$ is large, the support of $F$ forces $M\asymp N$ and localises $x$ to an interval of length $O(T^{-1})$, so that in either case
\begin{equation}\label{doublesize}
|\widetilde{\mathcal W}(s_1,s_2)|\ll T^{-1}.
\end{equation}

We substitute above Mellin inversion and apply the same character expansion as in \eqref{primcharortho} for the congruence in \eqref{divswitch}, with $D$ replaced by $D_h$. Fix
\begin{equation}\notag
g=(m,D_h)=(n,D_h).
\end{equation}
As before, the divisibility conditions imply $L\mid g$. Applying the primitive character expansion, dividing into dyadic block $h\sim H\ll H_0$ and rearranging as earlier, we thus get 
\begin{equation}\label{doublemellinsubs}
\begin{aligned}
\mathcal{M}_{q_1}=\frac{Q}{\lambda e}\sum_{H\,\text{dyadic}}\,\sum_{c\ll es_0H}\,\,\sideset{}{^*}\sum_{\chi \bmod c}\,\,\sum_{\substack{h\sim H\\c\mid D_h}}\sum_{\substack{g|D_h/c\\L|g\\(g,\lambda e)=1}}\frac{1}{\varphi(D_h/g)}\\
\times\int_{(2)}\int_{(2)} \widetilde{\mathcal W}(s_1,s_2)M^{s_1}N^{s_2}
\mathcal{M}_1(s_1)\mathcal{M}_2(s_2)\,ds_1\,ds_2,
\end{aligned}
\end{equation}where
\begin{equation}\notag
\begin{aligned}
\mathcal M_1(s)
=
\sum_{\substack{m\geq1\\
u\mid m,\ (m,D_h)=g\\
(m,\lambda e)=1}}
A(m)\chi(m/g)m^{-s},\,
\mathcal M_2(s)
=
\sum_{\substack{n\geq1\\
v\mid n,\ (n,D_h)=g\\
(n,\lambda e)=1}}
B(n)\overline{\chi(n/g)}n^{-s}.
\end{aligned}
\end{equation}The Hecke reduction used in \eqref{mellininv} expresses
\begin{equation}\notag
\begin{aligned}
\mathcal M_1(s)
=
g^{-s}E_1(s)L(s,\varpi_1\times\chi),\qquad \mathcal M_2(s)=
g^{-s}E_2(s)L(s,\varpi_2\times\overline\chi),
\end{aligned}
\end{equation}
where as in \eqref{eulerfac}, the local Euler factors satisfy $|E_i(1/2+it)|\ll Q^\varepsilon g^\theta$. As in the proof of Lemma \ref{Znongen}, on shifting the
$s_2$-contour to $\Re(s_2)=1/2$, we encounter a simple pole
at $s_2=1$ when $c=1$. Note that
\begin{equation}\notag
\widetilde{\mathcal W}(1/2+it,1)
\ll_A(1+|t|)^{-A},
\end{equation}
uniformly in $h$, by the same change of variables and integration
by parts as above. Thus, proceeding as in the proof of Lemma
\ref{Znongen}, the contribution from the pole to
$\mathcal M_{q_1}$ is
\begin{equation}\notag
\begin{aligned}
\ll
\frac{Q^{1+\varepsilon}\sqrt M N}{\lambda e}
\sum_{h\ll H_0}\sum_{g\mid D_h}
\frac{g^{\theta_\pi+\theta_f-3/2}}
{\varphi(D_h/g)}
\ll
\frac{Q^{1+\varepsilon}\sqrt M N}{\lambda e}
\sum_{h\ll H_0}\frac{1}{D_h}
\ll
\frac{Q^{1+\varepsilon}\sqrt M N}
{\lambda e^2Ls_0},
\end{aligned}
\end{equation}
where we used $D_h=eLs_0h$ and $\theta_\pi+\theta_f<1/2$.
Since
\begin{equation}\notag
\sum_{q_1\in\mathcal Q_1}\frac1{s_0}
\leq
\sum_{q_1\in\mathcal Q_1}\frac1{q_1}
+\sum_{\substack{q_1\in\mathcal Q_1\\q_1\mid\lambda eL}}1
\ll Q^\varepsilon,
\end{equation}
substituting the above bound into \eqref{q_1fix} and subsequently
into \eqref{Zcase}, we see that the total contribution from the
pole is
\begin{equation}\notag
\ll
\frac{Q^{1+\varepsilon}\sqrt M N}{E}.
\end{equation}

We henceforth consider only the contribution from the integrals
on $\Re(s_i)=1/2$, retaining the same notation for convenience.
Taking absolute values in \eqref{doublemellinsubs}, summing over $q_1\in\mathcal Q_1$ and using \eqref{doubleres} and \eqref{doublesize}, we thus obtain, with $J=Q^\delta H$,
\begin{equation}\notag
\begin{aligned}
|\mathcal M|
\ll{}&
\frac{Q^{1+\varepsilon}\sqrt{MN}}{\lambda e}
\sup_{H\ll H_0,\,|\tau|\ll Q^\varepsilon}
\frac1T
\int_{|t|\ll Q^\varepsilon T}
\sum_{c\ll eJ}\,\,
\sideset{}{^*}\sum_{\chi\bmod c}
\\
&\quad\times
|L(1/2+it,\varpi_1\times\chi)|
|L(1/2-it+i\tau,\varpi_2\times\overline{\chi})|\mathfrak{W}(c,H)
\,dt,
\end{aligned}
\end{equation}where
\begin{equation}\notag
\mathfrak W(c,H)=
\sum_{q_1\in\mathcal Q_1}
\sum_{\substack{h\sim H\\c\mid D_h}}
\sum_{\substack{g\mid D_h/c\\L\mid g}}
\frac{g^{2\theta-1}}{\varphi(D_h/g)}.
\end{equation}
Put $j=s_0h$. Note that $j\ll J$ and $D_h=eLj$. Moreover, since $q_1\mid\lambda eLj$, for each $j$ there are at most $O(Q^\varepsilon)$ choices for $q_1$, each of which determines $h$. Also, the conditions $L\mid g$ and $gc\mid D_h$ imply $c\mid ej$, so that
\begin{equation}\notag
\begin{aligned}
\mathfrak W(c,H)
&\ll Q^\varepsilon
\sum_{\substack{j\ll J\\c\mid ej}}
\frac{1}{eLj}
\left(\frac{eLj}{c}\right)^{2\theta}
\ll Q^\varepsilon
\frac{(eL)^{2\theta-1}}{c^{2\theta}}
\sum_{\substack{j\ll J\\c/(c,e)\mid j}}
j^{2\theta-1}
\\
&\ll Q^\varepsilon
\frac{(eL)^{2\theta-1}}{c^{2\theta}}
\frac{(c,e)}{c}J^{2\theta}
\ll Q^\varepsilon L^{2\theta-1}
\frac{(eJ)^{2\theta}}{c^{1+2\theta}}.
\end{aligned}
\end{equation}
Substituting, we get
\begin{equation}\label{hybridsetup}
\begin{aligned}
|\mathcal M|
\ll{}&
\frac{Q^{1+\varepsilon}\sqrt{MN}}{\lambda e}
L^{2\theta-1}
\sup_{\substack{H\ll H_0\\|\tau|\ll Q^\varepsilon}}
(eJ)^{2\theta}
\\
&\quad\times
\frac1T
\int_{|t|\ll Q^\varepsilon T}
\sum_{c\ll eJ}c^{-1-2\theta}
\sideset{}{^*}\sum_{\chi\bmod c}
|L(1/2+it,\varpi_1\times\chi)|
|L(1/2-it+i\tau,\varpi_2\times\overline{\chi})|
\,dt.
\end{aligned}
\end{equation}

We now apply the hybrid form of the earlier large-sieve estimate. For $c\sim C$ and $|t|\le T$,  approximate
functional equation for the $GL(3)$ twist expresses
$L(1/2+it,\varpi\times\overline{\chi})$, $\varpi\in\{\varpi_1,\varpi_2\}$, as the sum of two Dirichlet
polynomials of the form
\begin{equation}\notag
\sum_{n\ll X}
A_{\varpi}(1,n)\overline{\chi}(n)n^{-1/2-it}
V_{c,t}(n/X),
\end{equation}
 with $X=(CT)^{3/2}Q^\varepsilon$. We use the hybrid large sieve
in the form (see \cite[Theorems 5.3 and 7.17]{IK04})
\begin{equation}\notag
\sum_{c\sim C}
\,\,\sideset{}{^*}\sum_{\chi\bmod c}
\int_{-T}^{T}
\left|
\sum_{n\ll X}a_n\chi(n)n^{-it}
\right|^2\,dt
\ll
(C^2T+X)\sum_{n\ll X}|a_n|^2,
\end{equation}with $a_n=A_{\varpi}(1,n)n^{-1/2-s}$. Note that the Ramanujan on average bound for $GL(3)$ gives $\sum_{n\ll X}|a_n|^2\ll Q^{\varepsilon}$. Hence, for each dyadic range $c\asymp C$, Cauchy--Schwarz and the hybrid large sieve bound above gives
\begin{equation}\label{hyrbidlargeseive}
\begin{aligned}
\frac1T
\int_{|t|\ll Q^\varepsilon T}
\sum_{c\asymp C}
\,\,\sideset{}{^*}\sum_{\chi\bmod c}
|L(1/2+it,\varpi_1\times\chi)|
|L(1/2-it+i\tau,\varpi_2\times\overline{\chi})|
\,dt\ll Q^\varepsilon C^2(1+\sqrt T).
\end{aligned}
\end{equation}
Using the last bound and summing over the dyadic ranges $c\asymp C$, we see that the second line of \eqref{hybridsetup} is at most
\begin{equation}\notag
\begin{aligned}
Q^\varepsilon(1+\sqrt T)
\sum_{\substack{C\ll eJ\\C\ \mathrm{dyadic}}}
C^{1-2\theta}\ll
Q^\varepsilon(eJ)^{1-2\theta}(1+\sqrt T).
\end{aligned}
\end{equation}
Consequently, recalling that $J=Q^\delta H$ and $H_0=\lambda Z/Q$, we get
\begin{equation}\notag
|\mathcal M|
\ll
\frac{Q^{1+\delta+\varepsilon}\sqrt{MN}}{\lambda}
L^{2\theta-1}
\sup_{H\ll H_0}
H\sqrt{1+H_0/H}\ll Q^{\delta+\varepsilon}L^{2\theta-1}Z\sqrt{MN}.
\end{equation}

Finally, substituting this bound into \eqref{Zcase} and using $L=[u,v]$, we obtain
\begin{equation}\notag
\begin{aligned}
|S_{\Lambda,E,U,V}|
&\ll
Q^{\delta+\varepsilon}\Lambda E
\max(M,N)\sqrt{MN}
\sum_{\substack{u\sim U\\v\sim V}}
[u,v]^{2\theta-1}
\\
&\ll
Q^{\delta+\varepsilon}\Lambda E(UV)^{2\theta}
\max\{M,N\}\sqrt{MN}.
\end{aligned}
\end{equation}Combining this with the contribution from the pole proves the lemma.
\end{proof}

\subsection{Optimisation of the dyadic parameters}

We now combine and optimise the bounds in Lemmas \ref{Znongen}
and \ref{maxlemma} to obtain a final bound for $S(M,N)$ in \eqref{Zdyadic}. We first note that the contribution from the pole in both
lemmas is admissible since, for $Z=\max\{M,N\}\leq Q^2$,
we have
\begin{equation}\notag
\frac{\sqrt N}{QE}
\leq
\left(\frac{Z}{Q^2}\right)^{1/2}
\leq
\left(\frac{Z}{Q^{2-\delta}}\right)^{1/6}.
\end{equation}
It therefore suffices to optimise the remaining terms in
the two bounds. These lemmas give
\begin{equation}\notag
\frac{|S_{\Lambda,E,U,V}|}{Q^2\sqrt{MN}}
\ll Q^\varepsilon
\begin{cases}
(\Lambda E)^{-1}H^{-1+2\theta}+\dfrac{\sqrt N}{QE},
\\[5pt]
\left(\dfrac{Z}{Q^{2-\delta}}\right)\Lambda E(UV)^{2\theta}
+\dfrac{\sqrt N}{QE},
\end{cases}
\end{equation}
where $H=\max\{U,V\}$ and $Z=\max\{M,N\}$. Keeping the common polar contribution aside, taking the one-fifth power of the second main term above and multiplying by the first, and using $UV\leq H^2$, we obtain
\begin{equation}\notag
\left(
\frac{|S_{\Lambda,E,U,V}|}{Q^2\sqrt{MN}}
\right)^{6/5}
\ll Q^\varepsilon
\left(
\left(\frac{Z}{Q^{2-\delta}}\right)^{1/5}
(\Lambda E)^{-4/5}H^{-1+14\theta/5}
+\left(\frac{\sqrt N}{QE}\right)^{6/5}
\right).
\end{equation}
Taking $\theta=5/14$, the exponent of $H$ vanishes.
Hence
\begin{equation}\notag
|S_{\Lambda,E,U,V}|
\ll
Q^{2+\varepsilon}\sqrt{MN}
\left(
\frac{Z}{Q^{2-\delta}}
\right)^{1/6}.
\end{equation}
Summing over the dyadic blocks in \eqref{Zdyadic} gives Proposition \ref{divswitchfb}.


\section{The critical range and the proof of proposition \ref{Soptimised}}\label{sec:critical}

As earlier, it suffices to consider sums of the form
\begin{equation}
S^{\mathrm{full}}(M,N)=
\sum_{q\in\mathcal Q}\,
\sideset{}{^*}\sum_{\chi\bmod q}\Psi\left(\frac{q}{Q}\right)
\sum_{m,n\geq1}
A(m)B(n)\chi(m)\overline{\chi(n)}
V_0\left(\frac{m}{M}\right)
W\left(\frac{n}{N}\right),
\end{equation}
where
\[
B(n)=(1\star\lambda_f)(n)
=\sum_{n_1n_2=n}\lambda_f(n_2),
\]
and the asterisk denotes restriction to primitive characters modulo $q$. Expanding $B(n)$ and dividing $n_1$ and $n_2$ into dyadic blocks we get
\begin{equation}\label{N_1N_2break}
S^{\mathrm{full}}(M,N)=\sum_{\substack{N_1,N_2\,\text{dyadic}\\N_1N_2\sim N}}T(N_1,N_2),
\end{equation}where
\begin{equation}\notag
T(N_1,N_2)=\sum_{q\in\mathcal Q}\Psi\left(\frac{q}{Q}\right)\,
\sideset{}{^*}\sum_{\chi\bmod q}
\sum_{\substack{m\geq1\\n_1,n_2\geq1}}
A(m)\lambda_f(n_2)\chi(m)\overline{\chi(n_1n_2)}
V_0\left(\frac{m}{M}\right)
W\left(\frac{n_1}{N_1}\right)W\left(\frac{n_2}{N_2}\right),
\end{equation} Summing Lemma \ref{primcharorth}
over $q\in\mathcal Q$, we obtain
\begin{equation}\label{averagedprimcharorth}
\begin{aligned}
\sum_{q\in\mathcal Q}\,
\sideset{}{^*}\sum_{\chi\bmod q}
\chi(m)\overline{\chi(n)}=
\sum_{\lambda,b\geq1}
\frac{\mu(\lambda b)}{\lambda b}
\sum_{\substack{r\geq1\\
r\lambda\in\mathcal Q\\
b\mid r,\ (r,\lambda)=1}}
\Psi\left(\frac{r\lambda}{Q}\right)c_r(m-n)\,
\mathbf{1}_{(mn,r\lambda)=1}.
\end{aligned}
\end{equation}Therefore we have
\begin{equation}\label{starting}
\begin{aligned}
T(N_1,N_2)={}&
\sum_{\lambda,b\geq1}
\frac{\mu(\lambda b)}{\lambda b}
\sum_{\substack{r\geq1\\
r\lambda\in\mathcal Q\\
b\mid r,\ (r,\lambda)=1}}\Psi\left(\frac{r\lambda}{Q}\right)
\\
&\quad\times
\mathop{\sum\sum\sum}_{\substack{m,n_1,n_2\geq 1\\ (mn_1n_2,r\lambda)=1}}
A(m)\lambda_f(n_2)\,
c_r(m-n_1n_2)
V_0\left(\frac{m}{M}\right)
W\left(\frac{n_1}{N_1}\right)
W\left(\frac{n_2}{N_2}\right).
\end{aligned}
\end{equation}

\subsection{The two dyadic decompositions}

We will give two different treatments depending on the relative sizes of $N_1$ and $N_2$. When \(N_1\) is small, we apply \(GL(2)\) Voronoi summation in the \(n_2\)-sum, while for \(N_1\) not too small, we apply Poisson summation in the \(n_1\)-sum. To facilitate these transformations,
we first remove the corresponding coprimality conditions
$(mn_1,r\lambda)=1$ and $(mn_2,r\lambda)=1$, respectively,
using M\"obius inversion. In this section, we handle the
resulting non-generic cases separately. For each $i=1,2$, using
\[
\mathbf{1}_{(mn_i,r\lambda)=1}
=
\Bigg(\sum_{\substack{u\mid r\lambda\\u\mid m}}\mu(u)\Bigg)
\Bigg(\sum_{\substack{v\mid r\lambda\\v\mid n_i}}\mu(v)\Bigg),
\] and dividing into dyadic blocks \(\lambda\sim \Lambda, b\sim B,u\sim U\) and \(v\sim V\) we obtain
\begin{equation}\label{S_1S_2}
T(N_1,N_2)
=
\sum_{\Lambda,B,U,V\,\,\text{dyadic}}
T_1(N_1,N_2,\Lambda,B,U,V)=\sum_{\Lambda,B,U,V\,\,\text{dyadic}}T_2(N_1,N_2,\Lambda,B,U,V),
\end{equation}where \begin{equation}\label{Sdyadic}
\begin{aligned}
&T_1(N_1,N_2,\Lambda,B,U,V)
\\
&\quad=
\sum_{\substack{\lambda\sim \Lambda\\
 b\sim B}}
\frac{\mu(\lambda b)}{\lambda b}
\sum_{\substack{r\geq1\\
r\lambda\in\mathcal Q\\
b\mid r,\ (r,\lambda)=1}}\Psi\left(\frac{r\lambda}{Q}\right)
\sum_{\substack{u\mid r\lambda\\ u\sim U}}
\sum_{\substack{v\mid r\lambda\\ v\sim V}}
\mu(u)\mu(v)
\\
&\qquad\times
\sum_{\substack{m\geq1\\u\mid m}}
\sum_{\substack{n_1\geq1\\(n_1,r\lambda)=1}}
\sum_{\substack{n_2\geq1\\v\mid n_2}}
A(m)\lambda_f(n_2)\,
c_r(m-n_1n_2)
V_0\left(\frac{m}{M}\right)
W\left(\frac{n_1}{N_1}\right)
W\left(\frac{n_2}{N_2}\right).
\end{aligned}
\end{equation} and $T_2(N_1,N_2,\Lambda,B,U,V)$ is defined in the same way as
$T_1(N_1,N_2,\Lambda,B,U,V)$, with the conditions
$(n_1,r\lambda)=1$ and $v\mid n_2$ replaced by
$(n_2,r\lambda)=1$ and $v\mid n_1$, respectively.

\subsection{The non-generic ranges}

The following lemma allows us to restrict our analysis to the ranges in which all four parameters $\Lambda,B,U,V$ are small.

\begin{lemma}\label{nongen}
Let $H=\max\{U,V\}$. We have
\begin{equation}\label{S_1fb}
T_1(N_1,N_2,\Lambda,B,U,V)\ll Q^{2+\varepsilon}\sqrt{MN}\left((B\Lambda H^{1-\theta})^{-1}+\frac{\sqrt{N_1}}{Q^{1-\theta}}\right),
\end{equation}and similarly
\begin{equation}\label{S_2fbd}
T_2(N_1,N_2,\Lambda,B,U,V)
\ll
Q^{2+\varepsilon}\sqrt{MN}
\left(
(B\Lambda H^{1-\theta_{\pi}})^{-1}+\frac{\sqrt{N_1}}{Q^{3/2-\theta_{\pi}}}
\right).
\end{equation} where $\theta=\theta_{\pi}+\theta_{f}\leq 5/14+7/64$ is the sum of admissible exponents toward the Ramanujan conjecture for $\pi$ and $f$. 

\end{lemma}

Let us begin by proving the claim for $T_1$ first. We expand the Ramanujan sum using multiplicative characters getting
\begin{equation}\label{ramanexp}
c_r(m-n_1n_2)=\frac{1}{\varphi(r)}\sum_{\chi \bmod r}\tau_r(\chi,m)\overline{\tau_r(\chi,n_1n_2)},
\end{equation}where
\begin{equation}\notag
\tau_r(\chi,m)=\sum_{a \bmod r}\chi(a)e(am/r)
\end{equation}Note that if $\chi$ is induced by the primitive character $\chi^*$ of conductor $c$, then by Lemma \ref{primdiv} its contribution towards the expansion above vanishes unless 
\[
c\mid (r/g_1)
\qquad\text{and}\qquad
c\mid  (r/g_2),
\qquad
g_1=(m,r),\quad g_2=(n_2,r),
\]in which case one has the evaluations 
\begin{equation}\label{gausseval}
\tau_r(\chi,m)
=
g_1\eta_1\tau(\chi^*)\overline{\chi^*}(m/g_1),\,\,\,\tau_r(\chi,n_1n_2)
=
g_2\eta_2\,
\tau(\chi^*)\,
\overline{\chi^*}(n_1)\overline{\chi^*}(n_2/g_2),
\end{equation}where
\begin{equation}\notag
\eta_i=
\bigl(\varphi(r)/(g_i\varphi(R_i))\bigr)
\mu(k_i)\chi^*(k_i),
\qquad R_i=r/g_i,\,\,\, k_i=R_i/c,\,\,\, i=1,2.
\end{equation}Note that $|\eta_i|\ll 1$.

\subsection{Reduction of Gauss-sum twists to twisted \texorpdfstring{$L$}{L}-values}

We next use the following lemma to bound the Gauss-sum twists in terms of the associated twisted $L$-values.

\begin{lemma}\label{gl3gauss}
With the above notations and assumptions, we have
\begin{equation}\notag
\begin{aligned}
\Bigg|
\sum_{\substack{m\geq1\\u\mid m,\ (m,r)=g_1}}
A(m)\tau_r(\chi,m)V_0(m/M)
\Bigg|\ll
Q^\varepsilon g_1\sqrt c\,M^{1/2}
[u,g_1]^{\theta_{\pi}-1/2}
\sup_{|t|\ll Q^\varepsilon}
|L(1/2+it,\pi\times\overline{\chi^*})|.
\end{aligned}
\end{equation}Here $0\leq\theta_{\pi}<1$ is an
admissible exponent toward the Ramanujan conjecture for $\pi$.

\end{lemma}

\begin{proof}
Using the evaluation \eqref{gausseval} and taking absolute
values, we see that the sum in question is at most
\begin{equation}\label{suff}
g_1\sqrt c\,|\mathcal M|,
\end{equation}
where
\begin{equation}\label{gl3twistprim}
\mathcal M=
\sum_{\substack{m\geq1\\u\mid m,\ (m,r)=g_1}}
A(m)\overline{\chi^*}(m/g_1)V_0(m/M).
\end{equation}
Put $d=[u,g_1]$. We may assume that $(d/g_1,R_1)=1$,
since otherwise the sum is empty. Writing $m=dk$, we obtain
\begin{equation}\notag
\mathcal M=
\overline{\chi^*}(d/g_1)
\sum_{\substack{k\geq1\\(k,R_1)=1}}
A(dk)\overline{\chi^*}(k)V_0(dk/M).
\end{equation}

The last sum is of the same form as $\mathcal M_1$ in the
proof of Lemma \ref{Znongen}, with $g,R,\chi$ replaced by
$d,R_1,\overline{\chi^*}$, respectively. Thus, the argument
leading to \eqref{gl3twistbd} gives, up to a negligible error,
\begin{equation}\notag
|\mathcal M|
\ll
Q^\varepsilon M^{1/2}d^{\theta_\pi-1/2}
\sup_{|t|\ll Q^\varepsilon}
|L(1/2+it,\pi\times\overline{\chi^*})|.
\end{equation}
The lemma follows upon substituting the last bound into
\eqref{suff}.
\end{proof}

In a similar manner, we obtain a bound for the Gauss-sum twist of the $GL(2)$ coefficients. 

\begin{lemma}\label{gl2gauss}
With the above notation and assumptions,
\begin{equation}\notag
\begin{aligned}
&\Bigg|
\sum_{\substack{n_1\geq1\\(n_1,r\lambda)=1}}
\sum_{\substack{n_2\geq1\\v\mid n_2,\ (n_2,r)=g_2}}
\lambda_f(n_2)\overline{\tau_r(\chi,n_1n_2)}
W(n_1/N_1)W(n_2/N_2)
\Bigg|
\\
&\qquad\ll
Q^\varepsilon g_2\sqrt c\,(N_1N_2)^{1/2}
[v,g_2]^{\theta_f-1/2}
\sup_{|t_2|\leq Q^\varepsilon}
|L(1/2+it_2,f\times\chi^*)|
\\
&\qquad\quad\times
\left(
\sup_{|t_1|\leq Q^\varepsilon}
|L(1/2+it_1,\chi^*)|
+
\mathbf{1}_{c=1}N_1^{1/2}
\right)
+O_A(Q^{-A}).
\end{aligned}
\end{equation}Here $0\leq\theta_f<1$ is an
admissible exponent toward the Ramanujan conjecture for $f$.
\end{lemma}

\begin{proof}
As in the proof of Lemma \ref{gl3gauss}, using the evaluation \eqref{gausseval} and taking absolute value, we see that the sum in
question is at most
\begin{equation}\notag
g_2\sqrt c\,|\mathcal N|,
\end{equation}
where
\begin{equation}\label{N_1N_2}
\begin{aligned}
\mathcal N=
\Bigg(
\sum_{\substack{n_1\geq1\\(n_1,r\lambda)=1}}
\chi^*(n_1)W(n_1/N_1)
\Bigg)
\Bigg(
\sum_{\substack{n_2\geq1\\v\mid n_2,\ (n_2,r)=g_2}}
\lambda_f(n_2)\chi^*(n_2/g_2)W(n_2/N_2)
\Bigg).
\end{aligned}
\end{equation}
Denote the first and the second factor by $\mathcal N_1$ and $\mathcal N_2$,
respectively.

Proceeding as in the proof of Lemma \ref{Znongen}, this time
using the Hecke relation for the $GL(2)$ coefficients
\begin{equation}\notag
\lambda_f(dk)=
\sum_{a\mid(d,k)}
\mu(a)\lambda_f(d/a)\lambda_f(k/a),
\end{equation}
with $d=[v,g_2]$, and estimating the local correction factors
using the pointwise bound
$|\lambda_f(n)|\ll n^{\theta_f+\varepsilon}$,
we obtain
\begin{equation}\notag
|\mathcal N_2|
\ll
Q^\varepsilon N_2^{1/2}[v,g_2]^{\theta_f-1/2}
\sup_{|t_2|\leq Q^\varepsilon}
|L(1/2+it_2,f\times\chi^*)|.
\end{equation}

For the first factor, Mellin inversion gives
\begin{equation}\notag
\mathcal N_1=
(2\pi i)^{-1}
\int_{(3/2)}
\widetilde W(s)N_1^sE_1(s)L(s,\chi^*)\,ds,
\end{equation}
where
\begin{equation}\notag
E_1(s)=\prod_{p\mid r\lambda}(1-\chi^*(p)p^{-s}).
\end{equation}
Shifting the contour to $\Re s=1/2$, we cross a simple pole at $s=1$
precisely when $\chi^*$ has conductor $1$. Its contribution is
\begin{equation}\notag
\mathbf{1}_{c=1}\,
N_1\widetilde W(1)\,\varphi(r\lambda)/(r\lambda).
\end{equation}Truncating by the rapid decay of $\widetilde W(s)$,
we thus obtain
\begin{equation}\notag
\begin{aligned}
|\mathcal N_1|
\ll{}&
Q^\varepsilon N_1^{1/2}\left(
\sup_{|t_1|\leq Q^\varepsilon}
|L(1/2+it_1,\chi^*)|+\mathbf{1}_{c=1} N_1^{1/2}\right).
\end{aligned}
\end{equation}
Multiplying the estimates for $\mathcal N_1$ and $\mathcal N_2$,
and then multiplying by $g_2\sqrt c$ proves the lemma.
\end{proof} 

\subsection{Estimation of the non-generic blocks}

\begin{proof}[Proof of Lemma \ref{nongen}]
Put $L=[u/(u,\lambda),v/(v,\lambda)]$. Note that
\begin{equation}\notag
u/(u,\lambda)\mid g_1,\qquad v/(v,\lambda)\mid g_2,\qquad g_i\mid r/c,
\end{equation}
so that $cL\mid r$. Using the expansion \eqref{ramanexp} and substituting the Mellin representations in the proofs of Lemmas \ref{gl3gauss} and \ref{gl2gauss} into \eqref{Sdyadic}, we interchange the order of summation and integration before taking the supremum over the Mellin variables, as in the proof of Lemma \ref{Znongen}. Estimating the local correction factors as earlier and using the rapid decay of the Mellin transforms, we thus get
\begin{equation}\label{sdyadicfinaleval}
\begin{aligned}
&T_1(N_1,N_2,\Lambda,B,U,V)\\
&\ll Q^\varepsilon
\sup_{|t_1|,|t_2|,|t_3|\ll Q^\varepsilon}
\sum_{\substack{\lambda\sim\Lambda\\b\sim B}}
\frac{1}{\lambda b}
\sum_{\substack{u\sim U\\v\sim V}}
\\
&\times
\sum_{c\ll Q/(\Lambda L)}\,\,
\sideset{}{^*}\sum_{\chi^*\bmod c}
|L(1/2+it_1,\pi\times\overline{\chi^*})|
|L(1/2+it_2,f\times\chi^*)|
\left(
|L(1/2+it_3,\chi^*)|
+\mathbf{1}_{c=1}N_1^{1/2}
\right)
\\
&\times
\sum_{\substack{r\sim Q/\Lambda\\cL\mid r\\b\mid r}}
\sum_{\substack{g_1\mid r,\,g_2\mid r\\g_1,g_2\ll r/c}}
\frac{c\sqrt{MN_1N_2}}{\varphi(r)}
\,g_1g_2[u,g_1]^{\theta_\pi-1/2}[v,g_2]^{\theta_f-1/2}.
\end{aligned}
\end{equation}
We use the upper bound $g_1g_2[u,g_1]^{\theta_\pi-1/2}[v,g_2]^{\theta_f-1/2}\ll g_1^{1/2+\theta_\pi}g_2^{1/2+\theta_f}\ll(r/c)^{1+\theta}$, where $\theta=\theta_\pi+\theta_f$, so that the last line of \eqref{sdyadicfinaleval} is
\begin{equation}
\ll Q^\varepsilon\sqrt{MN_1N_2}
\left(\frac{Q}{\Lambda c}\right)^\theta
\sum_{\substack{r\sim Q/\Lambda\\cL\mid r\\b\mid r}}1
\ll Q^\varepsilon\sqrt{MN_1N_2}
\left(\frac{Q}{\Lambda c}\right)^\theta
\frac{(b,cL)Q}{bcL\Lambda}.
\end{equation}
Substituting this for the last line of \eqref{sdyadicfinaleval} and executing the $b\sim B$ sum first using
\begin{equation}\notag
\sum_{b\sim B}\frac{(b,cL)}{b^2}\ll Q^\varepsilon/B,
\end{equation}
we get
\begin{equation}\notag
\begin{aligned}
&T_1(N_1,N_2,\Lambda,B,U,V)\\
&\ll \sup_{|t_1|,|t_2|, |t_3|\ll Q^{\varepsilon}} \frac{Q\sqrt{MN}}{B\Lambda^2}\left(\frac{Q}{\Lambda}\right)^{\theta}\sum_{\lambda\sim \Lambda}\,\,\mathop{\sum\sum}_{u\sim U, v\sim V}\frac{1}{L}\\
&\times  \mathop{\sum\sum}_{\substack{c\ll Q/(\Lambda L)\\\chi^* \bmod c}}c^{-1-\theta}|L(1/2+it_1,\pi\times\overline{\chi^*})||L(1/2+it_2,f\times\chi^*)|\left(
|L(1/2+it_3,\chi^*)|
+
\mathbf{1}_{c=1}N_1^{1/2}
\right)
\end{aligned}
\end{equation}The contribution from $\mathbf{1}_{c=1}$ to the $c$-sum is clearly $\ll N_1^{1/2}$. For the other part, Lemma \ref{mullargeseive} gives the upper bound $(Q/(\Lambda L))^{1-\theta}$. Thus,
\begin{equation}\label{mulapply}
T_1(N_1,N_2,\Lambda,B,U,V)\ll  \frac{Q^{2+\varepsilon}\sqrt{MN}}{B\Lambda^3}\sum_{\lambda\sim \Lambda}\,\mathop{\sum\sum}_{u\sim U, v\sim V}\frac{1}{L^{2-\theta}}+ \frac{Q\sqrt{N_1}\sqrt{MN}}{B\Lambda^2}\left(\frac{Q}{\Lambda}\right)^{\theta}\sum_{\lambda\sim \Lambda}\,\mathop{\sum\sum}_{u\sim U, v\sim V}\frac{1}{L}.
\end{equation}Recall that $L=[u/(u,\lambda), v/(v,\lambda)]$. Put $H=\max(U,V)$. Write $u=da$ and $v=eb$, where $d=(u,\lambda)$ and
$e=(v,\lambda)$. Then $d,e\mid\lambda$ and $L=[a,b]$. Using
\begin{equation}\label{lcmbd}
\sum_{a\sim A}\sum_{b\sim B}[a,b]^{-2+\theta}
\ll (AB)^{-2+\theta}\sum_{a\sim A}\sum_{b\sim B}(a,b)^{2-\theta} \ll \max(A,B)^{\theta-1},
\end{equation}
which follows by grouping according to $(a,b)$, we obtain
\begin{equation}\label{lsum}
\begin{aligned}
\sum_{\substack{\lambda\sim\Lambda\\u\sim U,\ v\sim V}}
L^{-2+\theta}
&\ll
\sum_{\lambda\sim\Lambda}
\sum_{d,e\mid\lambda}
\max(U/d,V/e)^{\theta-1}\ll
H^{\theta-1}
\sum_{\lambda\sim\Lambda}
d(\lambda)^2\lambda^{1-\theta}\ll
Q^\varepsilon\Lambda^{2-\theta}/H^{1-\theta}.
\end{aligned}
\end{equation}
Here we used $\max(U/d,V/e)\geq H/\lambda$, $\theta<1$, and the
divisor bound. The proof of Lemma \ref{nongen} for $T_1$ is complete after using the last bound for the two parts (specialising $\theta=1$ for the second part) in \eqref{mulapply}.

The same argument applies to $T_2$, with $\theta$ replaced by
$\theta_\pi$, since the divisibility condition now falls on $n_1$,
whose coefficient is $1$. More precisely, writing $g_2=(n_1,r)$,
the corresponding factors in \eqref{N_1N_2} are
\begin{equation}\notag
\mathcal N_1=
\sum_{\substack{n_1\geq1\\
v\mid n_1,\ (n_1,r)=g_2}}
\chi^*(n_1/g_2)W(n_1/N_1),
\qquad
\mathcal N_2=
\sum_{\substack{n_2\geq1\\(n_2,r\lambda)=1}}
\lambda_f(n_2)\chi^*(n_2)W(n_2/N_2).
\end{equation}
The same Mellin argument gives
\begin{equation}\notag
|\mathcal N_2|
\ll
Q^\varepsilon N_2^{1/2}
\sup_{|t_2|\ll Q^\varepsilon}
|L(1/2+it_2,f\times\chi^*)|
\end{equation}
and
\begin{equation}\notag
\begin{aligned}
|\mathcal N_1|
\ll
Q^\varepsilon N_1^{1/2}[v,g_2]^{-1/2}
\left(
\sup_{|t_1|\ll Q^\varepsilon}
|L(1/2+it_1,\chi^*)|
+
\mathbf1_{c=1}
\sqrt{\frac{N_1}{[v,g_2]}}
\right).
\end{aligned}
\end{equation}
The contribution from the first term of $|\mathcal {N}_1|$ above is therefore
estimated as above, with $\theta$ replaced by $\theta_\pi$.
Let $P_2$ denote the principle residue contribution. Recall that
$L=[u/(u,\lambda),v/(v,\lambda)]$ and $N=N_1N_2$.
The analogue of \eqref{sdyadicfinaleval} gives
\begin{equation}\notag
\begin{aligned}
P_2\ll
Q^\varepsilon\sqrt{N_1}\sqrt{MN}
\sum_{\substack{\lambda\sim\Lambda\\b\sim B}}
\frac1{\lambda b}
\sum_{\substack{u\sim U\\v\sim V}}
\sum_{\substack{r\asymp Q/\Lambda\\L\mid r,\ b\mid r}}
\frac1{\varphi(r)}
\sum_{g_1,g_2\mid r}
g_1g_2[u,g_1]^{\theta_\pi-1/2}[v,g_2]^{-1}.
\end{aligned}
\end{equation}
Using $g_1g_2[u,g_1]^{\theta_\pi-1/2}[v,g_2]^{-1}
\ll g_1[u,g_1]^{\theta_\pi-1/2}\ll
g_1^{1/2+\theta_\pi}
\leq r^{1/2+\theta_\pi}$, the sum over $r,g_1,g_2$ is the last display is 
\begin{equation}\notag
\begin{aligned}
\ll
Q^\varepsilon
\left(\frac Q\Lambda\right)^{\theta_\pi-1/2}
\sum_{\substack{[b,L]\mid r\\r\asymp Q/\Lambda}}1\ll 
Q^\varepsilon
\left(\frac Q\Lambda\right)^{1/2+\theta_\pi}
\frac{(b,L)}{bL}.
\end{aligned}
\end{equation}
Substituting this and executing the $b$-sum first, as before,
we obtain
\begin{equation}\notag
\begin{aligned}
P_2
\ll
\frac{Q^\varepsilon\sqrt{N_1}\sqrt{MN}}{B\Lambda}
\left(\frac Q\Lambda\right)^{1/2+\theta_\pi}
\sum_{\lambda\sim\Lambda}
\sum_{\substack{u\sim U\\v\sim V}}
\frac1L\ll
\frac{Q^{1/2+\theta_\pi+\varepsilon}
\sqrt{N_1}\sqrt{MN}}
{B\Lambda^{1/2+\theta_\pi}},
\end{aligned}
\end{equation}where we used \eqref{lsum}. This is dominated by the second term in the right hand side of \eqref{S_2fbd}.
\end{proof}

We now turn to the ranges in which $\Lambda,B,U,V$ are small and transform the sums in \eqref{S_1S_2} using the $GL(2)$ and $GL(1)$ functional equations.

\section{The case with small $N_1$ and Kuznetsov formula}

\subsection{Voronoi summation in the second variable}

Here we start with expression $T_1$ in \eqref{S_1S_2} and use the Hecke relation 
\begin{equation}\notag
\lambda_f(vk)
=
\sum_{a\mid(v,k)}
\mu(a)\lambda_f(v/a)\lambda_f(k/a),
\end{equation} to get
\begin{equation}\notag
\begin{aligned}
&T_1(N_1,N_2,\Lambda,B,U,V)=
\sum_{\substack{\lambda\sim\Lambda\\b\sim B}}
\frac{\mu(\lambda b)}{\lambda b}
\sum_{\substack{u\sim U\\v\sim V}}
\mu(u)\mu(v)
\sum_{a\mid v}\mu(a)\lambda_f(v/a)
\\
&\qquad\qquad\qquad\times
\sum_{\substack{r\geq1\\r\lambda\in\mathcal Q\\
[b,L]\mid r,\ (r,\lambda)=1}}
\Psi(r\lambda/Q)
\sum_{\substack{m\geq1\\u\mid m}}
\sum_{\substack{n_1\geq1\\(n_1,r\lambda)=1}}
\sum_{n_2\geq1}
A(m)\lambda_f(n_2)
\\
&\qquad\qquad\qquad\times
c_r(m-av n_1n_2)
V_0(m/M)W(n_1/N_1)W(av n_2/N_2).
\end{aligned}
\end{equation}
where $L=[u/(u,\lambda),v/(v,\lambda)]$. We wish to next apply $GL(2)$ Voronoi over the $n_2$-sum. To facilitate this, we fix $(av,r)=d$ and write $r=dr'$. Renaming $r'$ as $r$ and using Lemma \ref{ramadecom} to further decompose the Ramanujan sum we get
\begin{equation}\label{Msepa}
T_1(N_1,N_2,\Lambda,B,U,V)=
\sum_{\substack{\lambda\sim\Lambda\\b\sim B}}
\frac{\mu(\lambda b)}{\lambda b}
\sum_{\substack{u\sim U\\v\sim V}}
\mu(u)\mu(v)\sum_{a\mid v}\mu(a)\lambda_f(v/a)\sum_{\substack{d\mid av\\(d,\lambda)=1}}
\sum_{k\mid d}k\mu(d/k)\,
\mathcal M,
\end{equation}where, with $\lambda,b,u,v,a,d,k$ fixed,
\begin{equation}\notag
\begin{aligned}
\mathcal M
={}&
\sum_{\substack{m\geq1\\u\mid m,\ k\mid m}}
\sum_{\substack{n_1\geq1\\(n_1,d\lambda)=1}}
\sum_{n_2\geq1}
A(m)\lambda_f(n_2)
V_0(m/M)W(n_1/N_1)W(n_2/X)
\\
&\quad\times
\sum_{\substack{r\geq1\\dr\lambda\in\mathcal Q\\
\ell_d\mid r\\(r,\lambda n_1h)=1}}\Psi\left(\frac{dr\lambda}{Q}\right)
c_r\bigl(m/k-n_1hn_2\bigr),
\end{aligned}
\end{equation}
and
\begin{equation}\notag
X=N_2/(av),
\qquad
\ell_d=[b,L]/([b,L],d),\qquad h=av/k.
\end{equation}The $GL(2)$ Voronoi formula transforms the $n_2$-sum above into
\begin{equation}\notag
\begin{aligned}
\sum_{n_2\geq1}\lambda_f(n_2)
c_r(m/k-n_1hn_2)W(n_2/X)
=
\frac{X}{r}\sum_{\pm}\sum_{n_2\geq1}\lambda_f(n_2)
S\left(m/k,\pm\lambda n_2\overline{\lambda n_1h};r\right)
\mathcal W^\pm(n_2X/r^2),
\end{aligned}
\end{equation}
where 
\begin{equation}\notag
\mathcal W^\pm(y)
=
\int_0^\infty W(z)\mathcal J_f^\pm(4\pi\sqrt{yz})\,dz.
\end{equation}
Substituting the dual sum into $\mathcal M$, we obtain
\begin{equation}\notag
\begin{aligned}
\mathcal M
={}&\frac{X}{r}\sum_{\pm}
\sum_{\substack{m\geq1\\u\mid m,\ k\mid m}}
\sum_{\substack{n_1\geq1\\(n_1,d\lambda)=1}}
\sum_{n_2\geq1}
A(m)\lambda_f(n_2)
V_0(m/M)W(n_1/N_1)
\\
&\quad\times
\sum_{\substack{r\geq1\\dr\lambda\in\mathcal Q\\
\ell_d\mid r\\(r,\lambda n_1h)=1}}\Psi\left(\frac{dr\lambda}{Q}\right)
S\left(m/k,\pm\lambda n_2\overline {\lambda n_1h};r\right)
\mathcal W^\pm(n_2X/r^2),
\end{aligned}
\end{equation}

\subsection{Averages of Kloosterman sums}

We fix $q_1\in\mathcal Q_1$, divide dual $n_2$-sum into dyadic blocks $n_2\sim T\ll r^2/X$ and denote the resulting contribution by $\mathcal M_{q_1,T}$ so that 
\begin{equation}\label{q1dya}
\mathcal M
=
\sum_{q_1\in\mathcal{Q}_1}\sum_{\substack{T\,\text{dyadic}\\T\ll r^2/X}}\mathcal M_{q_1,T}.
\end{equation}Put
\begin{equation}\notag
s_0=
\left[\ell_d,\frac{q_1}{(q_1,d\lambda)}\right],
\qquad
C=Q/(d\lambda s_0).
\end{equation}
The conditions $\ell_d\mid r$ and $q_1\mid d\lambda r$ are together
equivalent to $s_0\mid r$. We therefore write $r=s_0c$. For each block, set
\begin{equation}\notag
\widetilde m=m/k,\qquad
\widetilde n=\lambda n_2,\qquad
\widetilde r=\lambda hn_1,\qquad
\widetilde s=s_0.
\end{equation}
The Kloosterman sum then becomes
\begin{equation}\notag
S\left(m/k,\pm\lambda n_2\overline{\lambda hn_1};r\right)
=
S\left(\pm\widetilde n,
\widetilde m\,\overline{\widetilde r};
\widetilde s c\right),
\end{equation}
while $(r,\lambda hn_1)=1$ becomes
$(\widetilde r,\widetilde s)=(c,\widetilde r)=1$.

Define
\begin{equation}\notag
\alpha_{\widetilde m}
=
A(k\widetilde m)\,
\mathbf 1_{u\mid k\widetilde m}\,
V_0(k\widetilde m/M).
\end{equation}
Also, put
\begin{equation}\notag
\beta_{\widetilde n,\widetilde r,\widetilde s}
=
\lambda_f(\widetilde n/\lambda)\,
U(\widetilde n/(\lambda T))\,
W(\widetilde r/(\lambda hN_1))
\end{equation}
when
\begin{equation}\notag
\lambda\mid\widetilde n,\qquad
\lambda h\mid\widetilde r,\qquad
\widetilde s=s_0,\qquad
(\widetilde r/(\lambda h),d\lambda)=1,
\end{equation}
and set $\beta_{\widetilde n,\widetilde r,\widetilde s}=0$ otherwise.
We obtain
\begin{equation}\notag
\begin{aligned}
\mathcal M_{q_1,T}=
\frac{X}{s_0C}
\mathop{\sum\sum\sum\sum}_{\substack{
\widetilde m\asymp M_0,\ \widetilde n\asymp N_0\\
\widetilde r\asymp R_0,\ \widetilde s\asymp S_0\\
(\widetilde r,\widetilde s)=1}}
\alpha_{\widetilde m}
\beta_{\widetilde n,\widetilde r,\widetilde s}
\sum_{\substack{c\geq1\\(c,\widetilde r)=1}}
G_T^\pm(c,\widetilde m,\widetilde n,\widetilde r,\widetilde s)
S\left(\pm\widetilde n,
\widetilde m\,\overline{\widetilde r};
\widetilde s c\right),
\end{aligned}
\end{equation}
where
\begin{equation}\notag
G_T^\pm(c,\widetilde m,\widetilde n,\widetilde r,\widetilde s)
=
(C/c)\Psi(c/C)\,
\mathcal W^\pm\left(
\frac{\widetilde nX}{\lambda s_0^2c^2}
\right),
\end{equation}and
\begin{equation}\notag
M_0=M/k,\qquad
N_0=\lambda T,\qquad
R_0=\lambda hN_1,\qquad
S_0\asymp s_0.
\end{equation}
To bound the above averages of Kloosterman sums, we apply the classical
estimate of Deshouillers--Iwaniec (see \cite[Theorem 10 and
Section 9]{DI}), using the Kim--Sarnak bound $\theta=7/64$
for the exceptional eigenvalues. The standing hypothesis there
requires
\begin{equation}\notag
\mathfrak X:=\frac{CS_0\sqrt{R_0}}{4\pi\sqrt{M_0N_0}}
\asymp
\frac{Q}{d\lambda}
\sqrt{\frac{avN_1}{MT}}\gg1.
\end{equation}
Since $T\ll r^2/X\asymp r^2av/N_2\asymp
(Q/d\lambda)^2av/N_2$, this is satisfied if
\begin{equation}\label{hypo1}
\sqrt{\frac{N_1N_2}{M}}\gg 1
\end{equation}
which is the range we will be working with. The weight function
$G_T^\pm$ is also easily seen to satisfy the required derivative
bounds. Hence, proceeding as in \cite[Section 9]{DI}, using the
spectral large sieve \cite[Theorem 2]{DI} and noting that
$\widetilde s=s_0$ is fixed, we obtain
\begin{equation}\notag
\mathcal M_{q_1,T}
\ll Q^\varepsilon\frac{X}{s_0C}\,
L(C,M_0,N_0,R_0,S_0)
\|\boldsymbol{\alpha}\|_2\|\boldsymbol{\beta}\|_2,
\end{equation}
where $\boldsymbol{\alpha}=\{\alpha_{\widetilde{m}}\}_{\widetilde{m}\geq 1}$
and $\boldsymbol{\beta}=\{\beta_{\widetilde n,\widetilde r,\widetilde s}\}
_{\widetilde n,\widetilde r,\widetilde s\geq 1}$ and
\begin{equation}\notag
\begin{aligned}
L(C,M_0,N_0,R_0,S_0)
=&CS_0R_0
\left(1+\sqrt{\frac{M_0}{R_0S_0}}\right)
\left(1+\sqrt{\frac{N_0}{R_0S_0}}\right)
\left(1+\mathfrak X^2\right)^{7/64}.
\end{aligned}
\end{equation}
By using the Ramanujan on average bounds for $GL(3)$ and $GL(2)$
coefficients, we obtain
\begin{equation}\notag
\|\boldsymbol{\alpha}\|_2^2
\ll \sum_{m\asymp M}|A(m)|^2
\ll Q^\varepsilon M,
\qquad
\|\boldsymbol{\beta}\|_2^2
\ll N_1\sum_{n_2\asymp T}|\lambda_f(n_2)|^2
\ll Q^\varepsilon N_1T.
\end{equation}
Recall that $T\ll T_0= Q^2av/(d^2\lambda^2N_2)$.
Since $k\mid d$, we also have
\begin{equation}\notag
\frac{M_0}{R_0S_0}
\asymp\frac{M}{\lambda avN_1s_0}
\ll\frac{M}{N_1},
\qquad
\frac{N_0}{R_0S_0}
\asymp\frac{kT}{avN_1s_0}
\ll Q^\varepsilon\frac{Q^2}{N_1N_2}.
\end{equation}
Furthermore,
\begin{equation}\notag
\mathfrak X^2
\asymp\frac{N_1N_2}{M}\frac{T_0}{T}.
\end{equation}
Combining this factor with $T^{1/2}$ from the bound for
$\|\boldsymbol{\beta}\|_2$, the resulting expression is increasing
in $T$, since $7/64<1/2$. Hence, using
$T\ll T_0$ and noting that
\begin{equation}\notag
\frac{X}{s_0C}CS_0R_0\sqrt{MN_1T_0}
\asymp
\frac{Q\sqrt{av}}{dk}
M^{1/2}N_1^{3/2}N_2^{1/2},
\end{equation}
we obtain
\begin{equation}\notag
\begin{aligned}
|\mathcal M_{q_1,T}|
\ll &
Q^{1+\varepsilon}\frac{\sqrt{av}}{dk}
M^{1/2}N_1^{3/2}N_2^{1/2}
\left(1+\sqrt{\frac{M}{N_1}}\right)
\left(1+\frac{Q}{\sqrt{N_1N_2}}\right)
\left(1+\frac{N_1N_2}{M}\right)^{7/64}.
\end{aligned}
\end{equation}
Using $\#\mathcal Q_1\ll Q^{\delta}$ and substituting the above
bound into \eqref{q1dya} we get
\begin{equation}\notag
\mathcal{M}\ll Q^{1+\delta+\varepsilon}\frac{\sqrt{av}}{dk}
M^{1/2}N_1^{3/2}N_2^{1/2}
\left(1+\sqrt{\frac{M}{N_1}}\right)
\left(1+\frac{Q}{\sqrt{N_1N_2}}\right)
\left(1+\frac{N_1N_2}{M}\right)^{7/64}.
\end{equation}
Substituting in \eqref{Msepa} we thus obtain
\begin{equation}
\begin{aligned}
&T_1(N_1,N_2,\Lambda,B,U,V)\\
&\ll Q^{1+\delta+\varepsilon}
M^{1/2}N_1^{3/2}N_2^{1/2}
\left(1+\sqrt{\frac{M}{N_1}}\right)
\left(1+\frac{Q}{\sqrt{N_1N_2}}\right)
\left(1+\frac{N_1N_2}{M}\right)^{7/64}\\
&\qquad\qquad\qquad\times
\sum_{\substack{\lambda\sim\Lambda\\b\sim B}}
\frac{1}{\lambda b}
\sum_{\substack{u\sim U\\v\sim V}}
\sum_{a\mid v}|\lambda_f(v/a)|
\sum_{\substack{d\mid av\\(d,\lambda)=1}}
\sum_{k\mid d}\frac{\sqrt{av}}{d}.
\end{aligned}
\end{equation}
Using Ramanujan bound on average
for $GL(2)$ we see that the last line in the last display
above is
\begin{equation}\notag
\begin{aligned}
\ll Q^\varepsilon U
\sum_{v\sim V}\sum_{a\mid v}
|\lambda_f(v/a)|\sqrt{av}\ll Q^\varepsilon UV
\sum_{a\ll V}\sum_{w\sim V/a}|\lambda_f(w)|
\ll Q^\varepsilon UV^2.
\end{aligned}
\end{equation}
With this we have :
\begin{lemma}\label{kuzfb}
Continuing with the above notations, we have
\begin{equation}
\begin{aligned}
&T_1(N_1,N_2,\Lambda,B,U,V)\\
&\ll UV^2 Q^{1+\delta+\varepsilon}
M^{1/2}N_1^{3/2}N_2^{1/2}
\left(1+\sqrt{\frac{M}{N_1}}\right)
\left(1+\frac{Q}{\sqrt{N_1N_2}}\right)
\left(1+\frac{N_1N_2}{M}\right)^{7/64}.
\end{aligned}
\end{equation}
\end{lemma}

We combine the last lemma and Lemma \ref{nongen} to give the concluding estimate for $T(N_1,N_2)$ which will be used when $N_1$ is small.

\subsection{Optimisation of the dyadic parameters}

\begin{lemma}\label{S1optimised}
Let $N=N_1N_2$. Then
\begin{equation}\notag
\begin{aligned}
|T(N_1,N_2)|
\ll{}&
Q^{2+\varepsilon}\sqrt{MN}
\max\left\{1,\frac{N}{Q^2}\right\}^{1/2}
\\
&\times
\left(
Q^{\delta/13}
\left(
\left(
\sqrt{\frac{N_1}{N_2}}+\sqrt{\frac{M}{N_2}}
\right)
\left(1+\frac NM\right)^{7/64}
\right)^{1/13}
+Q^{-15/448}
\right).
\end{aligned}
\end{equation}
\end{lemma}

\begin{proof}
Put
\begin{equation}\notag
F=\max\{1,N/Q^2\}^{1/2},
\qquad
Y=\Lambda BH,
\end{equation}
and
\begin{equation}\notag
Z=
Q^\delta
\left(
\sqrt{\frac{N_1}{N_2}}+\sqrt{\frac{M}{N_2}}
\right)
\left(1+\frac NM\right)^{7/64}.
\end{equation}
Observe that
\begin{equation}\notag
\frac{N_1}{Q}
\left(1+\sqrt{\frac M{N_1}}\right)
\left(1+\frac Q{\sqrt N}\right)
=
\left(1+\frac{\sqrt N}{Q}\right)
\left(
\sqrt{\frac{N_1}{N_2}}+\sqrt{\frac M{N_2}}
\right).
\end{equation}
Since $1+\sqrt N/Q\ll F$ and $(BUV)^3\leq Y^6$,
Lemma \ref{kuzfb} gives
\begin{equation}\label{N_1biginter}
\frac{|T_1(N_1,N_2,\Lambda,B,U,V)|}{FQ^2\sqrt{MN}}
\ll Q^\varepsilon Y^6Z.
\end{equation}
On the other hand, after dividing my $FQ^2\sqrt{MN}$ the second term of \eqref{S_1fb} becomes
\begin{equation}\notag
\frac{\sqrt{N_1}}{FQ^{1-\theta}}
\leq
\frac{N^{1/4}}{FQ^{1-\theta}}
\leq Q^{-1/2+\theta}.
\end{equation}
Hence, taking $\theta=5/14+7/64=209/448$ and using
$1-\theta\geq1/2$, we deduce from Lemma \ref{nongen} and \eqref{N_1biginter} that
\begin{equation}\notag
\frac{|T_1(N_1,N_2,\Lambda,B,U,V)|}{FQ^2\sqrt{MN}}
\ll 
\begin{cases}
Y^6Z,\\[2pt]
Y^{-1/2}+Q^{-15/448}.
\end{cases}
\end{equation}The claimed bound follows after choosing from the last two bound depending on $Y\leq Z^{-2/13}$ or $Y>Z^{-2/13}$.
\end{proof}

\section{ Reciprocity and bilinear forms in Kloosterman sums }

We now give a second estimate for \(T(N_1,N_2)\), which will be useful when \(N_1\) is not too small. Once again our starting point is the expression \(T_2\) from (6.5).
\begin{equation}\notag
\begin{aligned}
&T_2(N_1,N_2,\Lambda,B,U,V)
\\
&\quad=
\sum_{\substack{\lambda\sim \Lambda\\
 b\sim B}}
\frac{\mu(\lambda b)}{\lambda b}
\sum_{\substack{r\geq1\\
r\lambda\in\mathcal Q\\
b\mid r,\ (r,\lambda)=1}}\Psi\left(\frac{r\lambda}{Q}\right)
\sum_{\substack{u\mid r\lambda\\ u\sim U}}
\sum_{\substack{v\mid r\lambda\\ v\sim V}}
\mu(u)\mu(v)
\\
&\qquad\times
\sum_{\substack{m\geq1\\u\mid m}}
\sum_{\substack{n_2\geq1\\(n_2,r\lambda)=1}}
\sum_{\substack{n_1\geq1\\v\mid n_1}}
A(m)\lambda_f(n_2)\,
c_r(m-n_1n_2)
V_0\left(\frac{m}{M}\right)
W\left(\frac{n_1}{N_1}\right)
W\left(\frac{n_2}{N_2}\right).
\end{aligned}
\end{equation}We next wish to apply Poisson summation to the $n_1$-sum. We proceed as in the previous section writing $n_1=vn_1'$ and renaming $n_1'$ as $n_1$, we fix
$(v,r)=d$ and write $r=dr'$. Renaming $r'$ as $r$ and using
Lemma \ref{ramadecom} to decompose the Ramanujan sum, we obtain
\begin{equation}\label{Msepa2}
\begin{aligned}
T_2(N_1,N_2,\Lambda,B,U,V)=
\sum_{\substack{\lambda\sim\Lambda\\b\sim B}}
\frac{\mu(\lambda b)}{\lambda b}
\sum_{\substack{u\sim U\\v\sim V}}
\mu(u)\mu(v)
\sum_{\substack{d\mid v\\(d,\lambda)=1}}
\sum_{k\mid d}k\mu(d/k)\,
\mathcal M_2,
\end{aligned}
\end{equation}
where, with $\lambda,b,u,v,d,k$ fixed,
\begin{equation}\label{M_2}
\begin{aligned}
\mathcal M_2
={}&
\sum_{\substack{m\geq1\\u\mid m,\ k\mid m}}
\sum_{n_1\geq1}
\sum_{\substack{n_2\geq1\\(n_2,d\lambda)=1}}
A(m)\lambda_f(n_2)
V_0(m/M)W(n_1/X)W(n_2/N_2)
\\
&\quad\times
\sum_{\substack{r\geq1\\dr\lambda\in\mathcal Q\\
\ell_d\mid r\\(r,\lambda n_2h)=1}}
\Psi(dr\lambda/Q)
c_r\bigl(m/k-hn_1n_2\bigr),
\end{aligned}
\end{equation}
and
\begin{equation}\notag
X=N_1/v,
\qquad
\ell_d=[b,L]/([b,L],d),
\qquad
h=v/k.
\end{equation}

\subsection{Poisson summation in the first variable and reciprocity}

Put $R=Q/(d\lambda)$. For fixed $m,n_2,r$, write
\begin{equation}\notag
m_0=m/k,
\qquad
H=hn_2,
\qquad
D=\lambda hn_2.
\end{equation}
Thus $(r,D)=1$. Opening the Ramanujan sum and applying Poisson
summation in $n_1$, we obtain
\begin{equation}\label{n_1poisson}
\begin{aligned}
\sum_{n_1\geq1}c_r(m_0-Hn_1)W(n_1/X)&=
\sideset{}{^*}\sum_{a\bmod r}
e\left(\frac{am_0}{r}\right)
\sum_{n_1\geq1}W(n_1/X)
e\left(-\frac{aHn_1}{r}\right)
\\
&\quad=
X\sum_{\substack{n_3\in\mathbb Z\\(n_3,r)=1}}
\widehat W(n_3X/r)
e\left(\frac{\overline Hn_3m_0}{r}\right),
\end{aligned}
\end{equation}
where
\begin{equation}\notag
\widehat W(y)=\int_{\mathbb R}W(x)e(-xy)\,dx.
\end{equation}
Integrating by parts allows us to restrict 
$|n_3|\ll R/ X$, up to a negligible error. The contribution of zero frequency $n_3=0$ vanishes due to the condition $(n_3,r)=1$.

We next apply reciprocity followed by Poisson summation in $r$, reducing the expression once again to an average of Kloosterman sums. Indeed, reciprocity gives
\begin{equation}\label{reci}
e\left(\frac{\overline Hn_3m_0}{r}\right)
=
e\left(-\frac{\overline r\,\lambda n_3m_0}{D}\right)
e\left(\frac{n_3m_0}{Hr}\right).
\end{equation}To facilitate the application of a large seive inequality at a later stage, we separate the variables $r$ and $m_0$ from the second factor using Mellin inversion. Put
\begin{equation}\notag
\mathscr T=1+M/(N_1N_2)
\end{equation}
Since the phase
\begin{equation}\notag
\frac{n_3m_0}{Hr}\ll \frac{n_3M}{vN_2r}\ll M/(N_1N_2),
\end{equation}one can write
\begin{equation}\label{mellininvtwist}
e\left(\frac{n_3m_0}{Hr}\right)
=
\int_{\substack{\Re(s)=\varepsilon\\\Im(s)\ll\mathscr{T}}}\widetilde{w}(s)
\left(\frac{n_3m_0}{Hr}\right)^{-s}\,dt,
\end{equation}where $w(x)=w_0(N_1N_2x/M)e(x)$ and $w_0$ is a smooth compactly supported function around the origin. Stationary phase gives that the on line of integration above we have
\begin{equation}\notag
\widetilde{w}(s)\ll\mathscr{T}^{-1/2},
\qquad
\int |\widetilde{w}(s)|\,dt
\ll\mathscr{T}^{1/2},
\end{equation}Substituting \eqref{mellininvtwist}, \eqref{reci} and \eqref{n_1poisson} into \eqref{M_2} we arrive at
\begin{equation}\label{firstpoisson}
\begin{aligned}
|\mathcal M_2|
\ll{}&
Q^\varepsilon X\mathscr T^{1/2}
\sup_{\substack{\Re(s)=\varepsilon\\
|\Im(s)|\ll Q^\varepsilon\mathscr T}}
\sum_{\substack{n_2\geq1\\}}
|\lambda_f(n_2)W(n_2/N_2)|
\\
&\times
\Bigg|\sum_{0<|n_3|\ll \frac{R}{X}}\,\,
\sum_{\substack{m_0\geq1\\u\mid km_0}}
A(km_0)V_0(km_0/M)m_0^{-s}
\\
&\qquad\times
\sum_{\substack{r\geq1\\
dr\lambda\in\mathcal Q\\
\ell_d\mid r\\
(r,Dn_3)=1}}
r^s\Psi(r/R)\widehat W(n_3X/r)
e\left(-\frac{\overline r\,\lambda n_3m_0}{\lambda hn_2}\right)
\Bigg|.
\end{aligned}
\end{equation}

We now fix $q_1\in\mathcal Q_1$ and denote the corresponding
 contribution by $\mathcal M_{2,q_1}$ so that
 \begin{equation}\label{poissonq1fix}
 |\mathcal{M}_2|\ll \sum_{q_1\in\mathcal Q_1}\mathcal M_{2,q_1}.
 \end{equation}
 
Put
\begin{equation}\notag
s_0=[\ell_d,q_1/(q_1,d\lambda)],
\qquad
C=R/s_0.
\end{equation}
As earlier, the divisibility conditions on $r$ become $s_0\mid r$.
The contribution vanishes unless $(s_0,Dn_3)=1$.
Writing $r=s_0{r_0}$, we remove the condition $({r_0},n_3)=1$
by M\"obius inversion:
\begin{equation}\notag
\mathbf1_{({r_0},n_3)=1}
=
\sum_{\substack{j\mid |n_3|\\j\mid{r_0}}}\mu(j).
\end{equation}
For each $j$, write ${r_0}=jz$, and define
\begin{equation}\notag
F_{n_3,s}(y)
=
\Psi(y)\widehat W\left(\frac{n_3X}{Ry}\right)y^s,
\qquad
\widehat F_{n_3,s}(\xi)
=
\int_{\mathbb R}F_{n_3,s}(y)e(-\xi y)\,dy.
\end{equation}
Keeping the condition $(z,D)=1$, Poisson summation modulo $D$
gives
\begin{equation}\label{secondpoisson}
\begin{aligned}
&\sum_{\substack{r\geq1\\s_0\mid r\\(r,Dn_3)=1}}
r^s\Psi(r/R)\widehat W(n_3X/r)
e\left(-\frac{\overline r\,\lambda n_3m_0}{D}\right)
\\
&\quad=
\frac{CR^s}{D}
\sum_{\substack{j\mid |n_3|\\(j,D)=1}}
\frac{\mu(j)}{j}
\sum_{r'\in\mathbb Z}
S\left(-\overline{s_0}\lambda(n_3/j)m_0,r';D\right)
\widehat F_{n_3,s}\left(\frac{r'C}{jD}\right).
\end{aligned}
\end{equation}
On $\Re(s)=\varepsilon$, we have
$\widehat F_{n_3,s}(\xi)\ll1$, uniformly in $\Im(s)$.
Moreover, integration by parts allows us to restrict to
\begin{equation}\notag
|r'|\ll Q^\varepsilon(jD/C)(1+|\Im(s)|)\ll Q^\varepsilon jD\mathscr{T}/C .
\end{equation}

We treat $r'=0$ separately, since the Kloosterman sum then
reduces to a Ramanujan sum.
\subsection{The zero frequency $r'=0$.}
Put
\begin{equation}\notag
D=\lambda hn_2,
\qquad
\nu=\lambda |n_3|/j,
\qquad
\Delta=u\lambda v.
\end{equation}
Since $(s_0,D)=1$, we have
\begin{equation}\notag
S\left(-\overline{s_0}\lambda(n_3/j)m_0,0;D\right)
=c_D(\nu m_0).
\end{equation}
Combining \eqref{firstpoisson} and \eqref{secondpoisson},
we use $\widehat F_{n_3,s}(0)\ll1$ and drop the outer
coprimality conditions to arrive at
\begin{equation}\label{zeroM2q}
\begin{aligned}
|\mathcal M_{2,q_1}^{0}|
\ll{}&
Q^\varepsilon XC\mathscr T^{1/2}
\sup_{\substack{\Re(s)=\varepsilon\\
|\Im(s)|\ll Q^\varepsilon\mathscr T}}
\,\,\sum_{n_3\ll Q^\varepsilon R/X}
\sum_{j\mid |n_3|}\frac{1}{j}\,
\mathcal Z_\nu(s),
\end{aligned}
\end{equation}
where
\begin{equation}\label{Zv}
\begin{aligned}
\mathcal Z_\nu(s)
={}&
\sum_{n_2\asymp N_2}\frac{|\lambda_f(n_2)|}{D}
\Bigg|
\sum_{\substack{m_0\geq1\\u\mid km_0}}
A(km_0)V_0(km_0/M)m_0^{-s}
c_D(\nu m_0)
\Bigg|.
\end{aligned}
\end{equation}
Opening the Ramanujan sum and writing $m=km_0$, the inner sum becomes
\begin{equation}\label{msum}
\sum_{a\mid D}a\mu(D/a)
\sum_{\substack{m\geq1\\\ell_a\mid m}}
A(m)V_0(m/M)(m/k)^{-s},
\qquad
\ell_a=[u,ka/(a,\nu)].
\end{equation}
The condition $\ell_a\mid m$ restricts $a\ll \nu M/k$. This restriction
will be useful for small $M$.

As in the proof of Lemma \ref{Znongen}, we write the
$m$-sum in \eqref{msum} as a Mellin integral in $z$ involving $L(z-s,\pi)$.
Shifting the contour to $\Re(z)=\Re(s)-\varepsilon$ and applying
the functional equation, we obtain
\begin{equation}\label{seceondmellin}
\Bigg|
\sum_{\substack{m\geq1\\\ell_a\mid m}}
A(m)V_0(m/M)(m/k)^{-s}
\Bigg|
\ll
Q^\varepsilon\mathscr T^{3/2}
\sup_{t\in\mathbb R}|E_\pi(-\varepsilon+it;\ell_a)|.
\end{equation}
Here the gamma-factor ratio, together
with the rapid decay of $\widetilde V_0(z)$, contributes
$(1+|\Im(s)|)^{3/2+O(\varepsilon)}$, while the dual $L$-function
is bounded by absolute convergence. Specializing \eqref{correction} to the untwisted sum without a
coprimality restriction, the correction factor takes the form
\begin{equation}\notag
E_\pi(z;\ell)
=
\sum_{ab\mid\ell}
\mu(a)\mu^2(ab)
A_\pi\bigl(a,\ell/(ab)\bigr)(ab^2)^{-z}.
\end{equation}

To estimate these correction factors on average, put
\begin{equation}\notag
\mathcal E_\pi(n)=\sum_{xy\mid n}|A_\pi(x,y)|.
\end{equation}
Then
\begin{equation}\notag
\sup_{t\in\mathbb R}|E_\pi(-\varepsilon+it;\ell_a)|
\ll Q^\varepsilon\mathcal E_\pi(\ell_a).
\end{equation}
Note that by definition $\ell_a\mid uka$. Moreover since $a|D$, we get $\ell_a\mid uk D=\Delta n_2$, and so we may bound
$\mathcal E_\pi(\ell_a)$ by $\mathcal E_\pi(\Delta n_2)$. We claim that
\begin{equation}\notag
\sum_{n\leq Z}\mathcal E_\pi(n)^2
\ll Z^{1+\varepsilon}.
\end{equation}
Indeed, Cauchy's inequality and the divisor bound give
\begin{equation}\label{twistedavg}
\sum_{n\leq Z}\mathcal E_\pi(n)^2
\ll
Z^{1+\varepsilon}
\sum_{xy\leq Z}\frac{|A_\pi(x,y)|^2}{xy}.
\end{equation}
The claim follows after using the Hecke relation
\begin{equation}\notag
A_\pi(x,y)
=
\sum_{a\mid(x,y)}
\mu(a)A_\pi(x/a,1)A(y/a)
\end{equation}
and the Ramanujan on average bounds for $A_\pi(n,1)$ and $A(n)$ to see that the last $x,y$ is bounded by at most $Z^{\varepsilon}$.

Substituting \eqref{seceondmellin} and \eqref{msum} into \eqref{Zv} we thus obtain
\begin{equation}
\mathcal Z_\nu(s)\ll \sum_{n_2\asymp N_2}
|\lambda_f(n_2)|\mathcal E_\pi(\Delta n_2)\frac{1}{D}
\sum_{\substack{a\mid D\\a\ll\nu M/k}}a\ll Q^{\varepsilon}\mathscr{T}^{3/2}\sum_{n_2\asymp N_2}
|\lambda_f(n_2)|\mathcal E_\pi(\Delta n_2)\min\left(1,\frac{\nu M}{kD}\right)
\end{equation}We have $\nu M/(kD)\ll |n_3|M/(jvN_2)$ and consequently,
\begin{equation}\notag
\begin{aligned}
\mathcal Z_\nu(s)
\ll
Q^\varepsilon\mathscr T^{3/2}
\min\left(1,\frac{|n_3|M}{jvN_2}\right)
\sum_{n_2\asymp N_2}
|\lambda_f(n_2)|\mathcal E_\pi(\Delta n_2).
\end{aligned}
\end{equation}Applying Cauchy--Schwarz ineqaulity to the last $n_2$-sum followed by Ramanujan on average for the $GL(2)$ coefficients and \eqref{twistedavg}, it follows that
\begin{equation}\notag
\mathcal Z_\nu(s)
\ll
Q^\varepsilon\Delta^{1/2}\mathscr T^{3/2}
\min\left(N_2,\frac{|n_3|M}{jv}\right).
\end{equation}

Since $X=N_1/v$, $j\geq1$, and
$|n_3|\ll Q^\varepsilon R/X$, we have
\begin{equation}\notag
\min\left(N_2,\frac{|n_3|M}{jv}\right)
\ll
Q^\varepsilon\min\left(N_2,\frac{RM}{N_1}\right).
\end{equation}Substituting these bound into \eqref{zeroM2q} we obtain
\begin{equation}
\begin{aligned}
|\mathcal M_{2,q_1}^{0}|
&\ll Q^{\varepsilon}XC(u\lambda v)^{1/2}\mathscr T^2\min\left(N_2,\frac{RM}{N_1}\right)\sum_{0<|n_3|\ll Q^\varepsilon R/X}
\sum_{j\mid |n_3|}\frac{1}{j}\\
&\ll Q^\varepsilon CR(u\lambda v)^{1/2}\mathscr T^2
\min\left(N_2,\frac{RM}{N_1}\right).
\end{aligned}
\end{equation}Finally, using $C=R/s_0$ and $R=Q/(d\lambda)$, and discarding
the small parameters from the denominators, we obtain
\begin{equation}\label{zerofreqfbd}
|\mathcal M_{2,q_1}^{0}|
\ll
Q^{2+\varepsilon}(u\lambda v)^{1/2}
\mathscr T^2
\min\left(N_2,\frac{QM}{N_1}\right),
\qquad
\mathscr T=1+M/(N_1N_2).
\end{equation}

\subsection{The nonzero frequencies $r'\neq0$}

Recall that we work in the range $1\leq M<N=N_1N_2$, so that
$\mathscr T\asymp1$, and put
\begin{equation}\notag
\rho=N_2/N_1,
\qquad
D=\lambda hn_2,
\qquad
\mathscr Q=\lambda hN_2.
\end{equation}
Combining \eqref{firstpoisson} and \eqref{secondpoisson}
and writing $n_3=jn_3'$, we get
\begin{equation}\notag
\begin{aligned}
|\mathcal M_{2,q_1}^{\neq0}|
\ll{}&
Q^\varepsilon XC
\sup_{\substack{\Re(s)=\varepsilon\\
|\Im(s)|\ll Q^\varepsilon}}
\sum_{\substack{j\geq1\\(j,s_0)=1}}\frac1j
\sum_{\substack{n_2\asymp N_2\\
(n_2,d\lambda)=1,\ (D,s_0j)=1}}
\frac{|\lambda_f(n_2)W(n_2/N_2)|}{D}
\\
&\times
\Bigg|
\sum_{\substack{0<|n_3'|\ll \frac{Q^\varepsilon R}{jX}\\
(n_3',s_0)=1}}
\,\,\sum_{0<|r'|\ll \frac{Q^\varepsilon jD}{C}}
\sum_{\substack{m_0\geq1\\u\mid km_0}}
A(km_0)V_0(km_0/M)m_0^{-s}
S\left(-\overline{s_0}\lambda n_3'm_0,r';D\right)
\Bigg|.
\end{aligned}
\end{equation}
For simplicity, we suppress the Fourier-transform weight in
\eqref{secondpoisson} and indicate its effective support below
the sum. By its derivative bounds, the weight can be separated
by Mellin inversion at a cost of $Q^\varepsilon$, which is
absorbed into the final bound. The separated weights are
understood throughout.

We now fix the signs of $n_3',r'$, put
$\eta=-\operatorname{sgn}(n_3'r')$, and divide the product
$|n_3'r'|$ into dyadic ranges $|n_3'r'|\asymp P$.
The dual ranges give
\begin{equation}\label{frequencyproduct}
P\ll Q^\varepsilon
\frac{R}{jX}\frac{jD}{C}
=Q^\varepsilon\lambda hvs_0\rho,
\end{equation}
where we used $R=Cs_0$ and $X=N_1/v$.

Selberg's identity gives
\begin{equation}\notag
\begin{aligned}
S\left(-\overline{s_0}\lambda n_3'm_0,r';D\right)
=
\sum_{g\mid(\lambda n_3'm_0,r',D)}
g\,S\left(
\eta\overline{s_0},
\frac{\lambda|n_3'r'|m_0}{g^2};
\frac Dg
\right).
\end{aligned}
\end{equation}
Thus we can combine the three variables $n_3',r',m_0$ into
a single variable of length $\mathscr N/g^2$, where
\begin{equation}\notag
\mathscr N=\lambda PM/k.
\end{equation}
To this end, define
\begin{equation}\notag
\alpha_g(\ell)=
\sum_{\substack{|n_3'r'|\asymp P,\ m_0\asymp M/k\\
\lambda|n_3'r'|m_0=g^2\ell\\
g\mid r',\ g\mid\lambda n_3'm_0\\
u\mid km_0,\ (n_3',s_0)=1}}
A(km_0)V_0(km_0/M)m_0^{-s}.
\end{equation}

Substituting, we obtain
\begin{equation}\label{kloobi}
\begin{aligned}
|\mathcal M_{2,q_1}^{\neq0}|
\ll
Q^\varepsilon XC
\sum_j\frac1j
\sum_{\substack{P\\\mathrm{dyadic}}}
\sum_g
\sum_{\substack{n_2\asymp N_2\\
g\mid D,\ (D,s_0)=1}}
\frac{g|\lambda_f(n_2)|}{D}
\left|
\sum_{\ell\asymp\mathscr N/g^2}
\alpha_g(\ell)
S(\eta\overline{s_0},\ell;D/g)
\right|.
\end{aligned}
\end{equation}

Now by Cauchy--Schwarz,
\begin{equation}\label{alphanorm}
\begin{aligned}
\sum_g g\|\boldsymbol\alpha_g\|_2^2
&\ll Q^\varepsilon
\sum_{m_0\asymp M/k}|A(km_0)|^2
\sum_{1\leq |n_3'|\ll P}
\sum_{g\mid\lambda n_3'm_0}
g\sum_{\substack{|r'|\asymp P/|n_3'|\\g\mid r'}}1
\\
&\ll Q^\varepsilon
\sum_{m_0\asymp M/k}|A(km_0)|^2
\sum_{1\leq |n_3'|\ll P}
\frac{P}{|n_3'|}
\\
&\ll Q^\varepsilon PM,
\end{aligned}
\end{equation}
where we used Ramanujan on average for the $GL(3)$ coefficients. Similarly,
\begin{equation}\label{betanorm}
\sum_g
\sum_{\substack{n_2\asymp N_2\\g\mid D}}
|\lambda_f(n_2)|^2
\ll Q^\varepsilon N_2.
\end{equation}

Dasgupta--Leung--Young \cite{DLY} established cancellation in bilinear sums of Kloosterman sums of the form appearing in \eqref{kloobi}. Following 
\cite[(4.21)--(4.23)]{DLY}, define
\begin{equation}\label{young}
\mathcal N_1(A,B,s_0)
=
\sup_{\|\boldsymbol a\|_2=1}
\sum_{\substack{b\asymp B\\(b,s_0)=1}}
\left|
\sum_{\ell\asymp A}
a_\ell S(\eta\overline{s_0},\ell;b)
\right|^2
\end{equation}
and
\begin{equation}\notag
\mathcal N(A,B,s_0)
=
\sup_{Z\geq1}
Z\,\mathcal N_1(A/Z^2,B/Z,s_0).
\end{equation}
In particular,
\begin{equation}\notag
g\,\mathcal N_1(\mathscr N/g^2,\mathscr Q/g,s_0)
\leq\mathcal N(\mathscr N,\mathscr Q,s_0).
\end{equation}

Applying Cauchy--Schwarz to the $g,n_2$ variables in \eqref{kloobi} and using \eqref{alphanorm} and \eqref{betanorm},
\begin{equation}\label{M2reduc}
|\mathcal M_{2,q_1}^{\neq0}|
\ll
Q^\varepsilon XC\sqrt{MN_2}
\sum_j\frac1j
\sum_{\substack{P\\\mathrm{dyadic}}}
\sqrt P\,
\frac{\mathcal N(\mathscr N,\mathscr Q,s_0)^{1/2}}
{\mathscr Q}.
\end{equation}

The estimate from \cite[Theorem 4.10]{DLY} gives
\begin{equation}\label{youngub}
\frac{\mathcal N(\mathscr N,\mathscr Q,s_0)^{1/2}}
{\mathscr Q}
\ll Q^\varepsilon
\left(
\sqrt{\frac{\mathscr N}{\mathscr Q}}
+s_0^{1/2}\mathscr Q^{1/2}\mathscr N^{-1/4}
+\mathscr N^{1/4}
\right).
\end{equation}
This applies directly when $s_0\ll\mathscr Q$.
When $s_0>\mathscr Q$, the additive large sieve gives
$Q^\varepsilon(\sqrt{\mathscr N/\mathscr Q}+\sqrt{\mathscr Q})$,
which is also covered by the preceding bound.

It remains to substitute the corresponding parameter sizes.
Since $\mathscr N=\lambda PM/k$, we have
\begin{equation}\label{biliearbd}
\begin{aligned}
\sqrt P\,
\frac{\mathcal N(\mathscr N,\mathscr Q,s_0)^{1/2}}
{\mathscr Q}
\ll Q^\varepsilon\Bigg(
P\sqrt{\frac{\lambda M}{k\mathscr Q}}
+s_0^{1/2}\mathscr Q^{1/2}
\left(\frac{kP}{\lambda M}\right)^{1/4}
+\left(\frac{\lambda MP^3}{k}\right)^{1/4}
\Bigg).
\end{aligned}
\end{equation}Thus, using
\eqref{frequencyproduct} and recalling that
\begin{equation}\notag
X=N_1/v,
\qquad
C=Q/(d\lambda s_0),
\qquad
h=v/k,
\end{equation}
we substitute \eqref{biliearbd} into \eqref{M2reduc}.
Summing over $j$ and the dyadic ranges of $P$, we conclude that
\begin{equation}\label{nonzerofreq}
\begin{aligned}
\frac{|\mathcal M_{2,q_1}^{\neq0}|}
{Q^{2+\varepsilon}\sqrt{MN}}
\ll
\frac{\sqrt v}{dk}\,
\rho^{1/2}\frac{\sqrt M}{Q}
+
\frac{1}{d\sqrt{\lambda k}\,s_0^{1/4}}\,
\rho^{1/4}\frac{\sqrt N}{QM^{1/4}}
+
\frac{\sqrt v}{dk\,s_0^{1/4}}\,
\rho^{1/2}\frac{(MN)^{1/4}}{Q}.
\end{aligned}
\end{equation}

Since $M<N$, we have $\sqrt M\leq(MN)^{1/4}$.
Thus, dropping the factors $s_0^{-1/4}$ and combining
\eqref{zerofreqfbd} and \eqref{nonzerofreq}, we obtain
\begin{equation}\notag
\begin{aligned}
\frac{|\mathcal M_{2,q_1}|}
{Q^{2+\varepsilon}\sqrt{MN}}
\ll{}&
\frac{1}{d\sqrt{\lambda k}}\,
\rho^{1/4}\frac{\sqrt N}{QM^{1/4}}
+
\frac{\sqrt v}{dk}\,
\rho^{1/2}\frac{(MN)^{1/4}}{Q}
\\
&+
(u\lambda v)^{1/2}\rho^{1/2}
\min\left\{M^{-1/2},\frac{Q\sqrt M}{N}\right\},
\end{aligned}
\end{equation}

Since $\mathcal Q_1$ consists of primes of size $Q^\delta$,
summing over $q_1\in\mathcal Q_1$ gives
\begin{equation}\notag
\begin{aligned}
\frac{|\mathcal M_2|}
{Q^{2+\delta+\varepsilon}\sqrt{MN}}
\ll{}&
\frac{1}{d\sqrt{\lambda k}}\,
\rho^{1/4}\frac{\sqrt N}{QM^{1/4}}
+
\frac{\sqrt v}{dk}\,
\rho^{1/2}\frac{(MN)^{1/4}}{Q}
\\
&+
(u\lambda v)^{1/2}\rho^{1/2}
\min\left\{M^{-1/2},\frac{Q\sqrt M}{N}\right\}.
\end{aligned}
\end{equation}

Substituting the last bound into \eqref{Msepa2}, we obtain
\begin{equation}\notag
\begin{aligned}
&\frac{|T_2(N_1,N_2,\Lambda,B,U,V)|}
{Q^{2+\delta+\varepsilon}\sqrt{MN}}
\\
&\quad\ll
\sum_{\substack{\lambda\sim\Lambda\\b\sim B}}
\frac1{\lambda b}
\sum_{\substack{u\sim U\\v\sim V}}
\sum_{\substack{d\mid v\\(d,\lambda)=1}}
\sum_{k\mid d}k
\Bigg(
\frac{1}{d\sqrt{\lambda k}}\,
\rho^{1/4}\frac{\sqrt N}{QM^{1/4}}
+
\frac{\sqrt v}{dk}\,
\rho^{1/2}\frac{(MN)^{1/4}}Q
\\
&\hspace{55mm}
+
(u\lambda v)^{1/2}\rho^{1/2}
\min\left\{M^{-1/2},\frac{Q\sqrt M}{N}\right\}
\Bigg)
\\
&\quad\ll
\frac{UV}{\sqrt\Lambda}\,
\rho^{1/4}\frac{\sqrt N}{QM^{1/4}}
+
UV^{3/2}\,
\rho^{1/2}\frac{(MN)^{1/4}}Q
\\
&\qquad\quad+
\Lambda^{1/2}U^{3/2}V^{5/2}\,
\rho^{1/2}
\min\left\{M^{-1/2},\frac{Q\sqrt M}{N}\right\},
\end{aligned}
\end{equation}
where we used $k\mid d\mid v$ and the divisor bound in
the last step.

Putting $H=\max\{U,V\}$ and using
$U^{3/2}V^{5/2}\leq H^4$, we arrive at the following lemma.

\begin{lemma}\label{S2generic}
Suppose that $1\leq M<N=N_1N_2$, and put
$\rho=N_2/N_1$ and $H=\max\{U,V\}$. We have
\begin{equation}\label{S_2prebd}
\begin{aligned}
&\frac{|T_2(N_1,N_2,\Lambda,B,U,V)|}{Q^2\sqrt{MN}}
\\
&\quad\ll
Q^{\delta+\varepsilon}\Lambda^{1/2}H^4\max\left\{1,\frac{N}{Q^2}\right\}^{1/2}
\left(\rho^{1/4}M^{-1/4}
+
\rho^{1/2}\left(\frac{M}{Q^2}\right)^{1/4}
+
\rho^{1/2}M^{-1/2}\right).
\end{aligned}
\end{equation}
\end{lemma}

\subsection{Optimisation of the dyadic parameters}

We conclude this section by optimising the bounds in
\eqref{S_2fbd} and Lemma \ref{S2generic} to obtain the final
estimate for $T(N_1,N_2)$ in \eqref{S_1S_2}.

\begin{lemma}\label{S2optimised}
Suppose that $1\leq M\leq N=N_1N_2$, and put $\rho=N_2/N_1$.
Then
\begin{equation}\notag
\frac{|T(N_1,N_2)|}{Q^{2+\varepsilon}\sqrt{MN}}
\ll
\max\left\{1,\frac{N}{Q^2}\right\}^{1/2}
\left(
Q^{9\delta/65}
\left(
\rho^{1/4}M^{-1/4}
+\rho^{1/2}(M/Q^2)^{1/4}
\right)^{9/65}
+Q^{-1/7}
\right).
\end{equation}
\end{lemma}

\begin{proof}
Put
\begin{equation}\notag
F=\max\{1,N/Q^2\}^{1/2},
\qquad
Y=\Lambda BH,
\qquad
Z=Q^\delta\left(
(\rho/M)^{1/4}
+\rho^{1/2}(M/Q^2)^{1/4}
\right).
\end{equation}
We may assume that $Z\leq1$, since otherwise the result follows
directly from \eqref{S_2fbd}. In particular, $\rho/M\leq1$,
so that we can ignore the last term in \eqref{S_2prebd}. Using $\Lambda^{1/2}H^4\leq Y^4$ and $(\Lambda BH^{1-\theta_\pi})^{-1}$ with
$\sqrt{N_1}\leq\sqrt N\leq QF$, Lemma \ref{S2generic} and \eqref{S_2fbd},
with $\theta_\pi=5/14$, give
\begin{equation}\notag
\frac{|T_2(N_1,N_2,\Lambda,B,U,V)|}
{FQ^2\sqrt{MN}}
\ll Q^\varepsilon
\begin{cases}
Y^4Z,\\[3pt]
Y^{-9/14}+Q^{-1/7}.
\end{cases}
\end{equation}

The two term with $Y$ are equal when
$Y=Z^{-14/65}$. Thus, using the first bound for $Y\leq Z^{-14/65}$ and the second
for $Y>Z^{-14/65}$, we obtain
\begin{equation}\notag
\frac{|T_2(N_1,N_2,\Lambda,B,U,V)|}
{FQ^2\sqrt{MN}}
\ll Q^\varepsilon
\left(Z^{9/65}+Q^{-1/7}\right),
\end{equation}Summing over the dyadic blocks proves the lemma.
\end{proof}

\section{Combining the estimates in the critical range}\label{combine}

We now combine Lemmas \ref{S1optimised} and \ref{S2optimised},
optimising in $N_1,N_2$, to obtain the final bound for our original sum $S^{\mathrm{full}}(M,N)$ in \eqref{N_1N_2break}.

Put
\begin{equation}\notag
F=\max\{1,N/Q^2\}^{1/2},
\qquad
\rho=\max\{1,N_2/N_1\},
\end{equation}
and write
\begin{equation}\notag
A=\left(1+\frac{M^{1/2}}{N^{1/4}}\right)
\left(1+\frac NM\right)^{7/64},
\qquad
B=M^{-1/4}+(M/Q^2)^{1/4}.
\end{equation}
Summing \eqref{S_2fbd} over the dyadic blocks and using
$\sqrt{N_1}\leq\sqrt N\leq QF$, we first have the uniform bound
\begin{equation}\notag
\frac{|T(N_1,N_2)|}{FQ^2\sqrt{MN}}\ll Q^\varepsilon.
\end{equation}

Then Lemmas \ref{S1optimised} and \ref{S2optimised},
together with the uniform bound, give
\begin{equation}\notag
\frac{|T(N_1,N_2)|}{FQ^2\sqrt{MN}}
\ll Q^\varepsilon
\begin{cases}
(Q^\delta A\rho^{-1/4})^{1/13}+Q^{-15/448},
\\[3pt]
(Q^\delta B\rho^{1/2})^{9/65}+Q^{-1/7}.
\end{cases}
\end{equation}
Here, when $N_1>N_2$, the first bound follows from the uniform
bound since $\rho=1$ and $A\geq1$.

Using the uniform bound once again, we may weaken the exponent
$9/65$ to $1/8$ to obtain
\begin{equation}\notag
\frac{|T(N_1,N_2)|}{FQ^2\sqrt{MN}}
\ll Q^\varepsilon
\begin{cases}
(Q^\delta A\rho^{-1/4})^{1/13}+Q^{-15/448},
\\[3pt]
(Q^\delta B\rho^{1/2})^{1/8}+Q^{-15/448}.
\end{cases}
\end{equation}

Keeping the common error term aside and taking the $13/17$-th
power of the first main term and the $4/17$-th power of the
second, the powers of $\rho$ cancel, giving
\begin{equation}\notag
\begin{aligned}
\frac{|T(N_1,N_2)|}{FQ^2\sqrt{MN}}
&\ll Q^\varepsilon
\left(
(Q^\delta A)^{1/17}(Q^\delta B)^{1/34}
+Q^{-15/448}
\right)
\\
&\ll Q^{3\delta/34+\varepsilon}(A^2B)^{1/34},
\end{aligned}
\end{equation}
where in the last step we used $A\geq1$ and
\begin{equation}\notag
B=M^{-1/4}+(M/Q^2)^{1/4}\geq2Q^{-1/4}.
\end{equation}
Finally, substituting the values of $A,B$, using
\begin{equation}\notag
\left(1+\frac{M^{1/2}}{N^{1/4}}\right)^2
\ll 1+\frac{M}{\sqrt N},
\end{equation}
and summing over the dyadic ranges $N_1N_2\asymp N$
gives the bound in Proposition \ref{Soptimised} which we recall below.
\begin{criticalcombinedlemma}
Suppose that $1\leq M\leq N$. Then
\begin{equation}\notag
\begin{aligned}
\frac{|S^{\mathrm{full}}(M,N)|}{Q^2\sqrt{MN}}
\ll{}&
Q^{3\delta/34+\varepsilon}
\max\left\{1,\frac{N}{Q^2}\right\}^{1/2}
\\
&\times
\Bigg[
\left(1+\frac{M}{\sqrt N}\right)
\left(1+\frac NM\right)^{7/32}
\left(
M^{-1/4}+(M/Q^2)^{1/4}
\right)
\Bigg]^{1/34}.
\end{aligned}
\end{equation}
\end{criticalcombinedlemma}

\section{The cross terms and the proof of proposition \ref{crossbound}}\label{sec:cross}
Once again, in view of the observation following
\eqref{crossC}, it suffices to consider sums of the form
\begin{equation}\label{crossterm}
\begin{aligned}
C(M,N)=
\sum_{q\in\mathcal Q}\Psi(q/Q)
\sideset{}{^*}\sum_{\chi\bmod q}
\widetilde\tau_q(\overline\chi)^3
\sum_{m,n\ge1}
A(m)B(n)\chi(m)\chi(n)
V_0(m/M)W(n/N),
\end{aligned}
\end{equation}where $\widetilde\tau_q(\chi)=q^{-1/2}\tau_q(\chi)$ is the normalized Gauss sum. Using the primitive-character expansion in Lemma \ref{primcharorth} together with the Gauss-sum formula in Lemma~\ref{primdiv}, we have 
\begin{equation}\notag
\begin{aligned}
\sideset{}{^*}\sum_{\chi\bmod q}
\widetilde\tau_q(\overline\chi)^3\chi(m)\chi(n)=
\sum_{\lambda d=q}
\frac{\mu^2(\lambda)}{\lambda^{3/2}}
\mathbf1_{(mn,\lambda)=1}
\sum_{\chi\bmod d}
\widetilde\tau_d(\overline\chi)^3
\overline\chi(\lambda)^3\chi(m)\chi(n).
\end{aligned}
\end{equation}
Substituting and rearranging, we obtain
\begin{equation}\label{crossexpression}
\begin{aligned}
C(M,N)={}&
\sum_{\lambda\ge1}
\frac{\mu^2(\lambda)}{\lambda^{3/2}}
\sum_{\substack{d\ge1\\\lambda d\in\mathcal Q}}
\Psi(\lambda d/Q)
\sum_{\chi\bmod d}
\widetilde\tau_d(\overline\chi)^3
\overline\chi(\lambda)^3
\\
&\quad\times
\Bigg(
\sum_{\substack{m\ge1\\(m,\lambda)=1}}
A(m)\chi(m)V_0(m/M)
\Bigg)
\Bigg(
\sum_{\substack{n\ge1\\(n,\lambda)=1}}
B(n)\chi(n)W(n/N)
\Bigg).
\end{aligned}
\end{equation}
We divide the $\lambda$-sum into dyadic ranges and denote the
contribution of $\lambda\sim\Lambda$ by $C_\Lambda(M,N)$. The following
lemma allows us to restrict attention to small values of $\Lambda$.

\begin{lemma}\label{crossnongenbd}
With the above notation and assumptions, we have
\begin{equation}\notag
|C_\Lambda|
\ll Q^\varepsilon\sqrt{MN}
\left(
\frac{Q^2}{\Lambda^2}+\sqrt{\frac NQ}
\right).
\end{equation}
\end{lemma}

\begin{proof}
Let $\psi\bmod c$ be the primitive character inducing $\chi\bmod d$. Then
\begin{equation}\notag
\sum_{\substack{m\ge1\\(m,\lambda)=1}}
A(m)\chi(m)V_0(m/M)
=
\sum_{\substack{m\ge1\\(m,d\lambda)=1}}
A(m)\psi(m)V_0(m/M),
\end{equation}
and similarly for the $n$-sum.

Following the previous Mellin inversion argument and bounds for the Euler factors used in \eqref{gl3twistbd}, we get
\begin{equation}\notag
\begin{aligned}
\Bigg|
\sum_{\substack{m\ge1\\(m,d\lambda)=1}}
A(m)\psi(m)V_0(m/M)
\Bigg|\ll
Q^\varepsilon M^{1/2}
\sup_{|t|\ll Q^\varepsilon}
|L(1/2+it,\pi\times\psi)|.
\end{aligned}
\end{equation}

For the $n$-sum, we get an similar estimate for the integral on
the critical line. However, as in the proof of Lemma \ref{Znongen},
we also pick up a residue of size $\ll Q^\varepsilon N$ when $c=1$.
In this case $\chi$ is the principal character modulo $d$, so that
$\tau_d(\overline\chi)=\mu(d)$. Thus, the contribution from the
pole to \eqref{crossexpression} for $\lambda\sim\Lambda$ is
\begin{equation}\notag
\ll Q^\varepsilon\sqrt M N
\sum_{\lambda\sim\Lambda}
\sum_{\substack{d\geq1\\\lambda d\in\mathcal Q}}
(\lambda d)^{-3/2}
\ll Q^\varepsilon\sqrt{MN}\sqrt{\frac NQ}.
\end{equation}

Denote the remaining contribution by $C_\Lambda^*$. Substituting
the Mellin representations into \eqref{crossexpression}, interchanging
the sums and integrals, taking absolute values and extending the
modulus sum $d\lambda\in\mathcal Q$ to the full dyadic range, we obtain
\begin{equation}\notag
\begin{aligned}
|C_\Lambda^*|
\ll{}&
Q^{\varepsilon}\sqrt{MN}
\sup_{|t_1|,|t_2|\ll Q^\varepsilon}
\sum_{\lambda\sim\Lambda}\frac{1}{\lambda^{3/2}}
\sum_{c\ll Q/\lambda}
\,\,\sideset{}{^*}\sum_{\psi\bmod c}
\\
&\quad\times
|L(1/2+it_1,\pi\times\psi)|
|L(1/2+it_2,\Pi\times\psi)|
\sum_{\substack{d\asymp Q/\lambda\\c\mid d}}1.
\end{aligned}
\end{equation}
The last $d$-sum is bounded by $Q/(c\lambda)$. Using this and the
second moment estimates in the proof of Lemma \ref{mullargeseive},
we arrive at
\begin{equation}\notag
\begin{aligned}
|C_\Lambda^*|
\ll
Q^{\varepsilon}\sqrt{MN}
\sum_{\lambda\sim\Lambda}\frac1{\lambda^{3/2}}
\left(\frac Q\lambda\right)^{2}\ll
\frac{Q^{2+\varepsilon}\sqrt{MN}}{\Lambda^{2}}.
\end{aligned}
\end{equation}
Combining this with the contribution from the pole proves the lemma.
\end{proof}

\subsection{Reduction to hyper-Kloosterman sums}

We now turn to the ranges in which $\Lambda$ is small. As before we work with fixed $q_1\in \mathcal Q_1$ and observe that
\begin{equation}\label{lambdasmall}
|C_\Lambda|
\ll
\sum_{\lambda\sim\Lambda}
\frac{\mu^2(\lambda)}{\lambda^{3/2}}
\sum_{q_1\in\mathcal Q_1}
|\mathcal M_{\lambda,q_1}|,
\end{equation}
where
\begin{equation}\label{crossgen}
\begin{aligned}
\mathcal M_{\lambda,q_1}
=
\sum_{\substack{d\geq1\\
\lambda d\in q_1\mathcal Q_2}}
\Psi(\lambda d/Q)
\sum_{\chi\bmod d}
\widetilde\tau_d(\overline\chi)^3
\overline\chi(\lambda)^3
\sum_{\substack{m,n\geq1\\(mn,\lambda)=1}}
A(m)B(n)\chi(mn)
V_0(m/M)W(n/N).
\end{aligned}
\end{equation}Recall that the elements of
$\mathcal Q_1$ are primes of size $Q^\delta$. We will choose
\begin{equation}
2\Lambda<Q^\delta
\end{equation}so that $(\lambda,q_1)=1$ throughout the dyadic block.
The condition $\lambda d\in q_1\mathcal Q_2$ then implies
$q_1\mid d$. Writing $d=q_1d'$, we have
\begin{equation}\notag
d'\asymp D,
\qquad
D=Q/(\lambda q_1).
\end{equation}
Moreover, the factor $\overline\chi(\lambda)^3$ restricts the
sum to $(d',\lambda)=1$.

For $(a,d)=1$, define the normalized hyper-Kloosterman sum
\begin{equation}\notag
\mathrm{Kl}_3(a;d)=
\frac1d
\sum_{\substack{x,y,z\bmod d\\
(xyz,d)=1\\xyz\equiv a\bmod d}}
e\left(\frac{x+y+z}{d}\right).
\end{equation}
Opening the Gauss sums in \eqref{crossgen} and executing the character sum we get
\begin{equation}\notag
\sum_{\chi\bmod d}
\widetilde\tau_d(\overline\chi)^3\chi(a)
=
\frac{\varphi(d)}{\sqrt d}\,
\mathrm{Kl}_3(a;d).
\end{equation}
Consequently,
\begin{equation}\notag
\begin{aligned}
\mathcal M_{\lambda,q_1}
={}&
\sum_{\substack{d'\geq1\\
(d',\lambda)=1}}
w_{\lambda,q_1}(d')
\sum_{\substack{m,n\geq1\\
(mn,\lambda q_1d')=1}}
A(m)B(n)
\mathrm{Kl}_3(mn\overline\lambda^{\,3};q_1d')
V_0(m/M)W(n/N),
\end{aligned}
\end{equation}
where $\overline\lambda$ denotes the inverse of $\lambda$
modulo $q_1d'$, and
\begin{equation}\notag
w_{\lambda,q_1}(d')
=
\frac{\varphi(q_1d')}{\sqrt{q_1d'}}
\Psi(\lambda q_1d'/Q).
\end{equation}

\subsection{Gluing variables}

Since the argument of the Kloosterman sum depends on the product $mn$, we combine these variables into a single variable of length $MN$. We then apply Cauchy--Schwarz to remove the coefficients $A(m)$ and $B(n)$, followed by Poisson summation over this longer range. Denote
\begin{equation}\notag
a(r)=
\sum_{\substack{m,n\geq1\\mn=r}}
A(m)B(n)V_0(m/M)W(n/N).
\end{equation}
Thus
\begin{equation}\notag
\begin{aligned}
\mathcal M_{\lambda,q_1}
={}&
\sum_{\substack{r\geq1\\(r,\lambda q_1)=1}}
a(r)
\sum_{\substack{d'\geq1\\
(d',\lambda r)=1}}
w_{\lambda,q_1}(d')
\mathrm{Kl}_3(r\overline\lambda^{\,3};q_1d').
\end{aligned}
\end{equation}
By the divisor bound and the Ramanujan on average bounds for the
coefficients $A(m)$ and $B(n)$, we have
\begin{equation}\notag
\begin{aligned}
\sum_{r\geq1}|a(r)|^2
&\ll
Q^\varepsilon
\left(\sum_{m\geq1}|A(m)V_0(m/M)|^2\right)
\left(\sum_{n\geq1}|B(n)W(n/N)|^2\right)\ll Q^\varepsilon MN.
\end{aligned}
\end{equation}
Choose a nonnegative smooth function $W_0$, compactly supported
in $\mathbb R_{>0}$, which equals one on the support of
$r/(MN)$ arising above. Applying Cauchy--Schwarz and then
dropping the condition $(r,\lambda)=1$, we obtain
\begin{equation}\notag
|\mathcal M_{\lambda,q_1}|^2
\ll Q^\varepsilon MN\,\mathcal R_{\lambda,q_1},
\end{equation}
where
\begin{equation}\notag
\mathcal R_{\lambda,q_1}
=
\sum_{\substack{r\geq1\\(r,q_1)=1}}
W_0(r/(MN))
\Bigg|
\sum_{\substack{d'\geq1\\
\lambda d'\in\mathcal Q_2\\
(d',\lambda r)=1}}
w_{\lambda,q_1}(d')
\mathrm{Kl}_3(r\overline\lambda^{\,3};q_1d')
\Bigg|^2.
\end{equation}

Opening the square and rearranging gives
\begin{equation}\notag
\begin{aligned}
\mathcal R_{\lambda,q_1}
={}&
\sum_{\substack{d_1,d_2\geq1\\
(d_1d_2,\lambda)=1}}
w_{\lambda,q_1}(d_1)
\overline{w_{\lambda,q_1}(d_2)}
\sum_{\substack{r\geq1\\(r,q_1d_1d_2)=1}}
W_0(r/(MN))
\mathrm{Kl}_3(r\overline\lambda^{\,3};q_1d_1)
\overline{\mathrm{Kl}_3(r\overline\lambda^{\,3};q_1d_2)}.
\end{aligned}
\end{equation}
Applying Poisson summation in the $r$-sum modulo $q_1d_1d_2$,
we obtain
\begin{equation}\label{postpoisson}
\begin{aligned}
\mathcal R_{\lambda,q_1}
={}&
\sum_{\substack{d_1,d_2\geq1\\
(d_1d_2,\lambda)=1}}
\frac{MN}{q_1d_1d_2}
w_{\lambda,q_1}(d_1)
\overline{w_{\lambda,q_1}(d_2)}
\sum_{r'\in\mathbb Z}
\widehat W_0\left(\frac{r'MN}{q_1d_1d_2}\right)
\mathfrak C_{\lambda,q_1}(r';d_1,d_2).
\end{aligned}
\end{equation}
where
\begin{equation}\notag
\widehat W_0(y)=
\int_{\mathbb R}W_0(x)e(-xy)\,dx
\end{equation}
and, after changing variables $a\mapsto\lambda^3a$ in the
complete sum,
\begin{equation}\notag
\begin{aligned}
\mathfrak C_{\lambda,q_1}(r';d_1,d_2)
={}&
\sideset{}{^*}\sum_{a\bmod q_1d_1d_2}
\mathrm{Kl}_3(a;q_1d_1)
\overline{\mathrm{Kl}_3(a;q_1d_2)}
e\left(\frac{\lambda^3ar'}{q_1d_1d_2}\right).
\end{aligned}
\end{equation}
Repeated integration by parts yeilds that the Fourier transform above is negligible unless
\begin{equation}\notag
|r'|\ll
Q^\varepsilon q_1d_1d_2/(MN).
\end{equation}
Taking absolute values in \eqref{postpoisson} and recalling that
$|w_{\lambda,q_1}(d_i)|\ll(q_1D)^{1/2}$, we thus get, up to a negligible error,
\begin{equation}\label{charabs}
\mathcal R_{\lambda,q_1}
\ll
\frac{MN}{D}
\sum_{\substack{d_1,d_2\asymp D\\(d_1d_2,\lambda)=1}}
\sum_{|r'|\ll Q^\varepsilon q_1D^2/(MN)}
|\mathfrak C_{\lambda,q_1}(r';d_1,d_2)|.
\end{equation}
It remains to estimate the character sum $\mathfrak C_{\lambda,q_1}$.

\subsection{Correlation of hyper-Kloosterman sums}

\begin{lemma}\label{kl3correlation}
Let $q_1$ be a prime, $(\lambda,q_1)=1$, and $D\geq1$. Define
\begin{equation}\label{chardef}
\mathfrak C_{\lambda,q_1}(r';d_1,d_2)
=
\sideset{}{^*}\sum_{a\bmod q_1d_1d_2}
\mathrm{Kl}_3(a;q_1d_1)
\overline{\mathrm{Kl}_3(a;q_1d_2)}
e\left(\frac{\lambda^3ar'}{q_1d_1d_2}\right).
\end{equation}
Then, uniformly in $r'\in\mathbb Z$, we have
\begin{equation}\label{charsumest}
\sum_{\substack{d_1,d_2\asymp D\\(d_1d_2,\lambda)=1}}
|\mathfrak C_{\lambda,q_1}(r';d_1,d_2)|
\ll
(q_1D)^\varepsilon q_1^{1/2}D^3(r',q_1)^{1/2}.
\end{equation}
\end{lemma}

\begin{proof}
First suppose that $(d_1d_2,q_1)=1$. By the Chinese remainder
theorem, the factor modulo $q_1$ is
\begin{equation}\notag
\sideset{}{^*}\sum_{x\bmod q_1}
\mathrm{Kl}_3(x\overline{d_1}^{\,3};q_1)
\overline{\mathrm{Kl}_3(x\overline{d_2}^{\,3};q_1)}
e\left(\frac{\lambda^3r'\overline{d_1d_2}\,x}{q_1}\right).
\end{equation}Correlations of hyper-Kloosterman sums of this type have appeared in several earlier works in analytic number theory; see, for example, \cite[Lemma 6.25]{Polymath} and \cite[Section 5]{Sharma}. We use the square-root cancellation estimate in \cite[Theorem 5.4]{FKM}, obtained using the $\ell$-adic techniques of Deligne and Katz.
\begin{equation}\notag
\Big|\,\,\,
\sideset{}{^*}\sum_{x\bmod p}
\mathrm{Kl}_3(Ax;p)
\overline{\mathrm{Kl}_3(Bx;p)}
e\left(\frac{Hx}{p}\right)
\Big|
\ll p^{1/2}(A-B,H,p)^{1/2},
\end{equation}
where $(AB,p)=1$. Hence the factor modulo $q_1$ is
\begin{equation}\label{modq_1}
\ll q_1^{1/2}(r',d_1^3-d_2^3,q_1)^{1/2}
\ll q_1^{1/2}(r',q_1)^{1/2}.
\end{equation}

For the remaining part modulo $d_1d_2$ in \eqref{chardef}, write
\begin{equation}\notag
d_i=a_i b_i,
\qquad
a_i=\prod_{p\mid(d_1,d_2)}p^{v_p(d_i)},
\qquad i=1,2.
\end{equation}
Thus $a_i$ contains the entire prime-power part of $d_i$
supported on the common primes. In particular,
\begin{equation}\notag
\operatorname{rad}(a_1)=\operatorname{rad}(a_2),
\qquad
(b_1,b_2)=(b_1b_2,a_1a_2)=1.
\end{equation}We split the character sum modulo $d_1d_2$ into sums modulo $b_1$, $b_2$, and $a_1a_2$ using the Chinese remainder theorem. At the common prime powers, we use the individual bound (see \cite[Examples 1.16--1.17]{DF})
\begin{equation}\label{trivialbdkl}
|\mathrm{Kl}_3(A;p^j)|\ll1,
\qquad (A,p)=1,
\end{equation}
and estimate the outer sum $\bmod\,\,{a_1a_2}$ in \eqref{chardef} trivially. Hence the part modulo $a_1a_2$ contributes at most
\begin{equation}\label{moda_1a_2}
 D^\varepsilon a_1a_2
\end{equation}to \eqref{chardef}.

At primes dividing $b_1b_2$, we use
\begin{equation}\label{sqrtbdkl}
\Bigg|
\,\,\sideset{}{^*}\sum_{x\bmod p^j}
\mathrm{Kl}_3(Ax;p^j)
e\left(\frac{Bx}{p^j}\right)
\Bigg|
\ll (j+2)p^{j/2},
\qquad (A,p)=1.
\end{equation}
Indeed, when $p\nmid B$, the sum equals
$S(1,-A\overline B;p^j)+O(p^{-1})$. When $p\mid B$, it vanishes for $j\geq2$ and
equals $-p^{-1}$ for $j=1$. The estimate follows
from the Weil bound $|S(1,b;p^j)|\leq(j+1)p^{j/2}$. Multiplying
the above estimates and using the divisor bound, we see that the
contribution of the sum modulo $b_1b_2$ towards \eqref{chardef} is bounded by
\begin{equation}\label{modb_1b_2}
D^\varepsilon\sqrt{b_1b_2}
=D^\varepsilon\sqrt{\frac{d_1d_2}{a_1a_2}}.
\end{equation}

Multiplying the local estimates \eqref{modq_1}, \eqref{moda_1a_2} and \eqref{modb_1b_2} gives
\begin{equation}\notag
\begin{aligned}
|\mathfrak C_{\lambda,q_1}(r';d_1,d_2)|
\ll
(q_1D)^\varepsilon
q_1^{1/2}(r',q_1)^{1/2}
\sqrt{d_1d_2a_1a_2}\ll
(q_1D)^\varepsilon D
q_1^{1/2}(r',q_1)^{1/2}
\sqrt{a_1a_2}.
\end{aligned}
\end{equation}
Note that, for fixed $a_1,a_2$, there are at most $O(D^2/(a_1a_2))$
choices for $b_1,b_2$. Thus,
\begin{equation}\notag
\sum_{\substack{d_1,d_2\asymp D\\(d_1d_2,q_1)=1}}
\sqrt{a_1a_2}
\ll
D^2
\sum_{\substack{a_1,a_2\ll D\\
\operatorname{rad}(a_1)=\operatorname{rad}(a_2)}}
\frac{1}{\sqrt{a_1a_2}}
\ll D^{2+\varepsilon},
\end{equation}
where in the last step we used
\begin{equation}\notag
\sum_{\substack{a_1,a_2\geq1\\
\operatorname{rad}(a_1)=\operatorname{rad}(a_2)}}
(a_1a_2)^{-1/2-\varepsilon}
=
\prod_p\left(1+\frac{1}{(p^{1/2+\varepsilon}-1)^2}\right)
\ll 1.
\end{equation}
This proves the asserted bound for $(d_1d_2,q_1)=1$.

For the case $q_1\mid d_1d_2$, we use the decomposition
\begin{equation}\notag
d_i=q_1^{j_i}a_i b_i,\qquad j_i=v_{q_1}(d_i),\qquad i=1,2,
\end{equation}
where $a_i,b_i$ are defined as above with $d_i$ replaced by
$d_i/q_1^{j_i}$. Put $j=j_1+j_2\geq1$. It is enough to work with
fixed $j_1,j_2\ll\log(2D)$. This time we split the character sum
modulo $q_1d_1d_2=q_1^{j+1}a_1a_2b_1b_2$ into sums modulo
$b_1,b_2$ and $q_1^{j+1}a_1a_2$. Using the same arguments in
\eqref{sqrtbdkl} and \eqref{trivialbdkl} for the sums modulo
$b_1b_2$ and $q_1^{j+1}a_1a_2$, respectively, we get
\begin{equation}\notag
|\mathfrak C_{\lambda,q_1}(r';d_1,d_2)|
\ll
(q_1D)^\varepsilon q_1^{j+1}a_1a_2\sqrt{b_1b_2}\ll (q_1D)^\varepsilon D q_1^{j/2+1}\sqrt{a_1a_2}.
\end{equation}
Counting $b_1,b_2$ as above, we now have
\begin{equation}\notag
\sum_{\substack{d_1,d_2\asymp D\\
v_{q_1}(d_1)=j_1,\ v_{q_1}(d_2)=j_2}}
\sqrt{a_1a_2}
\ll
\frac{D^2}{q_1^j}
\sum_{\substack{a_1,a_2\ll D\\
\operatorname{rad}(a_1)=\operatorname{rad}(a_2)}}
\frac1{\sqrt{a_1a_2}}
\ll\frac{D^{2+\varepsilon}}{q_1^j}.
\end{equation}
The lemma follows upon summing over $j_1,j_2$, since
$q_1^{1-j/2}\leq q_1^{1/2}$ for $j\geq1$.
\end{proof}

\subsection{Completion of the estimate for the cross terms}

We now substitute the character-sum estimate \eqref{charsumest} into \eqref{charabs}.
Recall that $D=Q/(\lambda q_1)$. Taking absolute values and separating the zero and nonzero
frequencies, we obtain
\begin{equation}\notag
\begin{aligned}
\mathcal R_{\lambda,q_1}
\ll
\frac{MN}{D}
\sum_{\substack{d_1,d_2\asymp D\\(d_1d_2,\lambda)=1}}
\Bigg(
|\mathfrak C_{\lambda,q_1}(0;d_1,d_2)|+
\sum_{0<|r'|\ll Q^\varepsilon q_1D^2/(MN)}
|\mathfrak C_{\lambda,q_1}(r';d_1,d_2)|
\Bigg).
\end{aligned}
\end{equation}

By Lemma \ref{kl3correlation}, the zero-frequency contribution
to the character-sum average is $\ll Q^\varepsilon q_1D^3$.
For the nonzero frequencies, using
\begin{equation}\notag
\sum_{0<|r'|\leq R}(r',q_1)^{1/2}\ll R,
\end{equation}
the same lemma gives
\begin{equation}\notag
\sum_{0<|r'|\ll Q^\varepsilon q_1D^2/(MN)}
\sum_{\substack{d_1,d_2\asymp D\\(d_1d_2,\lambda)=1}}
|\mathfrak C_{\lambda,q_1}(r';d_1,d_2)|
\ll
Q^\varepsilon q_1^{1/2}D^3
\frac{q_1D^2}{MN}.
\end{equation} Consequently,
\begin{equation}\notag
\begin{aligned}
\mathcal R_{\lambda,q_1}
\ll
Q^\varepsilon
\frac{MN}{D}
\left(
q_1D^3+
\frac{q_1^{3/2}D^5}{MN}
\right)\ll
Q^\varepsilon
\left(q_1D^2MN+q_1^{3/2}D^4\right).
\end{aligned}
\end{equation}
Combining this with the earlier Cauchy--Schwarz estimate
\begin{equation}\notag
|\mathcal M_{\lambda,q_1}|^2
\ll Q^\varepsilon MN\,\mathcal R_{\lambda,q_1},
\end{equation}
we deduce that
\begin{equation}\notag
|\mathcal M_{\lambda,q_1}|
\ll
Q^\varepsilon
\left(
q_1^{1/2}D\,MN+
q_1^{3/4}D^2\sqrt{MN}
\right).
\end{equation}
Finally, substituting $D=Q/(\lambda q_1)$ yields
\begin{equation}\notag
|\mathcal M_{\lambda,q_1}|
\ll
Q^\varepsilon
\left(
\frac{QMN}{\lambda q_1^{1/2}}
+
\frac{Q^2\sqrt{MN}}{\lambda^2q_1^{5/4}}
\right).
\end{equation}Substituting the last estimate into \eqref{lambdasmall} we conclude
\begin{lemma}\label{crossgenbd}
Let $C_\Lambda(M,N)$ be as defined after \eqref{crossexpression}.
Suppose that $2\Lambda<Q^\delta$. Then
\begin{equation}\notag
C_\Lambda\ll Q^\varepsilon\left(
\frac{Q^{1+\delta/2}MN}{\Lambda^{3/2}}+
Q^{2-\delta/4}\sqrt{MN}
\right).
\end{equation}
\end{lemma}
Choosing the bound from Lemma \ref{crossnongenbd} when
$2\Lambda\geq Q^\delta$ and the bound from Lemma \ref{crossgenbd}
otherwise, and noting that the polar contribution
\begin{equation}\notag
Q^\varepsilon\sqrt{MN}\sqrt{\frac NQ}
\ll Q^{1+\delta/2+\varepsilon}MN,
\end{equation}
we finally obtain
\begin{crossbdrecall}
For $C(M,N)$ as in \eqref{crossterm}, we have
\begin{equation}\notag
C(M,N)\ll Q^{2+\varepsilon}\sqrt{MN}\left(\frac{\sqrt{MN}}{Q^{1-\delta/2}}+Q^{-\delta/4}\right).
\end{equation}
\end{crossbdrecall}

\section{Simultaneous non-vanishing of the three $L$-values}
\label{nonvanishing}

In this section, we give a proof of Corollary \ref{simnonvan}.
The difficulty here is that the two diagonal contributions
in \eqref{mainconstant} can potentially cancel each other.
Indeed, this is the case when $\pi$ is self-dual and $\varepsilon(f)=-1$.

To circumvent this, following an idea of
Blomer--Fouvry--Kowalski--Michel--Mili\'cevi\'c--Sawin
(see \cite[Lemma 7.12 and Remark 7.13]{BFKMMS}),
we introduce an additional twist by $\chi(\ell)$,
where $\ell=p^k$ for a fixed prime $p$ and an integer
$k\geq1$, and consider
\begin{equation}\notag
\begin{aligned}
\mathcal S(p^k)
={}&
\sum_{q\in\mathcal Q}\Psi(q/Q)
\sideset{}{^\flat}\sum_{\chi\bmod q}
\chi(p^k)
L(1/2,\pi\times\chi)
\overline{L(1/2,\Pi\times\chi)}.
\end{aligned}
\end{equation}

\medskip
\noindent\textbf{The twisted moment.}
Proceeding as in the proof of Theorem \ref{mainthm},
the additional twist replaces the congruence conditions
in the off-diagonal sums by
\begin{equation}\notag
p^km\equiv n\bmod d
\qquad\text{or}\qquad
m\equiv p^kn\bmod d.
\end{equation}
Similarly, in the estimation of the cross terms, the argument
of the hyper-Kloosterman sum acquires an additional factor
of $p^k$ or $\overline{p^k}$, with $(p,q)=1$.
The same calculations can be carried out with the additional
parameter $p^k$ throughout, resulting in an extra power of $p^k$ in the final bounds which is fine for us since both $p$ and $k$ will be fixed.

The two diagonal conditions are now given by
\begin{equation}\notag
p^km=n
\qquad\text{and}\qquad
m=p^kn,
\end{equation}
respectively. Thus, proceeding as in the evaluation of the
diagonal contribution in \eqref{diagonalfinal}, we obtain
\begin{equation}\label{twistedmomentnv}
\begin{aligned}
\mathcal S(p^k)
=
\mathfrak C_{\pi,f}(p^k)
\widetilde\Psi(2)Q^2
\sum_{q_1\in\mathcal Q_1}\frac{1}{q_1}+
O_{p,k,\pi,f,\Psi,\varepsilon}
\left(Q^{2-\kappa+\varepsilon}\right),
\end{aligned}
\end{equation}
where $\kappa>0$ is as in Theorem \ref{mainthm}, and
\begin{equation}\label{twistedconstantnv}
\begin{aligned}
\mathfrak C_{\pi,f}(p^k)
=
\frac{\omega(p)}{2p^{k/2}\zeta(2)^2}
\Big(
&\overline{D_\omega^{(p)}(1)}X_p(k)+
\varepsilon(\pi)\overline{\varepsilon(f)}
D_\omega^{(p)}(1)Y_p(k)
\Big),
\end{aligned}
\end{equation}
with
\begin{equation}\notag
X_p(k)=
\sum_{j\geq0}
\frac{A(p^j)B(p^{j+k})}{p^j},
\qquad
Y_p(k)=
\sum_{j\geq0}
\frac{\overline{A(p^{j+k})}B(p^j)}{p^j}.
\end{equation}
Here $D_\omega^{(p)}(s)$ denotes the Dirichlet series
in \eqref{Domega} with the Euler factor at $p$ removed.

\medskip
\noindent\textbf{Non-vanishing of the main term.}
It remains to show that $\mathfrak C_{\pi,f}(p^k)\neq0$
for some $p$ and $k$. To this end, we exploit the Hecke
relations at $p$.

Let us first assume that $H_\omega(1)\neq0$.
Since
\begin{equation}\notag
D_\omega(s)=
L(s,\widetilde\pi)
L(s,\widetilde\pi\times f)H_\omega(s),
\end{equation}
the standard non-vanishing results for $L$-functions
on the line $\Re(s)=1$ give $D_\omega(1)\neq0$.

Suppose, on the contrary, that
$\mathfrak C_{\pi,f}(p^k)=0$ for all primes $p$
and integers $k\geq1$. It follows from
\eqref{twistedconstantnv} that
\begin{equation}\label{XYprop}
X_p(k)=c_pY_p(k)
\end{equation}
for some non-zero constant $c_p$ independent of $k$.

Put $a=A(p)$ and $b=B(p)$. By the Hecke relations,
we have
\begin{equation}\label{XYrec}
\begin{aligned}
X_p(k+3)
&=
bX_p(k+2)-bX_p(k+1)+X_p(k),
\\
Y_p(k+3)
&=
\overline aY_p(k+2)-aY_p(k+1)+Y_p(k).
\end{aligned}
\end{equation}
Moreover, using the Hecke relations once again, we obtain
\begin{equation}\label{XYinv}
\begin{aligned}
B(p^k)
={}&
X_p(k)-\frac{a}{p}X_p(k+1)
+\frac{\overline a}{p^2}X_p(k+2)
-\frac{1}{p^3}X_p(k+3),
\\
\overline{A(p^k)}
={}&
Y_p(k)-\frac{b}{p}Y_p(k+1)
+\frac{b}{p^2}Y_p(k+2)
-\frac{1}{p^3}Y_p(k+3).
\end{aligned}
\end{equation}

We claim that $a=b$. Indeed, suppose that $a\neq b$.
Using \eqref{XYprop} and subtracting the two recurrences
in \eqref{XYrec}, we get
\begin{equation}\notag
X_p(k+1)=
\frac{b-a}{b-\overline a}X_p(k),
\end{equation}
initially for $k\geq2$ and hence for $k\geq1$
by \eqref{XYrec}. The same holds for $Y_p(k)$.
Substituting this into \eqref{XYinv} gives
\begin{equation}\notag
B(p^k)=r_pX_p(k),
\qquad
\overline{A(p^k)}=s_pY_p(k),
\end{equation}
for some non-zero constants $r_p,s_p$ independent of $k$.
Thus, using \eqref{XYprop} and the fact that $B(p^k)$
is real, we deduce that
\begin{equation}\notag
B(p^k)=\alpha_p A(p^k),
\qquad k\geq1,
\end{equation}
for some constant $\alpha_p$.

In terms of the corresponding Euler factors, this gives
\begin{equation}\notag
L_p(s,\Pi)-1
=
\alpha_p\bigl(L_p(s,\pi)-1\bigr).
\end{equation}
Writing $x=p^{-s}$, we therefore have
\begin{equation}\notag
\frac{1}{1-bx+bx^2-x^3}
=
1-\alpha_p+
\frac{\alpha_p}{1-ax+\overline ax^2-x^3}.
\end{equation}
Clearing the denominators and comparing the coefficients
of $x^6$, we obtain $\alpha_p=1$ and consequently
$a=b$, a contradiction.

Thus, for every prime $p$, we have $L_p(s,\pi)=L_p(s,\Pi)$,
which implies
\begin{equation}\notag
L(s,\pi)=\zeta(s)L(s,f).
\end{equation}
However, the right-hand side has a simple pole at $s=1$,
whereas the left-hand side is entire.

We have thus shown that $\mathfrak C_{\pi,f}(p^k)\neq0$
for some fixed $p$ and $k$. Choosing $\Psi$ to be
non-negative and not identically zero, and noting that
$\sum_{q_1\in\mathcal Q_1}1/q_1
\asymp 1/\log Q$,
we see that the main term in \eqref{twistedmomentnv}
dominates the error term for all sufficiently large $Q$.
This proves the corollary under the above assumption.

\medskip

In the above argument, we have assumed that
$H_\omega(1)\neq0$. In general, since the Euler product
defining $H_\omega(1)$ converges absolutely, only finitely
many of its local factors can vanish. Denote the set of
such primes by $\mathcal P$. By \eqref{XYinv}, for each
$r\in\mathcal P$, we may choose $k_r\geq1$ such that
$X_r(k_r)\neq0$. Putting
\begin{equation}\notag
\ell_0=\prod_{r\in\mathcal P}r^{k_r},
\end{equation}
we now work with the twist $\chi(\ell_0p^k)$,
with $p\notin\mathcal P$. The same argument goes through
with the Euler factors at the primes in $\mathcal P$
removed from $D_\omega(s)$ and with the additional factors
\begin{equation}\notag
\prod_{r\in\mathcal P}X_r(k_r)
\qquad\text{and}\qquad
\prod_{r\in\mathcal P}Y_r(k_r)
\end{equation}
in the two diagonal contributions, respectively,
apart from the common factor
$\omega(\ell_0)/\sqrt{\ell_0}$.
Since the first product is non-zero, either the second
product vanishes, in which case the conclusion is immediate
for a suitable $k$, or we obtain \eqref{XYprop} as before.
This gives equality of the Euler factors outside
$\mathcal P$, which again contradicts the cuspidality
of $\pi$.

\bibliographystyle{abbrv}
\bibliography{gl3twists}

\end{document}